\documentclass[11pt,a4paper,reqno,twoside]{amsart}
\usepackage[T1]{fontenc}
\usepackage{lmodern}
\usepackage[hmargin=27mm,vmargin=29mm,headheight=14pt,headsep=7mm,footskip=10mm]{geometry}
\usepackage{amsmath,amssymb,amsthm,mathtools,mathrsfs}
\usepackage[expansion=false]{microtype}
\usepackage{tikz,enumitem}
\usetikzlibrary{arrows.meta,calc}

\usepackage[hidelinks,bookmarksnumbered=true,pdfencoding=auto]{hyperref}
\usepackage{bookmark}
\hypersetup{pdftitle={Mean dimension of Brody curves and the geometry of rational curves},
  pdfauthor={Chunlin Liu, Changlin Wang, Weisheng Wu},
  pdfsubject={Mean dimension, rational curves and stationary holomorphic maps}}
\numberwithin{equation}{section}
\allowdisplaybreaks[1]
\setlist[enumerate]{label=\textup{(\roman*)},leftmargin=2.2em,topsep=4pt,itemsep=4pt}
\setlist[itemize]{leftmargin=1.6em,topsep=4pt,itemsep=3pt}
\newtheorem*{conjecture}{Conjecture}
\newtheorem{theorem}{Theorem}[section]
\newtheorem{prop}[theorem]{Proposition}
\newtheorem{lemma}[theorem]{Lemma}
\newtheorem{cor}[theorem]{Corollary}
\newtheorem{mainthm}{Theorem}

\newcommand{\C}{\mathbb C}
\newcommand{\R}{\mathbb R}
\newcommand{\Z}{\mathbb Z}
\newcommand{\PP}{\mathbb P}
\newcommand{\E}{\mathbb E}
\newcommand{\Prob}{\mathbb P}
\newcommand{\OO}{\mathcal O}
\newcommand{\B}{\mathcal B}
\newcommand{\K}{\mathbb K}
\newcommand{\eps}{\varepsilon}
\newcommand{\dd}{\mathrm d}
\newcommand{\ddc}{\mathrm{dd}^{c}}
\DeclareMathOperator{\Widim}{Widim}
\DeclareMathOperator{\rk}{rk}
\DeclareMathOperator{\mdim}{mdim}
\DeclareMathOperator{\rdim}{rdim}
\DeclareMathOperator{\Hol}{Hol}
\DeclareMathOperator{\Hom}{Hom}
\DeclareMathOperator{\Gr}{Gr}
\DeclareMathOperator{\trdeg}{trdeg}
\newcommand{\ur}{\overline{\rdim}}
\newcommand{\lr}{\underline{\rdim}}
\newcommand{\dA}{\,\dd A}
\newcommand{\one}{\mathbf 1}
\newcommand{\pmax}{\mu_{\max}}
\newcommand{\pmin}{\mu_{\min}}
\newcommand{\latt}{\Z+i\Z}
\newcommand{\logt}[2]{T_{#1}(-\log #2)}

\title[Mean dimension of Brody curves]{Mean dimension of Brody curves\\
and the geometry of rational curves}
\author[Chunlin Liu]{Chunlin Liu}
\address{School of Mathematical Sciences, Dalian University of Technology,
  Dalian 116024, P.R. China, and Department of Mathematics,
Imperial College London,
London SW7 2AZ, United Kingdom}
\email{chunlinliu@mail.ustc.edu.cn}

\author[Changlin Wang]{Changlin Wang}
\address{School of Undergraduate Education, Shenzhen Polytechnic University,
Shenzhen 518055, P.~R. China}
\email{clwang@stu.xmu.edu.cn}

\author[Weisheng Wu]{Weisheng Wu}
\address{School of Mathematical Sciences, Xiamen University,
Xiamen 361005, P.~R. China}
\email{wuweisheng@xmu.edu.cn}


\begin{document}
\begin{abstract}
We prove Gromov's conjecture \cite{Gro} that the space of Brody curves
in a complex projective manifold has positive mean dimension
if and only if the manifold contains a rational curve. More generally, for
every closed translation-invariant family of Brody curves,
we show that its mean dimension is the supremum of the mean
dimensions of the subfamilies with image in loci swept out
by rational curves. We establish a relative version for
factors induced by morphisms, involving only rational curves
contracted by the morphism.  The method developed in our work on open tower decompositions
\cite{LWW} is adapted here to select ergodic measures that detect relative
mean dimension while giving zero mass to countably many
prescribed subsystems of uniformly smaller relative mean
dimension.

At the measure-theoretic level, we show that the Zariski closure
of the image of a stationary ergodic random entire curve of finite
mean area is almost surely uniruled if the entropy rate of finitely
many quantized samples per lattice cell grows at least linearly
in the logarithmic precision along a sequence of increasingly fine
scales. The relative
version yields an algebraic fibration with positive-dimensional
rationally connected general fibers on an auxiliary projective
variety. We also obtain quantitative bounds on conditional entropy growth
in terms of the mean area, the dimension of these fibers and the
canonical class of a resolution of the image closure.
\end{abstract}
\maketitle

\section{Introduction}\label{sec:start}

The existence of nonconstant entire curves is a central problem
in complex geometry. Among entire curves, those with bounded
derivative, known as Brody curves, play an important role in
the study of complex manifolds. Gromov \cite{Gro} initiated
a dynamical study of the space of such curves. Rather than
considering individual curves, he studied the complexity of
families of curves under translations of the source.

More precisely, let $X$ be a smooth complex projective variety
endowed with a Hermitian metric, and let $d_X$ be the induced
distance. Write $\Hol(\C,X)$ for the space of holomorphic maps
with the compact-open topology. For each $c>0$, the space of Brody curves
\[
 \B_c(X)=\{f\in\Hol(\C,X):\sup_{z\in\C}|df(z)|\le c\}
\]
is compact in the compact-open topology and carries a continuous
action of $\C=\R^2$ given by
\[
 (T^u f)(z)=f(z+u).
\]
We write $\B_0(X)$ for the constant curves.
Mean dimension, introduced by Gromov \cite{Gro} and further
developed by Lindenstrauss and Weiss \cite{LW}, measures the
asymptotic number of real parameters per unit area needed to
describe a curve in this dynamical system. A fundamental question is how this invariant reflects
the algebraic geometry of the target variety $X$.

A rational curve in $X$ is the image of a nonconstant morphism
$\PP^1\to X$. Gromov's interpolation construction
\cite[Example~3.5.1, p.~398]{Gro} produces a family of Brody curves
in $\PP^1$ with a common derivative bound and one independent complex
parameter at each point of a sufficiently sparse lattice. By restricting
the parameters to a small disk, one can retain their independence
after composition with a nonconstant morphism $\PP^1\to X$.
Rescaling the source then gives positive mean dimension for
$\B_c(X)$ for every $c>0$ (see Section~\ref{sec:topproof}). In 1999,
Gromov conjectured the converse.

\begin{conjecture}[Gromov {\cite[Conjecture~0.6.3, p.~329]{Gro}}]
Let $X$ be a complex projective manifold and let $c>0$. Then
\[
 \mdim(\B_c(X),\C)>0
 \quad\Longleftrightarrow\quad
 X\text{ contains a rational curve}.
\]
\end{conjecture}

For projective space, Matsuo and Tsukamoto
\cite[Theorems~1.6 and~1.7]{MT} obtained lower bounds for mean
dimension by deforming nondegenerate Brody curves. Tsukamoto
\cite[Theorem~1.2]{Tcp} subsequently proved that, with respect to
the Fubini--Study metric, $\mdim(\B_1(\PP^n),\C)$ equals $2(n+1)$
times the maximal energy density.

The variational inequalities of Lindenstrauss and Tsukamoto
\cite[Corollary~3.13]{LT} for $\Z$-actions and Tsukamoto
\cite[Theorem~1.3]{Tvar} for $\R^d$-actions suggest approaching
Gromov's conjecture through invariant measures. To locate the
geometric source of mean dimension, we need to select ergodic
measures that give zero mass to prescribed invariant subsets.
For this purpose we develop the method of our work on open tower
decompositions \cite{LWW}.

Our first result resolves Gromov's conjecture and gives a
measure-theoretic characterization. Equip $\B_c(X)$ with the compatible
metric
\[
 d(f,g)=\max_{z\in[0,1]^2}d_X(f(z),g(z)).
\]
A \emph{stationary law} is a translation-invariant Borel probability
measure on $\B_c(X)$. We write $\ur(d,\nu)$ and $\lr(d,\nu)$ for
the upper and lower rate-distortion dimensions of such a law $\nu$
(Section~\ref{sec:measure}).

\begin{mainthm}\label{t:main}
Let $X$ be a smooth complex projective variety. For every
$c>0$, the following conditions are equivalent.
\begin{enumerate}
\item $X$ contains no rational curve.
\item $\mdim(\B_c(X),\C)=0$.
\item Every stationary law $\nu$ on $\B_c(X)$ satisfies
$\ur(d,\nu)=0$.
\end{enumerate}
\end{mainthm}

The main difficulty is (i)$\Rightarrow$(iii), which follows from
Theorem~\ref{t:law} and ergodic decomposition. The implication
(iii)$\Rightarrow$(ii) follows from \cite{Tvar}, or directly from
Proposition~\ref{p:tower}.
The map $f(z)\mapsto f(cz)$ identifies $\B_1(X)$ with $\B_c(X)$
and takes translation by $cu$ on the first space to translation
by $u$ on the second. Hence
\[
 \mdim(\B_c(X),\C)=c^2\mdim(\B_1(X),\C).
\]
Positivity is therefore independent of the derivative bound and,
by uniform comparison, of the Hermitian metric. The equivalence fails for general compact Hermitian manifolds: Tsukamoto \cite[Proposition~6.2]{Tdef} constructed a
compact Hermitian manifold without rational curves whose space of
Brody curves has positive mean dimension.

\subsection[Localization and ergodic measure selection]{Localization and ergodic measure selection}

Theorem~\ref{t:main} characterizes the positivity of mean
dimension, but does not identify the part of the target
variety responsible for it. A localization result in this
direction was obtained by Tsukamoto
\cite[Theorem~1.15]{Tenergy}. He showed that the mean
dimension of the space of Brody curves in a compact connected
K\"ahler manifold is entirely carried by the curves
contained in the locus where the differential of the
Albanese map fails to be injective. His argument applies also
to any closed invariant subfamily: the curves whose images are not
contained in this locus form a space of finite covering dimension
by \cite[Lemma~5.1]{Tenergy} and the countable sum theorem. One can
then apply \cite[Proposition~4.9]{Tenergy} to the lattice action.

For example, let $A=\C^2/\Gamma$ be an abelian surface
with a flat Hermitian metric. By Liouville's theorem,
every Brody curve in $A$ is of the form $f(z)=x+zv$.
Thus $\B_c(A)$ has zero mean dimension, although
nonconstant curves have positive energy density.
Let $\pi:\widetilde A\to A$ be the blowup at one point,
with exceptional curve $E\simeq\PP^1$.
The space $\B_c(\widetilde A)$ has positive mean dimension,
and every rational curve in $\widetilde A$ is contained in $E$.
Here $\pi$ is the Albanese map up to translation, and its
differential fails to be injective precisely on $E$. Thus the
above result of Tsukamoto shows that restricting any closed
invariant family to the curves with image in $E$ leaves its
mean dimension unchanged. In contrast, if the Albanese map is
constant, its degeneracy locus is the whole variety in positive
dimension, so this localization gives no further information.
Can the mean dimension of an arbitrary closed invariant family
be computed entirely from the subfamilies with image in loci
swept out by rational curves?

There is another feature of this example: all Brody curves
in $E$ have the same projection under $\pi$. Thus the
degrees of freedom carried by these curves become invisible
after projection to $A$. This raises a further question:
how does the complexity of a family of Brody curves
behave under a morphism of the target varieties?

Given a closed invariant family $M\subset\B_c(X)$ and
a morphism $\psi:X\to L$ to a smooth projective variety,
consider the induced factor map
\[
 p:M\to p(M),\qquad p(f)=\psi\circ f.
\]
We ask whether the dynamical degrees of freedom remaining
after prescribing the factor curve are entirely accounted
for by rational curves contracted by $\psi$.

To formulate this question, we use the fiberwise definition of
relative mean dimension as in Tsukamoto \cite{Thur}, here for
the plane action.
Write $\square_N=[0,N)^2$ and
\[
 d_N(f,g)=\sup_{u\in\square_N}d(T^uf,T^ug).
\]
For a compact metric space $(K,\delta)$, let
$\Widim_\eps(K,\delta)$ be the least dimension of a finite
polyhedron into which $K$ admits a continuous map whose fibers
all have $\delta$-diameter less than $\eps$.
The relative mean dimension of $p$ is defined by
\begin{equation}\label{e:width}
 D(M\mid p)=\lim_{\eps\downarrow0}\lim_{N\to\infty}
 \frac{1}{N^2}\sup_{g\in p(M)}
 \Widim_\eps(M\cap p^{-1}(g),d_N).
\end{equation}
For a closed invariant subset $M'\subset M$, we write
$D(M'\mid p)$ for the relative mean dimension of the
corresponding restriction. In particular, for a constant
factor, $D(M\mid p)=\mdim(M,\C)$.

Fix a projective embedding of $X$. Let $\mathscr H$ be the countable
family of irreducible components of the spaces of morphisms
$\PP^1\to X$ of positive degree, taken over all degrees. For
$H\in\mathscr H$ put
\[
 Y_H=\overline{\bigcup_{\varphi\in H}\varphi(\PP^1)}^{\,\mathrm{Zar}},
 \qquad M_H=\{f\in M:f(\C)\subset Y_H\}.
\]
Each $M_H$ is closed and invariant. Let $\mathscr H_\psi$ consist
of the components parametrizing rational curves contracted by
$\psi$, a property constant on each component by the degree of
the pullback of an ample line bundle on $L$. Empty systems and
empty suprema of nonnegative numbers are assigned value zero.

\begin{mainthm}\label{t:loc}
For every closed invariant $M\subset\B_c(X)$,
\[
 \mdim(M,\C)=\sup_{H\in\mathscr H}\mdim(M_H,\C).
\]
More generally, for the factor map $p$ induced by a
morphism $\psi:X\to L$, we have
\[
 D(M\mid p)=\sup_{H\in\mathscr H_\psi}D(M_H\mid p).
\]
\end{mainthm}

For the blowup considered above, Theorem~\ref{t:loc} recovers, for
\emph{every} closed invariant $M\subset\B_c(\widetilde A)$,
\[
 \mdim(M,\C)=\mdim\bigl(\{f\in M:f(\C)\subset E\},\C\bigr).
\]
Nonconstant Brody curves can nevertheless lie outside $E$:
for a product of elliptic curves, the universal covers of slices
avoiding the blowup center give such examples after rescaling.
More generally, on an irreducible non-uniruled projective surface,
each $Y_H$ is a single rational curve. Thus one can compute the mean
dimension by considering one rational curve at a time.

For a possibly singular subvariety $V\subset X$, let $\B_c(V)$
consist of the curves in $\B_c(X)$ with image in $V$, and use
$p(f)=\psi\circ f$ on this family.

\begin{cor}\label{c:singular}
Let $V\subset X$ be a reduced projective subvariety.
Then $D(\B_c(V)\mid p)>0$ if and only if
$V\cap\psi^{-1}(\ell)$ contains a rational curve for some $\ell\in L$.
\end{cor}

Levin's union theorem \cite[Theorem~1.1]{Lev} computes the mean
dimension of a $\Z$-system from a countable cover by closed
invariant subsets. For another proof see the joint work of the
first author with Gutman, Levin and Meyerovitch \cite[Theorem~D]{GLLM}.
In Theorem~\ref{t:loc}, the sets $M_H$ need not cover $M$.
What condition on ergodic measures suffices in place of a cover?

In \cite{LWW} we established an open tower decomposition for
homeomorphisms without assuming the marker property. We adapt
that method to obtain a relative criterion for localization.
Let $G=\Z^r$ or $\R^r$, $r\ge1$, and let $p:M\to N$ be a
continuous equivariant map between compact metrizable $G$-systems
with $M\ne\varnothing$.
Fix a compatible metric $d$ on $M$ and a countable family of
closed invariant sets $L_i\subset M$. Write $\mathcal M_{\rm e}(M)$
for the ergodic invariant probability measures and $\lr(d,\mu\mid p)$
for the lower rate-distortion dimension conditional on the entire
factor point. Corollary~\ref{c:localization} gives
\[
 D(M\mid p)\le
 \max\left\{\sup_i D(L_i\mid p),\
 \sup_{\substack{\mu\in\mathcal M_{\rm e}(M)\\
                  \mu(\bigcup_i L_i)=0}}
       \lr(d,\mu\mid p)\right\}.
\]
Indeed, if $\sup_i D(L_i\mid p)<D(M\mid p)$, then for every
$0\le a<D(M\mid p)$, Theorem~\ref{t:selection} gives a single
ergodic measure $\mu$ with $\mu(L_i)=0$ for all $i$ and
$\lr(d,\mu\mid p)>a$. Thus $D(M\mid p)=\sup_i D(L_i\mid p)$
whenever every ergodic measure of positive lower conditional
rate-distortion dimension gives full mass to some $L_i$.

\subsection{Geometry of stationary entire curves}

For Brody curves, a fixed sampling grid detects the conditional
rate-distortion dimensions (Lemma~\ref{l:grid}). If the relative
formula in Theorem~\ref{t:loc} fails, Proposition~\ref{p:tower}
therefore gives a plane-ergodic law on $M$ with positive
conditional entropy growth and zero mass on every $M_H$,
$H\in\mathscr H_\psi$. To rule out such a law, we show that
the Zariski closure of the image of a typical curve is swept
out by rational curves contracted by $\psi$.

Sampling a curve from an invariant measure on $\B_c(X)$
gives a stationary random Brody curve. For the geometric
arguments we work more generally with stationary random
holomorphic maps $f:\C\to X$ of finite mean area,
\[
 \E\int_{[0,1]^2}|df|^2\dA<\infty.
\]
This weaker condition allows us to lift curves to resolutions
without requiring a uniform derivative bound
(Section~\ref{sec:field}). We call a translation-invariant Borel
probability measure on $\Hol(\C,X)$ a stationary law, and a
\emph{Brody law} if it is supported on some $\B_c(X)$. Stationarity and ergodicity
refer to the plane action unless otherwise stated.

Fix a smooth embedding $\iota:X\hookrightarrow\R^b$ and a finite
set $S\subset\C$. For $\Lambda=\latt$ consider the stationary
lattice process
\[
 U_j(a)=\big(\lfloor 2^j\iota(f(a+s))\rfloor\big)_{s\in S},
 \qquad a\in\Lambda.
\]
Here $j$ is a nonnegative integer and the integer part is taken
coordinatewise. For a stationary
$\Lambda$-process $U$ of finite one-site entropy, write
\[
 h(U)=\lim_{N\to\infty}N^{-2}H(U|_{\Lambda_N}),
 \qquad \Lambda_N=\Lambda\cap\square_N.
\]
We use base two for entropy and mutual information and natural
logarithms in complex analysis. Put
\begin{equation}\label{e:beta}
 \beta=\limsup_{j\to\infty}h(U_j)/j.
\end{equation}
For fixed $S$, changing the smooth embedding affects $h(U_j)$ by at
most $O(1)$, since a quantization cell on $X$ for either embedding
meets only a uniformly bounded number of cells for the other. For Brody laws, Lemma~\ref{l:grid} gives a single finite
set $S$, depending only on the target, metric and derivative bound,
for which $\beta=\ur(d,\nu)$.

We first state the geometric conclusion in the absolute case.

\begin{mainthm}\label{t:law}
Let $f:\C\to X$ have a stationary ergodic law of finite
mean area, and let
\[
 Y=\overline{f(\C)}^{\,\mathrm{Zar}}
\]
be the almost surely constant Zariski closure of its image.
If $\beta>0$ for some finite set of sample offsets, then $Y$ is uniruled:
through a general point of $Y$ passes a rational curve in $Y$.
\end{mainthm}

Theorem~\ref{t:law} supplies the geometric conclusion needed
for absolute localization. To locate rational curves contracted
by $\psi$, we instead consider the conditional entropy rate
of the samples given the factor curve. Exact observations of
the factor suffice for Theorem~\ref{t:loc}, but we also treat
quantized observations at the same precision. This will allow
us to study information loss under morphisms.

For jointly stationary processes of finite one-site entropy put
$h(U\mid V)=h(U,V)-h(V)$; for a $\Lambda$-invariant $\sigma$-field
$\mathcal D$ put
\[
 h(U\mid\mathcal D)=\lim_{N\to\infty}N^{-2}
 H(U|_{\Lambda_N}\mid\mathcal D).
\]
We condition either on the $\sigma$-field generated by the entire
factor curve $\psi\circ f$ or on its quantized observations
$U_j^\psi$, defined as for $U_j$ using a smooth Euclidean embedding
of $L$ and one of the following choices of sample offsets:
\begin{enumerate}
\item For a Brody law, use the grid of Lemma~\ref{l:grid} for $L$
with speed bound $c\sup_X\|\dd\psi\|$.
\item For a law of finite mean area, fix a projective embedding of
$L$ and use one representative of each of $t$ distinct cosets of
$\Lambda$ in $\C$, where
\[
 t>2e_{\psi f},\qquad
 e_{\psi f}=\E\int_{[0,1)^2}(\psi\circ f)^*\omega_{\rm FS}.
\]
The Fubini--Study form is normalized to have integral one on a line.
\end{enumerate}

In fact, we obtain more than a covering by contracted
rational curves: an algebraic fibration on an auxiliary
model with rationally connected general fibers and a lower
bound on the degree of their tangent spaces in terms of
conditional entropy growth.

Recall that a projective variety is \emph{rationally
connected} if two general points can be joined by a rational
curve (we include a point). Here ``general'' and ``very
general'' refer to the complement of a proper Zariski
closed subset and of a countable union of such subsets,
respectively. We call a morphism \emph{generically immersive}
if its differential is injective at a general point.

\begin{mainthm}\label{t:relative}
Let $\psi:X\to L$ be a morphism of smooth complex projective
varieties. Let $f:\C\to X$ have a stationary ergodic law of finite
mean area with almost sure Zariski image closure $Y$. Let $\beta_*$ denote
either of the quantities
\[
 \limsup_{j\to\infty}\frac{h(U_j\mid\psi\circ f)}j,
 \qquad
 \limsup_{j\to\infty}\frac{h(U_j\mid U_j^\psi)}j,
\]
where the first conditions on the entire factor curve and the
second uses a grid satisfying \textup{(i)} or \textup{(ii)} above
under the corresponding hypotheses.

If $\beta_*>0$, there are smooth projective varieties $Z,B$ and
morphisms
\[
 X\xleftarrow{\ q\ }Z\xrightarrow{\ p\ }B
\]
with $q(Z)=Y$ and $p$ surjective with connected fibers. A general
fiber $F$ of $p$ has positive dimension and is rationally connected.
The map $\psi q$ is constant on $F$, and $q|_F$ is generically
immersive. In particular, $Y$ is swept out by rational curves
contracted by $\psi$.

Moreover, $f=q\circ y$ for a stationary lift $y$ of finite mean
area, measurable in $f$ and with almost surely Zariski dense image
in $Z$. Let $A$ be the tangent space to the
fiber of $p$ at the generic point of $Z$. With degrees and slopes
taken along the law as in Section~\ref{sec:degrees}, we have
\[
 \pmin(A)>0,\qquad
 \frac{\beta_*}{2}\le\deg A\le r\,\pmax(q^*T_X),
 \qquad r=\dim F=\dim q(F).
\]
The same inequalities hold for the generic vertical tangent space
on every smooth projective birational model over $Z$, with the
lifted curve and the induced morphisms.
\end{mainthm}

The degree of $A$ is the mean first Chern number per unit area,
computed using the tautological subbundle on the Grassmann graph
of the vertical tangent planes. Taking $L$ to be a point gives
Theorem~\ref{t:law}, which, together with the variational
inequality and ergodic decomposition, yields
Theorem~\ref{t:main}. For Theorem~\ref{t:loc}, the law selected
above must have $Y\subset Y_H$ for some $H\in\mathscr H_\psi$
by countability and the Baire category theorem. This contradicts
its avoidance of every $M_H$.

To see how entropy enters the proof, consider two samples
that agree on prescribed observations. By conditional resampling
we obtain a nonzero holomorphic variation as a limit of their
normalized differences. A stationary Jensen estimate relates the
cost of ruling out such variations to the degrees of the tangent
directions. The main issue
is that these directions can depend on the entire sample.
We show that after finitely many steps they are tangent to the
fibers of an algebraic map. We then use logarithmic tangent
bundles to transfer the slope bound to the vertical foliation
and deduce rational connectedness from the criterion of
Campana and P\u{a}un \cite{CP}.

While the covering conclusion suffices for localization, the
fibration, degree estimates and quantized version of the
theorem lead to further geometric and information-theoretic
applications.

\subsection{Entropy bounds and geometric rigidity}

Theorem~\ref{t:law} already places a restriction on laws of
positive entropy growth: on a non-uniruled
variety, a stationary ergodic law of finite mean area with
almost surely Zariski dense image has $\beta=0$ for every finite
set of sample offsets.
For the blowup $\widetilde A$ above, any ergodic Brody law of
positive upper rate-distortion dimension has image closure
exactly $E$ almost surely. More generally, on a non-uniruled
variety, the rate-distortion dimensions of a stationary Brody
law are controlled by the mass of the singular part of its
one-point marginal. In particular, both vanish if this marginal
is absolutely continuous with respect to a smooth volume
(Corollary~\ref{c:singular-mass}).

The degree estimates in Theorem~\ref{t:relative} relate the
\emph{size} of the conditional entropy growth to the geometry
of the rationally connected fibers. Fix a projective embedding
$X\subset\PP^n$ and put
$e_f=\E\int_{[0,1)^2}f^*\omega_{\rm FS}$. Tsukamoto's Ruelle
inequality \cite[Theorem~2.4]{Tbrody} bounds the upper
rate-distortion dimension of a stationary law on $\B_1(\PP^n)$
with the Fubini--Study metric by $2(n+1)e_f$. In our setting the ambient dimension $n$ is
replaced by the dimension $r$ of the rationally connected fiber
(Corollary~\ref{c:rank}):
\[
 \beta_*\le 2(r+1)e_f.
\]
For $\beta_*>0$, this gives the lower bound
$r\ge\beta_*/(2e_f)-1$. Moreover, if $\beta_*>2re_f$,
then $q$ maps a general fiber birationally onto a linear
$\PP^r$. At equality in the displayed bound, $Y$ itself
is a linear $\PP^r$ and $\psi$ is constant on $Y$.

Conversely, the canonical geometry of the image closure
gives an upper bound on information growth. Let $Z_0\to Y$
be the resolution used in Theorem~\ref{t:relative}, with
$H_0$ the pullback of the hyperplane bundle, and for a
very general fiber $F$ put $H_F=(q|_F)^*\OO_X(1)$.
Writing
\[
 \tau(W,H)=\inf\{t\ge0:K_W+tH\text{ is pseudo-effective}\}
\]
for the pseudo-effective threshold, we obtain, when
$\beta_*>0$,
\[
 \beta_*\le 2\tau(F,H_F)e_f\le 2\tau(Z_0,H_0)e_f
 \qquad\text{(Corollary~\ref{c:threshold}).}
\]
In particular, if the given embedding realizes $Y$ as a smooth
hypersurface of degree $d$ in a linear $\PP^{l+1}$, then
\[
 \beta\le 2\max\{l+2-d,0\}\,e_f.
\]
A smooth quartic surface containing a line thus has a Brody
curve space of positive mean dimension, although $\beta=0$
for every stationary ergodic law of finite mean area with
Zariski dense image in the surface.

Returning to topological mean dimension, the fiber dimension
and rigidity estimates improve a previous bound of Tsukamoto.
Let $e(M)$ be the supremum of $e_f$ over stationary laws on $M$.
If $V\subset X$ is an irreducible projective subvariety of
dimension $l\ge1$ which is not a linear space, then every
closed invariant family $M\subset\B_c(V)$ satisfies
\[
 \mdim(M,\C)\le 2l\,e(M)
 \qquad\text{(Corollary~\ref{c:hierarchy}).}
\]
For the full family at unit Fubini--Study speed, this reduces
the coefficient $4l$ in \cite[Theorem~1.5, p.~31]{Tenergy}
to $2l$. The equivalence of $e(M)$ with the supremum of
Tsukamoto's mean energy is proved in Section~\ref{sec:fibers}.

The rigidity statement in Corollary~\ref{c:rank} also gives
a finer localization of relative mean dimension.
For each positive integer $k$, if $D(M\mid p)>2k e(M)$,
then
\[
 D(M\mid p)=
 \max\left\{
 D(M_{1,k}\mid p),\
 \sup_{d\ge1}D(M_{d,k+1}\mid p)
 \right\}.
\]
Let $R_d(x)$ be the Zariski closure of the union of all
$\varphi(\PP^1)$ containing $x$, where $\varphi:\PP^1\to X$
has degree $d$ and $\psi\circ\varphi$ is constant. The family
$M_{d,k}$ consists
of curves in $M$ whose images lie in the Zariski closure of
$\{x\in X:\dim R_d(x)\ge k\}$ (Corollary~\ref{c:hierarchy}).

\subsection{Information preservation and sampling}

We now consider a complementary question: how much information
about an entire curve is retained under partial observations,
whether by a morphism or by sampling its values?

Let $\nu$ be a stationary Brody law and $\lambda_\nu$ the
distribution of $f(0)$. If
$\lambda_\nu(\bigcup_{H\in\mathscr H_\psi}Y_H)=0$, then on the
grids of Lemma~\ref{l:grid} we have
\[
 h_\nu(U_j)=h_\nu(U_j^\psi)+o(j).
\]
Thus $\nu$ and its factor law have the same lower and upper
rate-distortion dimensions. This holds for every $\nu$ if no
fiber of $\psi$ contains a rational curve, in particular if
$\psi$ is finite. Corollary~\ref{c:preserve} also bounds the
loss in either dimension when the union has positive mass.

Even with the identity morphism, a finite density of samples
can suffice. A stationary version of Tsukamoto's
discretization lemma \cite[Lemma~2.1]{Tenergy}, together with
its quantitative counterpart from Theorem~\ref{t:relative},
is given in Corollary~\ref{c:sampling}. For a stationary ergodic
random entire curve of finite mean area, its exact values on
any fixed union of $t$ distinct translates of $\Lambda$ with
$t>2e_f$ determine the curve almost surely. At precision
$2^{-j}$, these samples leave only $o(j)$ bits per unit area of
conditional entropy for any other fixed finite set of sample
offsets at the same precision.

One can choose a single law for many morphisms. Given
$0\le a,s<\mdim(M,\C)$, we exclude all $M_H$ of mean dimension
at most $a$ and obtain an ergodic law of lower rate-distortion
dimension greater than $s$. Both its rate-distortion dimensions
are preserved under every morphism $\psi$ for which
$\mdim(M_H,\C)\le a$ for all $H\in\mathscr H_\psi$
(Corollary~\ref{c:simult}).

The same methods apply to observations of a different kind, namely
intersections with algebraic divisors. In our subsequent work, we obtain a refinement of Tsukamoto's Ruelle inequality and describe
the information carried by hyperplanes for equality measures. We also study general divisors. For example, on a smooth
projective surface two smooth connected transverse members of $|mH|$,
where $H$ is very ample and $m\ge3$, suffice to recover both rate-distortion
dimensions of a stationary Brody law whose curves are almost surely
not contained in their union. On a non-uniruled smooth projective
surface, a single reduced divisor suffices for all such laws if and
only if every rational curve not contained in the divisor meets it
in at least two points on its normalization.

\medskip

\noindent\textbf{The paper is organized as follows.}
Section~\ref{sec:measure} proves the ergodic selection theorem
and reduces Theorems~\ref{t:main} and~\ref{t:loc} to
Theorems~\ref{t:law} and~\ref{t:relative}. In
Sections~\ref{sec:degrees}--\ref{sec:stable} we develop the
degree estimates and construct positive tangent directions by
conditional resampling. Section~\ref{sec:algebra} shows that
these directions define an algebraic fibration.
In Section~\ref{sec:fibers} we prove rational connectedness,
establish the entropy and rigidity estimates, and give a
shorter argument in low dimension. Section~\ref{sec:applications}
treats sampling and factors. Appendix~\ref{sec:bergman}
gives an alternative proof of rational connectedness and the
bound in terms of the adjoint threshold using relative Bergman
metrics.

\section[Ergodic selection and localization]{Ergodic selection and localization}\label{sec:measure}

We first prove the ergodic selection theorem used in
Section~\ref{sec:start}. The point is to obtain a lower bound at
all sufficiently fine scales for one ergodic measure while
excluding countably many subsystems. For Brody curves we then
express this bound in terms of samples on a fixed grid.

\subsection[Relative mean dimension and ergodic selection]{Relative mean dimension and ergodic selection}

Let $G=\Z^r$ or $\R^r$, $r\ge1$, and let $p:M\to N$ be a
continuous equivariant map between compact metrizable $G$-systems,
with $M\ne\varnothing$. Write $T$ for both actions and fix a
compatible metric $d$ on $M$. In the general argument we use
\[
 \Lambda=\Z^r,\qquad \square_n=[0,n)^r\cap G,\qquad
 \Lambda_n=[0,n)^r\cap\Lambda,\qquad \Delta=\square_1.
\]
Block side lengths are positive integers unless specified
otherwise. Haar measure gives $\Delta$ mass one. We write $\mathcal M(M)$
and $\mathcal M_{\rm e}(M)$ for the invariant and ergodic
probability measures, respectively.

Put $d_n(x,x')=\sup_{u\in\square_n}d(T^ux,T^ux')$. For a closed
invariant set $L\subset M$ we use \eqref{e:width} in the form
\[
 D(L\mid p)=\lim_{\eps\downarrow0}\lim_{n\to\infty}
 \frac{1}{n^r}\sup_{g\in N}
 \Widim_\eps(L\cap p^{-1}(g),d_n).
\]
We set $\Widim_\eps(\varnothing,d_n)=0$.
The inner limit equals the infimum over positive integers $n$.
Indeed, tile a large cube by translates of $\square_m$ and use
unit cubes on the boundary. On a fixed fiber the factor point
of each translated block is prescribed, so we can take the
product of the corresponding width maps. For $G=\R^r$ comparison
with adjacent integer cubes gives the same limit for real side
lengths. Uniform equivalence of compatible metrics gives metric
independence after the outer limit.

For integer $n$ the block metric of $d_1$ on $\Lambda_n$ is $d_n$.
Since $|\bigcup_{m<n}(\Lambda_n-\Lambda_m)|\le 2^rn^r$, these
cubes form a tempered F\o lner sequence. For $L\ne\varnothing$,
applying the fiber formula of Qu, Liang and Zhang
\cite[Theorem~1.4]{QLZ} to the lattice factor $L\to p(L)$
identifies $D(L\mid p)$ with the supremum of the lower mean
dimensions of its fibers along these cubes. For homeomorphisms
see Tsukamoto \cite[Proposition~1.1]{Thur}. We work directly
with the displayed definition.

For $\mu\in\mathcal M(M)$ and $\eps>0$ put
\[
 R_\mu(\eps\mid p)=
 \lim_{n\to\infty}\frac{1}{n^r}\inf_{(F,Z)} I(F;Z\mid p(F)),
\]
where $F$ has law $\mu$, $Z$ takes values in $L^1(\square_n,M)$
and the infimum is subject to
\[
 \frac{1}{n^r}\E\int_{\square_n}d(T^uF,Z_u)\,\dd u<\eps .
\]
The entire factor point is available to both encoder and decoder.
For a constant factor we write $R_\mu(\eps)$, as in
\cite[\S2.3]{Tvar}. All information quantities are in bits.

Here too the limit equals the infimum over integer block sizes.
On the translates of $\square_m$ use copies of a fixed test
channel applied to the translated inputs, independently given
$F$. The chain rule and this conditional independence bound the
total conditional mutual information by the sum of the block
costs. Each full block has the same cost, since $p(T^aF)$ and
$p(F)$ determine each other. A finite $\eps/2$-net for $d_1$
gives a bounded cost per boundary unit cube. Letting the large
side length tend to infinity at fixed $m$ proves the assertion
(cf.~\cite[Lemma~2.17]{Tvar}).
We denote the lower and upper limits of
$R_\mu(\eps\mid p)/\log_2(1/\eps)$ as $\eps\downarrow0$ by
$\lr(d,\mu\mid p)$ and $\ur(d,\mu\mid p)$, omitting $p$ for
a constant factor.

For $G=\Z$, Wang and Wu \cite[\S4.2 and Corollary~1.4]{WW}
studied conditional rate-distortion dimension and established
variational inequalities under the marker property.
Since their conditional mean dimension dominates the fiberwise
relative mean dimension used here, their result gives
\[
 D(M\mid p)\le
 \sup_{\mu\in\mathcal M(M)}\lr(d,\mu\mid p)
\]
under that assumption.

For a homeomorphism and a constant factor, the ergodic lower
bound with an empty list below is proved in
\cite[Theorem~2.7]{LWW}.
Here we remove the restriction to a constant factor,
allow higher-rank discrete and continuous actions, and
select an ergodic measure giving zero mass to a prescribed
countable family of subsystems of uniformly smaller relative
mean dimension.

\begin{theorem}\label{t:selection}
Let $L_i\subset M$ be closed invariant sets, finitely or countably
many, and put $E=\bigcup_i L_i$. Suppose that
\[
 A:=\sup_i D(L_i\mid p)<D(M\mid p).
\]
For each $0\le a_0<D(M\mid p)$ there exists
$\mu\in\mathcal M_{\rm e}(M)$ such that
\[
 \mu(E)=0,\qquad \lr(d,\mu\mid p)>a_0 .
\]
The list may be empty, in which case $A=0$.
\end{theorem}

The threshold $a_0$ can approach $D(M\mid p)$ however small
the gap between $A$ and $D(M\mid p)$.

\begin{cor}\label{c:localization}
Let $E=\bigcup_i L_i$ for any finite or countable family of
closed invariant sets. Then
\[
 D(M\mid p)\le
 \max\left\{\sup_i D(L_i\mid p),\
 \sup_{\substack{\mu\in\mathcal M_{\rm e}(M)\\\mu(E)=0}}
       \lr(d,\mu\mid p)\right\}.
\]
In particular, if every ergodic measure of positive lower
conditional rate-distortion dimension gives full mass to some
$L_i$, then
\[
 D(M\mid p)=\sup_i D(L_i\mid p).
\]
\end{cor}
\begin{proof}
Put $A=\sup_i D(L_i\mid p)$. By monotonicity $A\le D(M\mid p)$.
If the inequality is strict, Theorem~\ref{t:selection} shows
that the second supremum is at least $D(M\mid p)$, by taking
$a_0$ arbitrarily close to $D(M\mid p)$ from below. Under the
last hypothesis the second supremum is zero, so $A=D(M\mid p)$.
\end{proof}

For example, if $G=\Z^r$, the equality holds whenever each
ergodic measure giving $E$ zero mass has finite entropy relative
to $p$. Indeed, a finite partition of mesh less than $\eps$
gives a reconstruction by representatives of its atoms.
Its conditional entropy rate bounds $R_\mu(\eps\mid p)$ from
above and is bounded by the relative entropy of the action.
This bound may depend on $\mu$.

\subsection[Proof of the selection theorem]{Proof of the selection theorem}\label{sec:tower}

We shall use the affinity of lattice entropy rates. For a
stationary process $U$ with finite one-site entropy write
\[
 h_\nu(U\mid p)=\lim_{n\to\infty}
      n^{-r} H_\nu(U|_{\Lambda_n}\mid p).
\]
Here $p$ may also denote the factor on a stationary extension.
If $\nu$ is disintegrated over an invariant random variable
with values in a standard Borel space into stationary laws $\xi$
with distribution $\mathfrak e$, then
\begin{equation}\label{e:affinity}
 h_\nu(U\mid p)=\int h_\xi(U\mid p)\,\dd\mathfrak e(\xi).
\end{equation}
Indeed, further conditioning a block on a finite partition of
the invariant variable changes its entropy by at most the entropy
of that partition. The rate is therefore unchanged. Increase
these partitions to generate the conditioning field. The rate
for each partition is the infimum of normalized block entropies
by tiling. Interchanging the two infima gives the same rate
after conditioning on the whole variable. Now integrate the
conditional block entropies over $\xi$ and use dominated
convergence with the integrable bound $H_\xi(U(0))$ per site.
This applies also to constant factors, to sublattices and to
disintegration over the ergodic components of the full $G$-action.

\begin{proof}[Proof of Theorem~\ref{t:selection}]
On a fiber of large width, every sufficiently fine grid forces
some orbit word to meet many coordinate cuts. We modify the words
near the sets $L_i$. For almost every choice of grid shifts,
the number of hits on the modified tiles is then at most $A$
times their volume, up to a small error. The remaining hits let
us recover the corresponding shifts to arbitrary precision
away from the excluded sets.

Repeat the list so that each member occurs infinitely often,
taking $L_i=\varnothing$ for all $i$ if the list is empty.
Choose $u<D(M\mid p)$ and $\delta>0$ such that
\[
 u-4\delta>\max(a_0,A).
\]
Fix $\eps>0$ so that for every sufficiently large $n$ some
fiber $M_g=p^{-1}(g)$ satisfies $\Widim_\eps(M_g,d_n)>un^r$.
We use the compatible metric
\[
 \rho(x,x')=\int_\Delta d(T^v x,T^v x')\,\dd v .
\]
It separates points by continuity at the identity and induces
the given topology by compactness. Unless otherwise specified,
Lipschitz bounds in this proof refer to $\rho$. Choose a
Lipschitz map $v:M\to[0,1/2]^b$ and $0<\tau<1/8$ such that
\begin{equation}\label{e:separate}
 |v(x)-v(x')|_\infty\le4\tau\quad\Longrightarrow\quad d_1(x,x')<\eps.
\end{equation}
Rescaled distances to a sufficiently fine finite $\rho$-net
suffice, since $\rho$ and $d_1$ are uniformly equivalent.
Write $v^{[k]}(x)=(v(T^a x))_{a\in\Lambda_k}$.

\smallskip\noindent
\textit{Step 1. Approximation near $L_i$.}
Fix $i$. For all sufficiently large $k$ there are an open
neighborhood $V_i$ of $L_i$ and a finite family of Lipschitz
maps from $(M,\rho)$ to $([0,1/2]^b)^{\Lambda_k}$ with the following
property. For each $g\in N$ we can choose a map $B_g$ from this
family and a finite union $P_g$ of simplices in the same cube
such that on $M_g\cap V_i$,
\[
 |B_g-v^{[k]}|_\infty<\tau,\qquad
 B_g(M_g\cap V_i)\subset P_g,
 \qquad \dim P_g\le(A+\delta)k^r.
\]

Indeed, choose $\eta>0$ such that the oscillation of $v^{[k]}$
on any set of $d_k$-diameter less than $\eta$ is less than
$\tau/4$. The same $\eta$ works for all $k$ by the uniform
continuity of $v$ with respect to $d$. By the definition of
$D(L_i\mid p)$, for all sufficiently large $k$ and all $g$,
the set $L_i\cap M_g$ admits a
continuous map with fibers of $d_k$-diameter less than $\eta$
into a finite polyhedron of dimension $d'\le(A+\delta)k^r$.

First fix $g$ with $L_i\cap M_g\ne\varnothing$. By compactness,
each point in the image has a neighborhood on whose inverse
image the oscillation of $v^{[k]}$ is less than $\tau/2$.
Pulling back the open vertex stars of a sufficiently fine
subdivision gives a cover with this oscillation bound and
multiplicity at most $d'+1$. Shrink the cover to a finite closed
cover and then take small open neighborhoods of its members in
$M$. We may preserve the multiplicity bound and keep the
oscillation below $\tau$, since the cover is finite.

On a smaller neighborhood of $L_i\cap M_g$, the distances to
the complements of these open sets have sum bounded away from
zero. Use the constant one for a set equal to $M$. Normalizing
by the sum gives Lipschitz weights. Take the weighted average
of one representative word from each open set. The average is
within $\tau$ of $v^{[k]}$ and lies in the convex hull of at
most $d'+1$ representative words. Thus all such averages lie in
a finite union of simplices of dimension at most $d'$. Extend
each coordinate to $M$ by the Lipschitz extension formula and
truncate its values to $[0,1/2]$. If $L_i\cap M_g=\varnothing$,
use a constant map and the empty neighborhood.

Let $U_g$ be the neighborhood of $L_i\cap M_g$ on
which the estimates hold. By compactness, there are open neighborhoods
$W_g$ of $g$ and $V_g'$ of $L_i$ such that
$p^{-1}(W_g)\cap V_g'\subset U_g$. Indeed, the compact set
$\{(p(x),x):x\in M\setminus U_g\}$ is disjoint from
$\{g\}\times L_i$.
Choose a finite subcover of $N$ by the $W_g$'s and take $V_i$
to be the intersection of the corresponding $V_g'$'s. For each
factor point choose the map corresponding to the first member
of this subcover containing that point. In particular the choice
is Borel and constant on each fiber.

\smallskip\noindent
\textit{Step 2. Modification on successive tiles.}
Set $s_0=1$ and $C_0=v$. At stage $i$ choose $k_i$ as in Step~1
so that $k_i$ is a multiple of $s_{i-1}$ and $k_i\ge2s_{i-1}$.
Put $s_i=N_i k_i$, where the positive integers $N_i\ge 8$ are chosen
so that $\sum_i b/N_i^r<\delta$. Tile $\Lambda_{s_i}$ by
$N_i^r$ translates of $\Lambda_{k_i}$ and order the tiles.
Denote their starting sites by $a_q$, $1\le q\le N_i^r$.
The open set
\[
 G_i=\bigcap_{q=1}^{N_i^r}T^{-a_q}V_i
\]
contains $L_i$ by invariance. Hence we can choose an open
neighborhood $O_i$ of $L_i$ such that
\[
 \bigcup_{a\in\Lambda_{s_i}}T^{-a}\overline{O_i}\subset G_i.
\]
Let $\gamma_i:M\to[0,1]$ be a Lipschitz function equal to one
on the left-hand side and supported in $G_i$.
For $L_i=\varnothing$ take $O_i=\varnothing$ and $\gamma_i=0$.

We construct a word $C_i(x)$ on $\Lambda_{s_i}$. On each
aligned $s_{i-1}$-cube starting at $a'$ first write
$C_{i-1}(T^{a'}x)$. Let $P_0$ be the resulting word on tile $q$
with starting site $a=a_q$. Replace $P_0$ on this tile by
\[
 (1-t_q)P_0+t_qP_1,\qquad
 P_1=B_{p(T^ax)}(T^ax),\qquad
 t_q=\min(1,\max(0,N_i^r\gamma_i(x)-q+1)).
\]
Since $p(T^ax)=T^ap(x)$, the choice of map in $P_1$ is fixed
on each fiber of $p$. Thus $C_i$ is continuous on each fiber.
Whenever $t_q>0$, we have $T^ax\in V_i$. By Step~1 and induction,
$\|C_i-v^{[s_i]}\|_\infty\le\tau$. The definition of $t_q$ ensures
that at most one tile uses a strict convex combination
(Figure~\ref{fig:tiles}).
\begin{figure}[htbp]
\centering
\begingroup
\begin{tikzpicture}[x=1.36cm,y=0.72cm,font=\small]
  \foreach \i in {0,...,7}{
    \draw (\i,0) rectangle ++(1,1);
  }
  \foreach \i in {0,1,2}{\node at (\i+.5,.5) {$P_1$};}
  \foreach \i in {4,...,7}{\node at (\i+.5,.5) {$P_0$};}
  \node at (3.5,.5) {\scriptsize $\mathrm{mix}$};
  \draw[|-|] (0,-.32)--node[below] {$t_q=1$} (3,-.32);
  \draw[|-|] (4,-.32)--node[below] {$t_q=0$} (8,-.32);
  \draw[-{Stealth[length=1.5mm]}] (3.5,1.6)--(3.5,1.04);
  \node[above] at (3.5,1.56) {$0<t_4=N_i^r\gamma_i-3<1$};
  \node[right] at (8,.5) {$\cdots$};
\end{tikzpicture}
\caption{The first eight tiles in the chosen order when
$3<N_i^r\gamma_i<4$. Only the fourth tile uses both codes.}
\label{fig:tiles}
\endgroup
\end{figure}
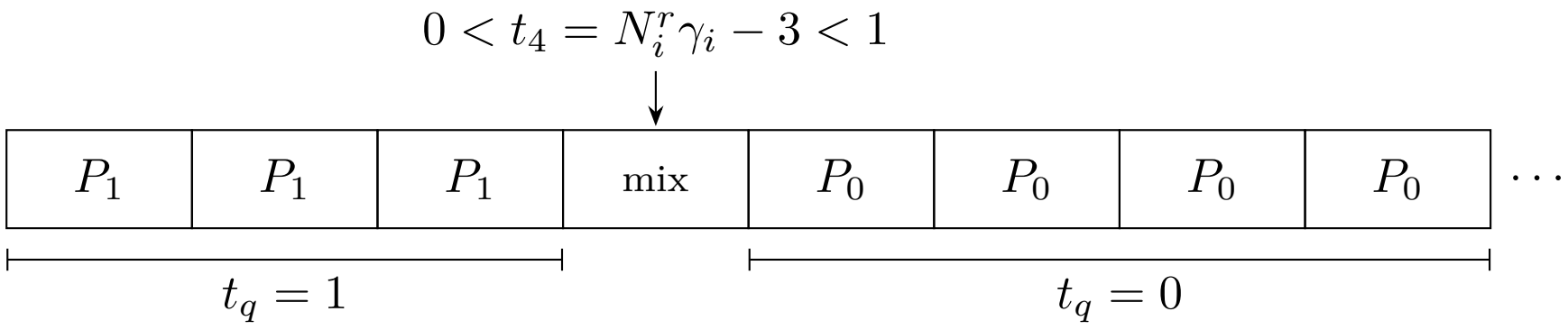

For each sufficiently large $m$ put $n=s_m$ and fix a
fiber $M_g$ with $\Widim_\eps(M_g,d_n)>un^r$. For $1\le i\le m$
and $x\in M_g$, let $T_i(x)$ be the set of sites in $\Lambda_n$
at which all stages after $i$ use $t_q=0$ on the tile containing
the site. Then $T_i\subset T_{i+1}$ and $T_m=\Lambda_n$. On $T_i$
the final word $C_m$ agrees with the aligned copies of $C_i$.
Moreover, if $a\in T_i(x)$ and $i<l\le m$, then $T^ax\notin O_l$.
Indeed, a visit to $O_l$ would force $\gamma_l=1$ at the start
of the corresponding $s_l$-cube, so all its tiles would have
$t_q=1$.

For each site outside $T_i$ consider the last stage at which
$t_q>0$ on the tile containing it. Each later tile is a union
of earlier tiles, so this last stage is the same throughout
the selected tile. The selected tiles thus partition
$\Lambda_n\setminus T_i$. At each stage $l$ at most one tile per
$s_l$-cube has $0<t_q<1$. Thus at most $n^r\sum_l N_l^{-r}$
sites belong to tiles using a strict convex combination at their
last such stage. Allow all $b$ coordinates to vary freely at these
sites. On every other selected tile the word lies in the union
of simplices from Step~1. Taking products, we see that for each fixed value
$T$ of $T_i$ the restrictions of $C_m$ to $\Lambda_n\setminus T$
lie in a finite union of polyhedra of dimension at most
\begin{equation}\label{e:charge}
 c(T)=(A+\delta)(n^r-|T|)+\delta n^r .
\end{equation}
Here finiteness follows from the finite number of tile patterns
and choices of maps for fixed $m$.

For fixed $i$ there are finitely many functions $f_{i,l}$,
$1\le l\le K_i$, independent of $m\ge i$, such that at each
$a\in T_i(x)$ we have $C_m(x)(a)=f_{i,l}(T^a x)$ for some $l$.
Indeed, enumerate the positions in an $s_i$-cube and
the finitely many choices of maps through stage $i$. Include the
zero function for sites outside $T_i$. Once these choices are
fixed, the formula uses only sums, products and truncations of
bounded Lipschitz functions at finitely many translates. Hence for some
nonempty finite $J_i\subset\Lambda$ and $B_i<\infty$,
\begin{equation}\label{e:local-prediction}
 |f_{i,l}(x)-f_{i,l}(x')|_\infty
 \le B_i\max_{v\in J_i}\rho(T^vx,T^vx')
 \qquad(1\le l\le K_i).
\end{equation}

\smallskip\noindent
\textit{Step 3. Simultaneous intersections with grid cuts.}
Fix $h=2^{-\ell}<\tau$ with $\ell$ a positive integer.
For each scalar coordinate $(a,t)\in\Lambda_n\times\{1,\ldots,b\}$
choose a shift $\omega_{a,t}\in\R/h\Z$. We count a hit when
\[
                   C_m(x)(a)_t\bmod h=\omega_{a,t}.
\]
For every choice of the shifts there is an $x\in M_g$ with at
least $\lfloor un^r\rfloor$ hits. Otherwise, by compactness of
$C_m(M_g)$, even sufficiently narrow closed bands about the cuts
would meet each word in fewer than $\lfloor un^r\rfloor$
coordinates. Round each coordinate to the midpoint between
consecutive cuts outside these bands and interpolate linearly
across each band. The resulting continuous map on $M_g$ takes
values in a finite cubical complex of dimension at most
$\lfloor un^r\rfloor-1$, since only coordinates in the bands
can vary within a cell. The change per coordinate is at most
$h$. Two points with the same rounded word have $v^{[n]}$-words
at distance at most $2(\tau+h)<4\tau$. By \eqref{e:separate}
their $d_n$-distance is less than $\eps$, contradicting the
choice of $M_g$.

Give the shifts independent Haar distributions and choose a
joint law of $(x,\omega)$ satisfying this hit bound. Indeed, the
relation is closed in the product of the fixed compact fiber and
the torus of shifts, and projects onto the torus. Approximate
Haar measure by finitely supported probabilities, lift each atom
to the relation and take a weak limit there.

Almost surely, for every $i\le m$ at most $c(T_i)$ hits occur
outside $T_i$. To see this, fix $T_i=T$ in \eqref{e:charge}.
Project each of the indicated polyhedra onto any set of more
than $c(T)$ scalar coordinates and reduce modulo $h$. The image
has Haar measure zero, since the projection has dimension less
than the number of coordinates. Taking the finite union over
all such projections, polyhedra and sets $T$ proves the bound
simultaneously for every possible choice of $x$.

\smallskip\noindent
\textit{Step 4. An ergodic component with many hits.}
Extend $\omega$ to the full lattice by independent Haar shifts
outside $\Lambda_n$. For $a\in\Lambda_n$ put
\[
 \zeta_i(a)=\one_{T_i(x)}(a),\qquad
 z_i(a)=\zeta_i(a) C_m(x)(a).
\]
Set $\zeta_i$ and $z_i$ to zero outside $\Lambda_n$ and
repeat level $m$ for $i>m$.
Average the joint law of $(x,\omega,(\zeta_i,z_i)_{i\ge1})$
over translations by $\Lambda_n$, acting by $T$ on $x$ and by
the shift on all fields. Along a subsequence as $m\to\infty$
these averages converge weakly on the compact product space to
a lattice-invariant law $\nu$. The joint law of $p(x)$ and
$\omega$ under $\nu$ is a product, with independent Haar shifts
in the second coordinate. Indeed, $p(x)=g$ was fixed before
the shifts were chosen. Each translate therefore has a
deterministic factor point and the same product Haar marginal.
Also, for each $i$ and $a$ we still have
$z_i(a)=f_{i,l}(T^ax)$ for some $l$, since the finite union of
the corresponding graphs is closed.

The bits $\zeta_i(a)$ increase with $i$. Their limit is almost
surely constant in $a$. In fact, the tiles partitioning
$\Lambda_n\setminus T_i$ have side at least $k_{i+1}$ for $m>i$.
Summing their boundary sizes, we see that the fraction of
neighboring pairs with different bits is
$O_r(1/k_{i+1}+1/n)$, including the boundary of $\Lambda_n$.
The event of different bits is clopen. Let $m\to\infty$ and
then $i\to\infty$ to obtain the assertion.

Let $F$ be the invariant event that all limiting bits are one,
and set $\alpha=\nu(F)$ and $\alpha_i=\nu\{\zeta_i(0)=1\}$.
Then $\alpha_i\uparrow\alpha$. For $l>i$ the open event
$\{\zeta_i(0)=1,\ x\in O_l\}$ had probability zero in every
average with $m\ge l$, by Step~2. It therefore has $\nu$-measure
zero. For each fixed $i$, every excluded set occurs as an $L_l$
with $l>i$, so $\nu\{\zeta_i(0)=1,\ x\in E\}=0$. Letting
$i\to\infty$ gives $\nu(F\cap\{x\in E\})=0$.

Count the hits retained at the origin by
\[
 H_i=\zeta_i(0)\sum_{t=1}^b
        \one_{\{z_i(0)_t\bmod h=\omega_{0,t}\}}.
\]
This function is upper semicontinuous since equality on the
circle is a closed condition. In the finite cube there were at
least $\lfloor un^r\rfloor-c(T_i)$ retained hits. Thus by
\eqref{e:charge} and weak convergence,
\[
 \E_\nu H_i\ge u-\delta-(A+\delta)(1-\alpha_i).
\]
Almost surely $H_i=0$ off $F$. Since
\[
 u-\delta-(A+\delta)(1-\alpha)-a_0\alpha
 \ge u-2\delta-\max\{A,a_0\}>0,
\]
we have $\alpha>0$ and can fix $i$ with $\E_\nu H_i>a_0\alpha$.

Represent each shift in $[0,h)$ and write
$Q_j(a)=\lfloor2^j\omega_a\rfloor$ coordinatewise for $j\ge\ell$.
The product marginal gives $h_\nu(Q_j\mid p)=b(j-\ell)$.
By \eqref{e:affinity} almost every lattice-ergodic component
has this same rate, since it is the maximum allowed by the
alphabet. This holds simultaneously for all $j\ge\ell$.
Since $\E_\nu(H_i\mid F)>a_0$ and $F$ is invariant, we can
therefore choose one such component $\xi$ with
\[
 \xi(F)=1,\qquad \xi\{x\in E\}=0,\qquad
 \gamma:=\E_\xi H_i>a_0 .
\]

For every $j\ge\ell$ the conditional entropy rate of $Q_j$ under
$\xi$ is maximal. Since it is the infimum of the normalized
block entropies and each block has at most $2^{bn^r(j-\ell)}$
possible names, we have
\begin{equation}\label{e:phase-rate}
 H_\xi(Q_j|_{\Lambda_n}\mid p(x))=bn^r(j-\ell)
 \qquad(n\ge1).
\end{equation}

\smallskip\noindent
\textit{Step 5. Conditional rate distortion on the original system.}
Take $(x,\omega,(\zeta_l,z_l)_l)$ of law $\xi$ and an independent
uniform $W\in\Delta$. Let $\mu$ be the law of $F_0=T^W x$.
For $G=\Z^r$ we have $W=0$. For $G=\R^r$ this law is a factor of
the suspension of the lattice action with fundamental cube
$\Delta$. Indeed, translation adds to $W$ modulo the lattice
and acts on the base by the corresponding integer displacement.
An invariant function on the suspension is almost surely
constant in the cube coordinate and lattice invariant on the
base. Thus $\mu$ is $G$-ergodic in either case. Since $E$ is
$G$-invariant, $\mu(E)=0$.

Fix $j\ge\ell$ and take any test channel on $\square_n$ with
input $F_0$ and average distortion less than $2^{-j}$. Generate
its output $Z$ independently of the other variables given $F_0$.
Write $Q=Q_j|_{\Lambda_n}$. By the chain rule,
\[
 \begin{aligned}
 I(F_0;Z\mid p(F_0))
  &=I(F_0,W,Q;Z\mid p(F_0))\\
  &\ge I(Q;Z\mid p(F_0),W)\\
  &=bn^r(j-\ell)-H(Q\mid Z,p(x),W).
 \end{aligned}
\]
Indeed, given $W$, the points $p(x)$ and $p(F_0)$ determine
each other. We used \eqref{e:phase-rate} and the independence
of $W$ from $(Q,p(x))$ in the last equality.

To bound the last entropy, draw $x'$ from the conditional law
of $x$ given $(Z,p(x),W)$, independently of the original
extension given these variables. Further conditioning on $x'$
leaves this entropy unchanged. The triangle inequality gives
\[
 \E\int_{\square_n}d(T^{u+W}x,T^{u+W}x')\,\dd u
 \le 2n^r2^{-j}.
\]
Omit a boundary strip of width $2+\max_{v\in J_i}|v|_\infty$
from $\Lambda_n$ and denote the remaining sites by $I_n$.
For $a\in I_n$ and $v\in J_i$,
\[
 \rho(T^{a+v}x,T^{a+v}x')=
 \int_{a+v-W+\Delta}d(T^{u+W}x,T^{u+W}x')\,\dd u .
\]
For each fixed $v$ these cells are disjoint and contained in
$\square_n$. At each $a\in I_n$ specify the first index $l(a)$
such that $z_i(a)=f_{i,l(a)}(T^a x)$. Predict $z_i(a)$ by
$\widehat z(a)=f_{i,l(a)}(T^a x')$. By \eqref{e:local-prediction},
\[
 \sum_{a\in I_n}\E|z_i(a)-\widehat z(a)|_\infty
 \le 2B_i|J_i|n^r2^{-j}.
\]
Each scalar error after quantization is an integer of absolute
value at most one plus $2^j$ times the original absolute error.
An integer-valued variable $D'$ satisfies
$H(D')\le\log_2 3+\E|D'|$, by comparison with the distribution
$2^{-|k|}/3$ on $\Z$. Thus the indices and quantized errors
together cost $O_i(n^r)$ bits in entropy, uniformly in $j$.
Mark the retained hits on $I_n$ using at most $b$ bits per site.
At a marked coordinate the estimate, its quantized error and
the index recover $\lfloor2^j z_i(a)_t\rfloor$. Reducing this
integer modulo $2^{j-\ell}$ gives $Q_j(a)_t$, since the shift
at a hit is $z_i(a)_t$ modulo $h$. Send the remaining shift
coordinates, including all boundary coordinates, directly.
Given the marks, each of them costs at most $j-\ell$ bits.
The expected number of marks is $\gamma|I_n|$ by stationarity,
so
\[
 H(Q\mid Z,p(x),W)
 \le \big(bn^r-\gamma|I_n|\big)(j-\ell)+O_i(n^r).
\]
Here the marks may depend on the entire shift field.
Substituting this estimate in the mutual information bound,
we take the infimum over channels and let $n\to\infty$ at
fixed $j$. Since $|I_n|/n^r\to1$, we obtain
\[
 R_\mu(2^{-j}\mid p)\ge\gamma(j-\ell)-O_i(1).
\]
By monotonicity $\lr(d,\mu\mid p)\ge\gamma>a_0$, as required.
\end{proof}

\subsection[A finite grid for Brody curves]{A finite grid for Brody curves}

We return to $G=\C$, $\Lambda=\latt$ and a nonempty closed
invariant family $M\subset\B_c(X)$ with the unit-square metric
$d$ of Section~\ref{sec:start}. We use the observations $U_j$
of \eqref{e:beta}. The same finite grid will work for every
stationary law on $M$ and every continuous equivariant factor
$p:M\to M'$, including the constant factor.

Denote by $\#(M,d_N,\eps)$ the least number of open $d_N$-balls
of radius $\eps$ needed to cover $M$. The upper metric mean
dimension of $(M,T,d)$ is given by
\[
 \overline{\mdim}_{\rm M}(M,T,d)
   =\limsup_{\eps\downarrow0}\limsup_{N\to\infty}
      \frac{\log_2\#(M,d_N,\eps)}{N^2\log_2(1/\eps)}.
\]
Using open covers of mesh less than $\eps$ gives the same value,
as one sees by comparing the two covering numbers at scales
$\eps$ and $\eps/3$.

\begin{lemma}\label{l:grid}
For each $0\le c<\infty$ there is a finite grid
$S\subset[0,1)^2$, depending only on $X$, its metric and $c$,
with the following properties. For any smooth embedding $\iota$
there is a constant $C_0>1$ such that equality of the entire
$U_j$-names of $f,g\in\B_c(X)$ implies
\[
 \sup_{z\in\C}d_X(f(z),g(z))\le C_0 2^{-j}.
\]
For every $\nu\in\mathcal M(M)$, every $p$ as above and every
$j\ge1$,
\[
 R_\nu(C_0 2^{-j}\mid p)\le h_\nu(U_j\mid p)
     \le R_\nu(2^{-j}\mid p)+C_0 .
\]
The upper metric mean dimension of $\B_c(X)$ is finite, and
\[
 \begin{aligned}
 \lr(d,\nu\mid p)&=\liminf_{j\to\infty}h_\nu(U_j\mid p)/j,\\
 \ur(d,\nu\mid p)&=\limsup_{j\to\infty}h_\nu(U_j\mid p)/j.
 \end{aligned}
\]
\end{lemma}
\begin{proof}
We first choose $a>0$ and $C\ge1$ so that for all
$f,g\in\B_c(X)$ and $|w-z|\le\rho<a/2$,
\[
 d_X(f(z),g(z))\le C d_X(f(w),g(w))+
 C\rho\sup_{B(z,a)} d_X(f,g).
\]
Indeed, cover $X$ by finitely many relatively compact coordinate
balls on which the coordinate maps are bi-Lipschitz. Choose $a$
and $\eta>0$ so that $2ca+\eta$ is less than a Lebesgue number
of this cover. If the supremum is less than $\eta$, both images
of $B(z,a)$ lie in one of these balls. Cauchy's estimate bounds
the derivative of the coordinate difference on $B(z,a/2)$ by
a constant times the supremum. Integrating along $[w,z]$ gives
the estimate. Otherwise the triangle inequality adds at most
$2c\rho$ to $d_X(f(w),g(w))$.

Fix $0<\rho<a/2$ with $C\rho<1/2$, and choose a finite grid
$S\subset[0,1)^2$ such that $\Lambda+S$ is $\rho$-dense in $\C$.
Since $\iota$ is bi-Lipschitz on $X$, agreement of the quantized
observations at a nearest sample $w$ bounds the first term by
$C_\iota 2^{-j}$. Iterate the estimate $j$ times, enlarging the
region by $a$ at each step. If the observations agree throughout
the enlarged region, then in the original region
\[
 d_X(f(z),g(z))\le C_\iota 2^{-j}\sum_{r=0}^{j-1}2^{-r}
        +2^{-j}\operatorname{diam}(X,d_X).
\]
The first assertion follows by using the whole plane.
Taking the original region to be $\square_N+[0,1]^2$, we see
that agreement of the $U_j$-names on a lattice square obtained by
enlarging $\square_N$ by $O(j+1)$ on each side implies
$d_N(f,g)\le C'2^{-j}$.

Choose a representative in $M$ for each name on this enlarged
square which occurs in $M$. The balls centered at these
representatives with radius $2C'2^{-j}$ cover $M$. There are at most
$2^{(bj+O(1))|S|(N+O(j+1))^2}$ such balls. Applying this estimate
to $M=\B_c(X)$ gives the asserted finiteness. For a random $F$
of law $\nu$, let $Z_u$ be the translate by $u$ of the
representative with the same name as $F$. Then $I(F;Z\mid p(F))$
is at most the conditional entropy of that name given $p(F)$.
For fixed $j$ this entropy divided by $N^2$ tends to
$h_\nu(U_j\mid p)$ as $N\to\infty$. This proves the first
inequality for $C_0>C'$.

Conversely, take any pair $(F,Z)$ with expected average distortion
less than $2^{-j}$. Write $\Lambda_N^{\rm int}$ for the sites $a$
in $\Lambda_N$ such that $a+s-[0,1]^2\subset\square_N$ for all
$s\in S$. For each such $a$ and $s\in S$ we estimate
$\iota(F(a+s))$ by
\[
  \int_{a+s-[0,1]^2}\iota\big(Z_t(a+s-t)\big)\,\dd t .
\]
The integral is well defined on $L^1$-equivalence classes. Since
$a+s-t\in[0,1]^2$, its error is at most the Lipschitz constant
of $\iota$ times the integral of $d(T^tF,Z_t)$ over the same
cell. For fixed $s$ the cells have disjoint interiors.

Multiply both the true values and their estimates by $2^j$ and
take integer parts coordinatewise. Let $E$ be the vector of the
resulting integer errors. It has $m=O(N^2)$ coordinates, and
$|\lfloor x\rfloor-\lfloor y\rfloor|\le1+|x-y|$ gives
\[
 \E\|E\|_1\le CN^2+C2^j\E\int_{\square_N}d(T^tF,Z_t)\,\dd t
 =O(N^2).
\]
Applying the integer entropy bound from Step~5 of the proof of
Theorem~\ref{t:selection} to each coordinate gives
$H(E)\le m\log_2 3+\E\|E\|_1=O(N^2)$, uniformly in $j$.
Given $Z$, the error vector determines the interior name. Thus
conditional data processing gives
\[
 I(F;Z\mid p(F))\ge H_\nu(U_j|_{\Lambda_N^{\rm int}}\mid p)-O(N^2),
\]
where the implicit constant is independent of $j$, $N$ and $p$.
The omitted strip has bounded width. Taking the infimum over
$(F,Z)$ and letting $N\to\infty$ at fixed $j$ proves the second
inequality after increasing $C_0$. The dimension formulas follow
by monotonicity of $R_\nu(\,\cdot\mid p)$.
\end{proof}

The lower dimension formula lets us choose one plane-ergodic
law for all sufficiently fine sampling precisions.

\begin{prop}\label{p:tower}
Let $p:M\to M'$ be a continuous equivariant map to a compact
metrizable plane system. Let $L_i$ be a finite or countable
family of closed invariant subsets of $M$ with
$\sup_iD(L_i\mid p)<D(M\mid p)$. For each $0\le a_0<D(M\mid p)$
there is a plane-ergodic law $\mu$ on $M$ such that
$\mu(L_i)=0$ for every $i$ and, for the grid of Lemma~\ref{l:grid},
\[
 \liminf_{j\to\infty}j^{-1}h_\mu(U_j\mid p)>a_0 .
\]
An empty list is allowed.
\end{prop}
\begin{proof}
Choose $\mu$ by Theorem~\ref{t:selection} and apply the lower
dimension formula in Lemma~\ref{l:grid}.
\end{proof}

\subsection{The topological conclusions}\label{sec:topproof}

We now deduce the topological results from Theorems~\ref{t:law}
and~\ref{t:relative}. For Theorem~\ref{t:main} alone, the
existence of an ergodic law of positive upper rate-distortion
dimension when the mean dimension is positive also follows
from two results of Tsukamoto. His variational inequality at
zero potential \cite[Theorem~1.3]{Tvar} gives an invariant law
of positive lower rate-distortion dimension. His convexity
inequality \cite[Theorem~1.1]{Terg} then gives an ergodic
component of positive upper rate-distortion dimension, since
the upper metric mean dimension is finite by Lemma~\ref{l:grid}.

\begin{proof}[Proof of Theorem~\ref{t:main}]
Assume \textup{(i)}. By Theorem~\ref{t:law}, $\beta=0$ for
every plane-ergodic law $\xi$ on $\B_c(X)$. Since
$h_\xi(U_j)/j$ is uniformly bounded, \eqref{e:affinity} and
dominated convergence give the same conclusion for every
stationary law. Lemma~\ref{l:grid} yields \textup{(iii)}.

To see that \textup{(iii)} implies \textup{(ii)}, suppose the
mean dimension is positive. Apply Proposition~\ref{p:tower} to
the constant factor with empty list and $a_0=0$. By
Lemma~\ref{l:grid} the resulting law has positive upper
rate-distortion dimension, contradicting \textup{(iii)}.

Finally, we prove \textup{(ii)}$\Rightarrow$\textup{(i)} by
contraposition. We give a version of Gromov's interpolation
argument \cite[Example~3.5.1, p.~398]{Gro}. For the construction
using poles of order three, see also Tsukamoto \cite[\S3]{Tenergy}.
Let $\varphi:\PP^1\to X$ be nonconstant. Choose a closed disk
$A\subset\C\setminus\{0\}$ of positive radius such that
$\varphi$ is injective on a neighborhood of $A$. For $L$ large
and $a\in A^{L\Lambda}$ put
\[
 F_a(z)=\sum_{p\in L\Lambda}\frac{a_p}{(z-p)^3}.
\]
The series and its derivative converge normally away from the
poles. On a fundamental square centered at $p$ the terms with
indices different from $p$ have sum $O(L^{-3})$ and the sum
of their derivatives is $O(L^{-4})$, uniformly in $a$ and $p$.
Since $\inf_{\zeta\in A}|\zeta|>0$, we can use the reciprocal
chart on a fixed small disk about $p$ and the ordinary chart
elsewhere in the square. This gives a uniform bound on the
spherical derivatives of the $F_a$.

For large $L$, the estimate $F_a(1)=a_0+O(L^{-3})$ puts
all these values in the chosen neighborhood of injectivity.
Thus $\varphi\circ F_a=\varphi\circ F_{a'}$ implies that
$F_a=F_{a'}$ near $1$, hence on $\C$ by analytic continuation.
Comparing principal parts at the poles gives $a=a'$.

For a fixed sufficiently small $s>0$ all the curves
$z\mapsto\varphi(F_a(sz))$ belong to $\B_c(X)$. Normal convergence
in the two charts gives continuity in $a$ for the product topology.
Translation by $q/s$ for $q\in L\Lambda$ corresponds to the shift
$a_p\mapsto a_{p+q}$. Thus the full shift on $A$ embeds equivariantly
in $\B_c(X)$ for the lattice $(L/s)\Lambda$. Its lattice mean
dimension is at least two. Indeed, choose a compatible shift
space metric dominating the distance at the origin. By varying
the $N^2$ symbols of an $N$-block in a fixed square in $A$ and
fixing the other symbols, we obtain a cube of dimension $2N^2$.
The block metric dominates its sup metric, so the assertion
follows from the Lebesgue lemma \cite[\S1.1.1, p.~332]{Gro}.
We may now use the equivalent metric on this shift obtained by
pulling back the supremum of $d$ over a fundamental square of
$(L/s)\Lambda$. Its block metric for side $N$ is the pullback of
$d_{NL/s}$. Dividing by the covolume gives
$\mdim(\B_c(X),\C)\ge 2s^2/L^2>0$.
\end{proof}

For Theorem~\ref{t:loc}, Corollary~\ref{c:localization} reduces
the problem to locating the ergodic laws of positive conditional
rate-distortion dimension. This is where the geometric conclusion
of Theorem~\ref{t:relative} enters.

\begin{proof}[Proof of Theorem~\ref{t:loc}]
The formula is immediate if $M=\varnothing$. Otherwise, let
$\mu$ be a plane-ergodic law on $M$ with
$\ur(d,\mu\mid p)>0$. By Lemma~\ref{l:grid} the grid satisfies
$\limsup_j h_\mu(U_j\mid p)/j>0$. Let $Y$ be the almost sure
Zariski closure of the image. By Theorem~\ref{t:relative}, through
a general point of $Y$ there passes a rational curve in $Y$
contracted by $\psi$. Hence the countably many sets $Y\cap Y_H$,
$H\in\mathscr H_\psi$, cover a nonempty Zariski open subset of
$Y$. Take a small open ball in the smooth locus of this subset.
Since $Y$ is irreducible, each proper algebraic subset of $Y$ is
nowhere dense in this ball. The Baire category theorem gives
$Y\subset Y_H$ for some $H\in\mathscr H_\psi$, so $\mu(M_H)=1$.

In particular this holds for every ergodic law of positive
\emph{lower} conditional rate-distortion dimension. Applying
Corollary~\ref{c:localization} to $(M_H)_{H\in\mathscr H_\psi}$
gives the relative formula. Taking $\psi$ constant gives the
absolute formula.
\end{proof}

\begin{proof}[Proof of Corollary~\ref{c:singular}]
If $D(\B_c(V)\mid p)>0$, apply Proposition~\ref{p:tower} to
$\B_c(V)\subset\B_c(X)$ with empty list and $a_0=0$.
Theorem~\ref{t:relative} gives a rational curve in $Y\subset V$
contracted by $\psi$. Conversely, for any such rational curve,
the interpolation family constructed in the proof of
Theorem~\ref{t:main} lies in a single fiber of $p$. The same
positive lower bound therefore applies to \eqref{e:width}.
\end{proof}

\subsection[Linear interpolation and the one-point marginal]{Linear interpolation and the one-point marginal}

The proof of Theorem~\ref{t:loc} singles out a union of invariant
sets that has full measure for every ergodic law of positive
upper conditional rate-distortion dimension. We now ask how
much information a stationary law can carry if it assigns this
union a prescribed mass.

First return to the general $G$-systems of
Theorem~\ref{t:selection}. Let $U_j$ be the lattice name of a
Borel observation with finite alphabet $\mathcal A_j$ satisfying
$\log_2|\mathcal A_j|=O(j)$. Put
\[
 b^+(\mu)=\limsup_{j\to\infty}\frac{h_\mu(U_j\mid p)}j,\qquad
 b^-(\mu)=\liminf_{j\to\infty}\frac{h_\mu(U_j\mid p)}j.
\]
For a $G$-invariant Borel set $E\subset M$ put
\[
 B_t^\pm=\sup\{b^\pm(\mu):\mu\in\mathcal M(M),\ \mu(E)=t\}.
\]
We call $t$ attainable if $\mu(E)=t$ for some $\mu\in\mathcal M(M)$,
and use the convention $\sup\varnothing=0$ for these nonnegative
quantities. If $B_0^-=B_0^+=B_0$, then for every attainable $t$,
\begin{equation}\label{e:mass-interpolation}
 B_t^\pm=(1-t)B_0+tB_1^\pm.
\end{equation}

Indeed, for $0<t<1$ each such law is of the form
$\mu=(1-t)\nu_0+t\nu_1$, where the $\nu_i$ are its normalized
restrictions to $M\setminus E$ and $E$, respectively. Conversely,
any two stationary laws with $\nu_i(E)=i$ give such a mixture.
By \eqref{e:affinity} the conditional entropy rate is affine at
each precision. Taking upper or lower limits gives
\[
 (1-t)b^-(\nu_0)+t b^\pm(\nu_1)
 \le b^\pm(\mu)\le
 (1-t)b^+(\nu_0)+t b^\pm(\nu_1).
\]
Taking the suprema over $\nu_0$ and $\nu_1$ independently proves
\eqref{e:mass-interpolation}. The endpoints are immediate.

Suppose now that $b^+(\xi)=0$ for every $G$-ergodic law $\xi$
with $\xi(E)=0$. If $\nu(E)=0$, almost every ergodic component
of $\nu$ gives $E$ zero mass. Since $\log_2|\mathcal A_j|=O(j)$,
the normalized rates are uniformly bounded. It follows from
\eqref{e:affinity} and dominated convergence that
$b^-(\nu)=b^+(\nu)=0$. Applying the preceding argument to the
normalized restrictions of $\mu$, we get, for every stationary
law $\mu$ and every attainable $t$,
\begin{equation}\label{e:mass-restriction}
 b^\pm(\mu)=\mu(E)b^\pm(\mu_E),\qquad
 B_t^\pm=t\sup_{\nu\in\mathcal M(M)}b^\pm(\nu),
\end{equation}
where $\mu_E$ is the normalized restriction to $E$ and the product
is zero if $\mu(E)=0$. The first identity shows that the unrestricted
supremum equals $B_1^\pm$ whenever some law gives $E$ positive
mass. Otherwise both sides of the second identity vanish.

For the Brody system, the grid of Lemma~\ref{l:grid} gives
$b^-(\mu)=\lr(d,\mu\mid p)$ and $b^+(\mu)=\ur(d,\mu\mid p)$.
For factors induced by morphisms, the mass of the relevant
invariant set is determined by the one-point marginal.
Let $\lambda_\mu$ denote the distribution of $f(0)$ under a
stationary law $\mu$ on $M$. For $p(f)=\psi\circ f$ put
\[
 W_\psi=\bigcup_{H\in\mathscr H_\psi}Y_H\subset X,\qquad
 \mathcal R_\psi=\bigcup_{H\in\mathscr H_\psi}M_H\subset M.
\]
Both unions are countable. If $f\notin\mathcal R_\psi$, each
$f^{-1}(Y_H)$ is a proper analytic subset of $\C$, so
$f^{-1}(W_\psi)$ has area zero. If $f\in\mathcal R_\psi$, then
$f(\C)\subset W_\psi$. Hence stationarity and Fubini's theorem
give
\begin{equation}\label{e:one-point-mass}
 \lambda_\mu(W_\psi)
 =\int_M\int_{[0,1)^2}\one_{W_\psi}(f(z))\dA\,\dd\mu(f)
 =\mu(\mathcal R_\psi).
\end{equation}

By the proof of Theorem~\ref{t:loc}, every plane-ergodic law
$\xi$ with $b^+(\xi)>0$ gives full mass to some $M_H$ with
$H\in\mathscr H_\psi$. Applying \eqref{e:mass-restriction}
with $E=\mathcal R_\psi$ and using \eqref{e:one-point-mass},
we obtain for every attainable $t$
\[
 \sup_{\substack{\mu\in\mathcal M(M)\\\lambda_\mu(W_\psi)=t}}
 b^\pm(\mu)=t\sup_{\nu\in\mathcal M(M)}b^\pm(\nu).
\]

Suppose that $X$ is not uniruled and take $\psi$ constant.
Then the union of the $Y_H$ has volume zero. This gives the
following sharp bound in terms of the singular part of
$\lambda_\mu$.

\begin{cor}\label{c:singular-mass}
Suppose that $\dim X>0$ and $X$ is not uniruled. Fix a smooth
positive volume form $m$ of total mass one on $X$. Write
\[
 \lambda_\mu=g_\mu m+\lambda_\mu^{\rm s},\qquad
 \lambda_\mu^{\rm s}\perp m,\qquad s(\mu)=\lambda_\mu^{\rm s}(X).
\]
For either $r(\mu)=\ur(d,\mu)$ or $r(\mu)=\lr(d,\mu)$ put
$B_r(M)=\sup_{\nu\in\mathcal M(M)}r(\nu)$. Then
\[
 r(\mu)\le s(\mu)B_r(M)\qquad(\mu\in\mathcal M(M)).
\]
In particular, both rate-distortion dimensions vanish if
$\lambda_\mu$ is absolutely continuous. For $M=\B_c(X)$ and
every $t\in[0,1]$,
\begin{equation}\label{e:singular-spectrum}
 \sup_{\substack{\mu\in\mathcal M(M)\\s(\mu)=t}}r(\mu)=t B_r(M).
\end{equation}
\end{cor}
\begin{proof}
Take the constant factor and abbreviate $W_\psi,\mathcal R_\psi$
to $W,\mathcal R$. Each $Y_H$ is proper, since otherwise the
evaluation map would be dominant and $X$ would be uniruled.
Thus $m(W)=0$ and \eqref{e:one-point-mass} gives
$\mu(\mathcal R)=\lambda_\mu^{\rm s}(W)\le s(\mu)$.
By Lemma~\ref{l:grid} and \eqref{e:mass-restriction},
\[
 r(\mu)=\mu(\mathcal R)\,r(\mu_{\mathcal R})\le s(\mu)B_r(M).
\]

Now let $M=\B_c(X)$ and let $\sigma$ be the law of a constant
curve whose value has distribution $m$. If $B_r(M)>0$, choose
stationary laws $\mu_n$ with $0<r(\mu_n)\to B_r(M)$. By the
preceding identity, $\mu_n(\mathcal R)>0$. The normalized
restrictions $\nu_n$ of $\mu_n$ to $\mathcal R$ satisfy
$r(\nu_n)\ge r(\mu_n)$, so $r(\nu_n)\to B_r(M)$. Since
$\lambda_{\nu_n}(W)=1$ and $m(W)=0$, the law
$(1-t)\sigma+t\nu_n$ has singular marginal mass $t$.
Since $\sigma(\mathcal R)=0$, the mixture has rate-distortion
dimension $t r(\nu_n)$ by \eqref{e:mass-restriction}. Letting $n\to\infty$
proves \eqref{e:singular-spectrum}. If $B_r(M)=0$, mixing $\sigma$
with the law of a fixed constant curve realizes every $t$,
since a point has zero $m$-measure.
\end{proof}

\section{Degrees and zeros along a stationary curve}\label{sec:degrees}

If a stationary holomorphic section of a line bundle
vanishes on a translate of a square lattice of density $\rho$,
satisfies \eqref{e:growth} and is almost surely not identically
zero, then the degree of the bundle per unit area is at least
$\rho$. For a vector bundle the
section must lie in the part of the slope filtration with slopes
at least $\rho$ (Lemma~\ref{l:zeros}). Although resampling will
produce sections on a stationary extension, we can compute this
filtration on the original space (Proposition~\ref{p:extension}).

Throughout this section, $\Omega$ denotes the standard probability
space of the law of $f$ in Theorem~\ref{t:law}, endowed with the
translation action of $\C$. We assume only that the law is
stationary and ergodic and that $f$ has finite mean area.
By an \emph{auxiliary map} we mean a measurable map
$y:\Omega\to\Hol(\C,Y)$, where $Y$ is a projective variety, such
that $y(T^u f)=T^uy(f)$ almost surely for each $u\in\C$. We
usually write $y$ for the random curve $y(f)$. We give spaces of
holomorphic maps the Borel structure of the compact-open topology.
The map $y$ has finite mean area if its expected area on a unit
square is finite in a projective embedding. A stationary extension
is a measure-preserving $\C$-system on a standard probability
space with a factor map to $\Omega$. We use the same notation for
random variables on $\Omega$ and their pullbacks to the extension.

We use the normalization $\ddc u=(2\pi)^{-1}\Delta u\,\dd A$ on
$\C$. For a stationary positive random measure $\xi$ we denote its
intensity by $I(\xi)=\E\,\xi([0,1)^2)$, allowing the value $+\infty$.
We use the same notation for signed measures whose total variation
has finite intensity.

\subsection{A stationary Jensen estimate}

For a fixed divisor the logarithm of the distance from $y(0)$ to
the divisor need not be integrable. In applying Jensen's formula
we shall therefore require a bound only on the positive part of
the potential.

\begin{lemma}\label{l:jensen}
Let $u$ be a stationary locally integrable random function on
$\C$, smooth off isolated logarithmic singularities and almost
surely finite at the origin. Suppose that
$\ddc u=\xi-g\,\dd A$, where $\xi$ is a positive locally finite
measure, $g\ge0$, $\E g(0)<\infty$, and $(u,\xi,g)$ is jointly
stationary. Write $A_R$ for the average over the disk $B(0,R)$.
\begin{enumerate}
\item If $R^{-2}A_R u^+\to0$ in probability, then
\[
 R^{-2}A_R|u|\longrightarrow0\quad\text{in probability},
 \qquad I(\xi)=\E g(0).
\]
\item Both conclusions hold if $\E u^+(0)<\infty$, in particular
if $u\le0$. No moment assumption on $u^-(0)$ is needed.
\end{enumerate}
\end{lemma}
\begin{proof}
By stationarity, $\E A_Ru^+=\E u^+(0)$. Hence (ii) follows
from (i) and Markov's inequality. For (i), let $A_{s,x}$ denote
the average over $B(x,s)$. For each fixed center $x$, almost
surely $u(x)$ is finite. Averaging the circle version of Jensen's
formula against $2r\,\dd r/s^2$ for $0<r<s$ gives
\[
 A_{s,x}u-u(x)=\int K((z-x)/s)\,\dd(\xi-g\,\dd A)(z),
 \qquad
 K(w)=\one_{\{|w|<1\}}\left(\log\frac1{|w|}-\frac{1-|w|^2}{2}\right).
\]
The integral against $g\,\dd A$ is finite almost surely, since
its expectation is $s^2\E g(0)\int K\dA$.

Fix $0<\delta<1$ and cover $B(0,R)$ by $N\le C\delta^{-2}$
disks of radius $s=\delta R$ with deterministic centers $x_i$.
Since $K\ge0$ and $\xi\ge0$,
\[
 \frac{A_Ru^-}{R^2}\le
 \frac{\delta^2}{R^2}\sum_{i=1}^N
 \left(A_{s,x_i}u^++u^-(x_i)+
       \int K((z-x_i)/s)g(z)\dA\right).
\]
For fixed $\delta$, the number of terms is bounded independently
of $R$. By stationarity, the hypothesis in (i) and the almost
sure finiteness of $u(0)$, the contributions of $A_{s,x_i}u^+$
and $u^-(x_i)$ tend to zero in probability. The expectation of
the remaining term is $N\delta^4\E g(0)\int K\dA=O(\delta^2)$.
By Markov's inequality, letting first $R\to\infty$ and then
$\delta\downarrow0$, we get $R^{-2}A_Ru^-\to0$ in probability.
This proves the first assertion.

For a positive measure $\eta$ put
$J_R(\eta)=R^{-2}\int K(z/R)\,\dd\eta(z)$. Jensen's formula at
the origin gives $J_R(\xi)-J_R(g\,\dd A)\to0$ in probability.
Let $(\eta,\zeta)$ be either ordering of $\xi$ and $g\,\dd A$.
We claim that $I(\eta)\le I(\zeta)$ whenever $I(\zeta)<\infty$.

Indeed, let $\eta_M$ be the restriction of $\eta$ to the set of
$z$ such that $\eta(B(z,1))\le M$, and put
$K_M=\min(K,M)$ and
$J_R^M(\eta)=R^{-2}\int K_M(z/R)\,\dd\eta_M(z)$.
Every disk of radius $1/3$ has $\eta_M$-mass at most $M$, since
it is contained in the unit disk about any retained point in it.
Covering $B(0,R)$ by $O(R^2)$ such disks shows that
$J_R^M(\eta)$ is uniformly bounded for $R\ge1$ at fixed $M$.
The positive part of $J_R^M(\eta)-J_R(\zeta)$ is bounded by
$J_R^M(\eta)$ and tends to zero in probability, hence in $L^1$.
Taking expectations and using stationarity gives
\[
 I(\eta_M)\int K_M\dA\le I(\zeta)\int K\dA .
\]
By monotone convergence, $I(\eta)\le I(\zeta)$. Taking first
$\zeta=g\,\dd A$ shows that $I(\xi)<\infty$. We can now take
$\zeta=\xi$ to obtain the reverse inequality.
\end{proof}

We shall use the following consequence several times. Let $y$ have
finite mean area on a smooth projective variety and let $s$ be a
regular section of a line bundle with a smooth Hermitian metric.
Suppose that $y(\C)$ is almost surely not contained in the zero
locus of $s$. After rescaling we may assume that $\|s\|\le1$.
Write the pulled-back curvature as $(g_+-g_-)\,\dd A$, with
$0\le g_\pm\le C|dy|^2$. By the Poincar\'e--Lelong formula,
Lemma~\ref{l:jensen}(ii) applies to $u=\log\|s(y)\|$ with
$\xi=[y^*\operatorname{div}(s)]+g_-\,\dd A$ and $g=g_+$.
In particular, $R^{-2}A_R(-\log\|s(y)\|)$ tends to zero in
probability. Thus in Lemma~\ref{l:jensen}(i) we may bound the
positive part of the potential by an integrable stationary
function plus a finite sum of such negative logarithms.

\subsection{Auxiliary curves and their degrees}\label{sec:field}

For any finite family of auxiliary maps, the Zariski closure of
the joint image is almost surely a fixed irreducible subvariety.
Indeed, in a Segre embedding, consider for each degree the space
of homogeneous polynomials vanishing along the joint curve. This
is a measurable subspace, since one can test vanishing on a
countable dense subset of $\C$. It is invariant under translation
and hence almost surely constant by ergodicity. The assertion
follows by considering all degrees. Irreducibility follows from
analytic continuation. We say that the joint map is \emph{generic}
on this closure. For every fixed proper closed subvariety of the
closure, the set of parameters at which the curve meets it is
almost surely discrete.
By stationarity and Fubini's theorem, the probability of meeting
it at any fixed time is zero.

Suppose that $y$ is generic on $Y$ and has finite mean area.
Then for any rational map $s:Y\dashrightarrow\PP^l$, the composition
$s\circ y$ extends to an entire curve of finite mean area.
Indeed, write $s$ in homogeneous coordinates of a projective
embedding of $Y$ by clearing denominators. We obtain sections
$s_0,\ldots,s_l$ of $\OO_Y(m)$ which do not all vanish
identically along $y$. At each
common zero we cancel the common factor. With the Fubini--Study
form normalized to have integral one on a line, we have
\[
 \ddc\log\|(s_0,\ldots,s_l)(y)\|
 = [\text{common zeros}]+(s\circ y)^*\omega_{\rm FS}
                  -m y^*\omega_{\rm FS}.
\]
Here each common zero is counted with the minimum of the vanishing
orders. Since the potential is bounded above, Lemma~\ref{l:jensen}(ii)
gives the more precise identity
\[
 I([\text{common zeros}])+
 \E\int_{[0,1)^2}(s\circ y)^*\omega_{\rm FS}
 =m\,\E\int_{[0,1)^2}y^*\omega_{\rm FS}.
\]
The extended map is measurable, since its values on a fixed
countable dense set are almost surely obtained
by evaluating $s$ where it is regular. In particular, applying
this observation to the inverse rational map, we can lift $y$ to
any projective resolution of $Y$ without losing finite mean area.
Finite products also preserve this property by the formula for
the Segre metric.

Let $\K$ denote the set of equivariant meromorphic functions on
$\C$ over $\Omega$ of finite mean spherical area, modulo almost
sure equality. We include all finite constants and exclude the
identically infinite function. By ergodicity, a nonzero element
is almost surely not identically zero. The preceding observation
applied to sums, products and reciprocals shows that $\K$ is a
field.

A \emph{model} is a smooth projective variety $Y$ together with a
generic auxiliary map $y$ of finite mean area. Pullback by $y$
embeds $\C(Y)$ in $\K$. Conversely, any finite tuple of elements
of $\K$ is represented by rational functions on a model, obtained
by resolving the Zariski closure of the joint image. A
\emph{refinement} of $(Y,y)$ is a model $(Y',y')$ with a morphism
$\pi:Y'\to Y$ such that $\pi\circ y'=y$ almost surely. The map
$\pi$ is dominant and need not be birational. By resolving the
joint image we obtain a common refinement of any finite collection
of models. Here and below we use resolution in characteristic
zero \cite{Hir}. For principalization, embedded resolution and
resolution of varieties see \cite[Theorems~1.0.1--1.0.3]{Wlo}.

For a smooth projective model $Y$ carrying $y$, define
\[
 \deg_y E=\E\int_{[0,1)^2} y^*c_1(\det E)
\]
for any vector bundle $E$ with a smooth Hermitian metric. This
degree is unchanged on pulling $E$ back to a refinement. To see
that it depends only on the numerical class of $\det E$, consider
the current $\omega\mapsto\E\int_{[0,1)^2}y^*\omega$ on smooth
two-forms. It is well defined by the finite mean area assumption.
For any smooth one-form $\theta$, stationarity and Stokes' theorem
give
\[
 N^2 \E\int_{[0,1)^2}y^*\dd\theta
 =\E\int_{\partial[0,N]^2}y^*\theta=O(N).
\]
Indeed, $\E|dy(0)|<\infty$ by Cauchy--Schwarz and stationarity.
Dividing by $N^2$ gives closedness of the current, hence
independence of the metric. A numerically trivial divisor on a
smooth projective variety has torsion first Chern class
\cite[Remarks~1.1.20 and~1.1.21]{Laz}. Thus the current defines
a class $\alpha_y\in N_1(Y)_\R$ such that
$\deg_y E=\alpha_y\cdot c_1(E)$.

For any effective divisor $D$ on $Y$, the Poincar\'e--Lelong
formula and Lemma~\ref{l:jensen}(ii) applied to its defining
section give
\[
 \alpha_y\cdot D=\deg_y\OO(D)=I([y^*D])\ge0.
\]
Consequently $\alpha_y$ is nonnegative on the pseudo-effective
cone. By the duality theorem of Boucksom, Demailly, P\u{a}un and
Peternell \cite[Theorems~2.2 and~2.4]{BDPP}, $\alpha_y$ is a
movable curve class. This includes the case $\alpha_y=0$, in
which all algebraic slopes on $Y$ vanish.

\subsection{Subspaces over the field}

A subspace at the generic point need not extend to a subbundle.
Even for a line in a trivial rank-two bundle the two coordinates
representing the line may have common zeros. We use the
tautological line on the graph of the associated map to $\PP^1$
to avoid dependence on these coordinates.

In general, let $E$ be a vector bundle on a model $(Y,y)$. We
use the same letter for its pullbacks to refinements and write
$E_\K$ for its generic fiber extended from $\C(Y)$ to $\K$.
Given a subspace $A\subset E_\K$ of rank $r$, we may realize its
Grassmann coordinates on a refinement. Resolving the closure of
the graph of the resulting rational map to $\Gr_r(E)$, we obtain
a model on which $A$ is represented by the tautological subbundle.
We define $\deg A$ and $\deg(E/A)$ to be the degrees of this
subbundle and its quotient, respectively. The definitions are
independent of the choices. Indeed, on a common refinement the two
maps to the Grassmann bundle agree at the generic point and hence
everywhere. For a flag, the same construction on the flag
bundle realizes all its members simultaneously. Its successive
quotients are vector bundles on that refinement, so additivity
of the first Chern class gives additivity of degrees on flags.

A \emph{morphism} of bundles on models is a map over $\K$
that extends to a regular bundle map on a common refinement. Such a
map can be generically invertible without preserving degree.
For instance, the natural map $B/(A\cap B)\to(A+B)/A$ is regular
and generically an isomorphism, but its inverse need not be regular.
In general, the \emph{saturated image} of a morphism is its image
over $\K$, with the degree just defined. Its degree is at least
that of the source modulo the kernel. Indeed, after realizing the
kernel and the image by subbundles, the induced determinant is a
nonzero regular section, whose zero divisor has nonnegative degree.
Applying this to the preceding natural map, we obtain
\begin{equation}\label{e:sum}
 \deg(A+B)+\deg(A\cap B)\ \ge\ \deg A+\deg B .
\end{equation}
For an algebraic subsheaf $\mathscr A\subset E$ on a fixed model
$(Y,y)$, we also have
\begin{equation}\label{e:comparison}
 \alpha_y\cdot c_1(\mathscr A)\le\deg(\mathscr A_\K).
\end{equation}
Indeed, the map from the reflexive determinant of $\mathscr A$ to
the corresponding exterior power of $E$ extends across codimension
two. On a refinement it factors through the determinant of the
tautological subbundle representing $\mathscr A_\K$, since it does
so at the generic point. The same determinant comparison applies.

\subsection{Slope filtrations and tensor products}\label{sec:weights}

For counting zeros we use the ordinary degree. In
Section~\ref{sec:stable} we shall subtract from this degree a
fixed multiple of the rank of a projection. It is convenient to
treat both cases by considering filtered vector spaces.

Let $\operatorname{Fil}^j E_\K$ be a decreasing, finite,
exhaustive and separated filtration indexed by the integers. For
$\lambda\ge0$ put
\[
 d_\lambda(E)=\deg E+
 \lambda\sum_{j\in\Z} j\dim_\K \operatorname{gr}^j E .
\]
We give subspaces and quotients the induced filtrations.
Tensor products add weights, and duals negate them. A filtered
morphism is regular on a common model and preserves the filtration
at the generic point. We write $\mu^\lambda(E)=d_\lambda(E)/\rk E$
for $E\ne0$ and suppress $\lambda$ for the ordinary slope.
A space is semistable if no nonzero subspace has larger slope.

\begin{lemma}\label{l:hn}
Every such bundle has a unique Harder--Narasimhan filtration
by $\K$-subspaces with semistable quotients of strictly decreasing
slopes. Write $E^{>a,\lambda}$ for its initial part with slopes $>a$
and $\mu^\lambda_{\max},\mu^\lambda_{\min}$ for its extreme slopes.
A filtered morphism $E\to G$ takes $E^{>a,\lambda}$ into
$G^{>a,\lambda}$. For nonzero bundles,
\begin{equation}\label{e:tensor}
\begin{aligned}
  \mu^\lambda_{\max}(E\otimes G)
    &=\mu^\lambda_{\max}(E)+\mu^\lambda_{\max}(G),\\
  \mu^\lambda_{\min}(E^*)&=-\mu^\lambda_{\max}(E).
\end{aligned}
\end{equation}
In particular a filtered morphism vanishes if the minimum slope
of its source exceeds the maximum slope of its target.
\end{lemma}
\begin{proof}
The filtered degree is additive on a subspace and its quotient.
If a filtered morphism is generically bijective, the dimension
of each filtration step in the target is at least that of the
corresponding step in the source. Summing these inequalities
between the smallest and largest weights shows that the sum of
the weights cannot decrease. Together with the determinant
comparison this proves \eqref{e:sum} for $d_\lambda$, by applying
it to $B/(A\cap B)\to(A+B)/A$ with the induced filtrations.

Choose an ample line bundle $L$ on the model of $E$ such that
$E^*\otimes L$ is globally generated. Then $E$ embeds into a
direct sum of copies of $L$. Taking exterior powers, we see that
the ordinary slope of every nonzero subspace is at most $\deg L$.
The weights of a subspace lie in the fixed range of the ambient
filtration, so the filtered slopes are bounded above as well.

Let $s$ be the supremum of these slopes and $r$ the largest rank
for which the supremum is $s$. If two distinct rank-$r$ subspaces
$A,B$ have slopes at least
$s-\delta$, \eqref{e:sum} gives
\[
 d_\lambda(A+B)\ge 2r(s-\delta)-s\dim_\K(A\cap B)
                  =s\dim_\K(A+B)-2r\delta .
\]
If $r=\rk E$, there is only one subspace of that rank.
Otherwise the supremum over all larger ranks is strictly less
than $s$, since there are only finitely many ranks. For small
enough $\delta>0$ this contradicts the displayed estimate for
two distinct $A,B$. Hence a maximizing sequence of rank $r$
is eventually constant. Its eventual value is semistable and
contains every subspace of slope $s$ by \eqref{e:sum}. Repeating
the construction on the quotient gives the desired filtration.
Indeed, a subspace of the quotient of slope at least $s$ would
have inverse image of slope at least $s$ and rank greater than $r$.

To check uniqueness, intersect a subspace with any filtration
having the stated properties. Each successive quotient of the
induced flag maps generically injectively to the corresponding
semistable piece, and hence has slope at most that of this piece
whenever it is nonzero. It follows that the first term is the
largest subspace of maximal slope. Applying the same argument to
the successive quotients proves uniqueness.

By additivity, semistability is equivalent to the condition that
every nonzero quotient has slope at least that of the space. Thus
semistability passes to duals by taking annihilators, and the
reversed dual flag has the opposite slopes. In particular every
nonzero quotient has slope at least the last slope. Comparing the
source modulo the kernel with the saturated image proves the
vanishing assertion. Applying it to the composite
$E^{>a,\lambda}\to G\to G/G^{>a,\lambda}$ gives functoriality.

For the tensor identity, fix a nonzero subspace
$A\subset(E\otimes G)_\K$. It is enough to bound its slope
on a single model, which may depend on $A$. Choose a common
smooth projective model $M$ on which $A$ and the weight flags
of $E,G$ are subbundles. Write $\alpha$ for its movable class.
On $M\times\PP^1$ take
\[
 \gamma=(i_1)_*\alpha+\lambda[\{x\}\times\PP^1],
 \qquad i_1(x)=(x,1).
\]
The class $\gamma$ is movable. Indeed, restriction of an effective
divisor to a general slice and a general fiber gives nonnegative
pairings with the two summands, since all slices are numerically
equivalent and $\alpha$ is movable. We can therefore apply the
same cone duality as above, also when $\lambda=0$.

We encode the weight contribution by a degree on $\PP^1$.
For $V=E,G$ or $E\otimes G$, extend the pullback of $V$ from
$t\ne0$ by the Rees lattice
\begin{equation}\label{e:rees}
 \mathscr R(V)=\sum_j t^{-j}\operatorname{Fil}^j V
 \quad\text{near }t=0.
\end{equation}
In a local splitting, \eqref{e:rees} twists each summand of weight $j$ by
$\OO(j[0])$. Thus $\mathscr R(V)$ is locally free, equivariant
under scaling $t$, and has $\gamma$-degree $d_\lambda(V)$.
Moreover $\mathscr R(E\otimes G)=\mathscr R(E)\otimes\mathscr R(G)$.

Let $\mathscr B\subset\mathscr R(V)$ be a nonzero saturated
subsheaf invariant under scaling of $t$. Put $F=\C(M)$. In a
rational frame pulled back from $M$, the ratios of the
Pl\"ucker coordinates of its generic fiber belong to
$F(t)^{\C^*}=F$. Thus that fiber is the scalar extension of a
subspace $B\subset V_F$.
Off $t=0$, $\mathscr B$ is the pullback of the saturation of $B$
in $V$. Indeed, both sheaves are saturated and have the same
generic fiber. By \eqref{e:comparison}, the $\alpha$-degree of
$\mathscr B$ on a general slice is at most $\deg B_\K$, with
equality if $B$ is realized by a subbundle on $M$.
On $\PP^1_F$ its lattice at zero is the intersection of the Rees
lattice with $B\otimes_F F(t)$. A basis adapted to both $B$ and
the flag identifies this intersection with the Rees lattice of
the induced filtration on $B$. At infinity the lattice is constant.
Thus the vertical degree is exactly the sum of the induced weights.
Combining the horizontal and vertical degrees gives
$\mu_\gamma(\mathscr B)\le\mu^\lambda(B_\K)$, with equality
when $B$ is represented by a subbundle on $M$.

If $\gamma=0$, then $\alpha=0$ and $\lambda=0$. In this
case $\mu^\lambda(A)=0$ since $A$ is realized on $M$, and
$\mu^\lambda_{\max}(E),\mu^\lambda_{\max}(G)\ge0$ by considering
the full bundles. Thus the desired upper bound for the slope of
$A$ holds. Suppose now that $\gamma\ne0$. Scaling preserves
$\gamma$ and the Rees bundle, so uniqueness makes its maximally
destabilizing subsheaf invariant
\cite[Corollary~2.25]{GKP}. Consequently,
$\mu_{\gamma,\max}(\mathscr R(V))\le\mu^\lambda_{\max}(V)$.
On the other hand, the constant pullback of $A$ off $t=0$ has
an invariant saturation in $\mathscr R(E\otimes G)$. For this
subsheaf the slope comparison is an equality by our choice of $M$.
Since the Rees bundles are locally free on the smooth projective
variety $M\times\PP^1$, their reflexive tensor product is their
ordinary tensor product. The theorem of Greb, Kebekus and Peternell
\cite[Theorem~4.2, (4.2.1)]{GKP} gives
\[
\begin{aligned}
 \mu^\lambda(A)
 &\le \mu_{\gamma,\max}(\mathscr R(E)\otimes\mathscr R(G))\\
 &=\mu_{\gamma,\max}(\mathscr R(E))+
   \mu_{\gamma,\max}(\mathscr R(G))\\
 &\le\mu^\lambda_{\max}(E)+\mu^\lambda_{\max}(G).
\end{aligned}
\]
The tensor product of the first terms of the two slope filtrations
attains this upper bound. Indeed, choose bases of $E_\K$ and
$G_\K$ adapted both to their respective first terms and to the
weight filtrations. The induced weights on the tensor product
then add, and the ordinary degrees obey the usual determinant
formula for tensor products on a common model. This proves
\eqref{e:tensor}.
\end{proof}

We record a consequence that we shall use when passing from one
model to another. Let $S$ have positive minimum filtered slope and
let $A$ be its saturated image under a filtered morphism. For
$A'\subsetneq A$, let $S'$ be its inverse image in $S$. The map
$S/S'\to A/A'$ is regular on a common model, filtered and
generically bijective. Hence
\[
 d_\lambda(A/A')\ge d_\lambda(S/S')>0.
\]
In particular $\mu^\lambda_{\min}(A)>0$ if $A\ne0$.

\subsection{Zeros on stationary extensions}\label{sec:span}

The sections constructed in Section~\ref{sec:resample} need not
be measurable functions of the original curve. We first show
that adjoining stationary randomness preserves the ordinary
slope filtration. We write $E^{>a}$ for its initial part with
slopes greater than $a$.

\begin{prop}\label{p:extension}
The ordinary slope filtration of $E$ pulls back to the slope
filtration on every ergodic stationary extension, with the same
slopes.
\end{prop}
\begin{proof}
The degree of any bundle on the base is unchanged on passing to
an extension. By Lemma~\ref{l:hn}, it suffices to show that each
semistable quotient remains semistable. We may thus assume that
$E$ is semistable of rank $n$.

For each ergodic stationary extension we form the corresponding
field as in Section~\ref{sec:field}. A rank-$r$ subspace $A$ over
this field is represented by an equivariant holomorphic lift $G$
of $y$ to $\Gr_r(E)$ of finite mean area. Suppose that on some
such extension $A$ destabilizes $E$. Fix $\eps>0$ such that
\[
 F(A):=\deg A-r\mu(E)-\eps r(n-r)>0.
\]
Use the same definition in every rank, so $F(0)=F(E)=0$.
The ample line bundle bounding the slopes in the proof of
Lemma~\ref{l:hn} can be chosen on the base. Thus the supremum
$S$ of $F$ over all ranks and all ergodic stationary extensions
is finite. Choose an extension and a subspace $A$ on it with
$F(A)>\max\{0,S-\eps\}$. Write $r=\rk A$ for this choice and
let $G$ be its Grassmann lift.

The conditional law of $G$ given $f$ cannot be a point mass
almost surely. Otherwise $G$ would be a measurable
function of $f$, equivariant by stationarity, and $A$ would
destabilize $E$ already on the base. Take two conditionally
independent copies $G_1,G_2$ over $f$. Their joint law with $f$
is stationary by uniqueness of disintegration and satisfies
$\Prob(G_1\ne G_2)>0$. Each of the two marginals $(f,G_i)$ is
ergodic. Hence almost every component in the ergodic
decomposition of the joint law has both prescribed marginals.
Choose such a component giving full mass to the invariant event
$\{G_1\ne G_2\}$. On it the generic subspaces $A_1,A_2$ are
distinct and both have degree $\deg A$.

On this component the intersection and the sum are obtained by
rational operations on the two Grassmann coordinates, so their
lifts have finite mean area. Their ranks are $r-k$ and $r+k$ for
some $k\ge1$. By \eqref{e:sum},
\[
 F(A_1\cap A_2)+F(A_1+A_2)\ge 2F(A)+2\eps k^2.
\]
One of the two subspaces therefore has $F$-value at least
$F(A)+\eps>S$, a contradiction.
\end{proof}

Say that a stationary holomorphic section $v$ of $y^*E$, possibly on
a stationary extension, satisfies the growth condition if
\begin{equation}\label{e:growth}
 R^{-2}A_R\log^+\|v\|\ \longrightarrow\ 0\quad\text{in probability}.
\end{equation}
We set $\log^+0=0$. For a stationary section with
$\E\log^+\|v(0)\|<\infty$, the expectation of the left side equals
$R^{-2}\E\log^+\|v(0)\|$, so \eqref{e:growth} follows by Markov's
inequality. The condition is preserved by regular maps on common compact
models, finite exterior products, and restriction to invariant events
of positive probability. A translate of a square lattice of mesh
$L$ has density $L^{-2}$. The phase may depend on the other variables.

\begin{lemma}\label{l:zeros}
Let $v$ be a stationary holomorphic section of $y^*E$ on a
stationary extension. Assume that $v$ satisfies \eqref{e:growth}
and that almost surely $v$ vanishes on a translate of a fixed nonempty
finite union of distinct cosets of a square lattice, of total
density $\rho>0$. Then for every $a<\rho$, almost surely $v$
takes values in $E^{>a}$ along the entire curve. Here we
realize $E^{>a}$ as a subbundle on a common refinement.
\end{lemma}

\begin{proof}
On this refinement let $Q=E/E^{>a}$ and let $u$ be the projection
of $v$ to $Q$. Suppose that $\Prob(u\not\equiv0)>0$. Restrict
the law to this invariant event and normalize. By ergodicity, the
base law is unchanged, and \eqref{e:growth} still holds. The line
spanned by $u$ extends across its isolated zeros by cancellation
and gives a holomorphic lift $G$ to the bundle of lines in $Q$.

Let $\pi$ be the projection of this bundle and $\mathcal L$ its
tautological line with the induced metric. For any positive form
$\omega$ on the base model, $\eta=C\pi^*\omega-c_1(\mathcal L)$
is positive definite for $C$ sufficiently large, by positivity
in the fiber directions and compactness. Denoting the curve on
this model again by $y$, we have
\[
 \ddc\log\|u\|=[Z_u]+G^*\eta-Cy^*\omega,
\]
where $Z_u$ is the zero divisor of $u$ as a section of
$G^*\mathcal L$. Since the zero set is discrete, $u(0)\ne0$
almost surely by stationarity. The growth condition holds for
$u$ as well. Applying Lemma~\ref{l:jensen}(i) with
$\xi=[Z_u]+G^*\eta$ gives finite mean area for $G$ and
\[
 \E\int_{[0,1)^2}G^*c_1(\mathcal L)=I([Z_u])\ge\rho .
\]
Indeed, the number of prescribed zeros in a square of side $R$
is $\rho R^2+O(R)$ uniformly in the phase. The inequality follows
by stationarity. Almost every ergodic component still projects
to the original law and has finite mean area for $G$. On each
such component $G$ represents a line over the extension field
in $Q$, whose maximum slope is at most $a$ by
Proposition~\ref{p:extension}. Averaging its degree gives
$\rho\le a$, a contradiction.
\end{proof}

\section{Conditional resampling and holomorphic sections}\label{sec:resample}

In this section we compare the entropy of a family of observations
with the number of linear conditions one can impose on a
holomorphic section. If the number of real conditions per unit
area is less than the conditional entropy growth, we construct a
nonzero section satisfying them (Proposition~\ref{p:variation}).
Conversely, in Lemma~\ref{l:probes} we use the positive slopes to
estimate how many conditions suffice to force a section to vanish.

\subsection{Linear observations and displacement of zeros}\label{sec:contacts}

Fix $f,\iota,S$ as in Theorem~\ref{t:law}. By a \emph{model
over $X$} we mean a model $(Y,y)$ in the sense of
Section~\ref{sec:field} together with a morphism $\pi:Y\to X$
such that $\pi\circ y=f$ almost surely.

A \emph{probe} consists of a real linear functional
$\ell(f)$ on $T_{y(0)}Y$, depending measurably on $f$, and a
grid $a_0+s\Lambda$ with $a_0\in\C$ and $s\in\mathbb Q_{>0}$.
At a site $a$ we apply $\ell(T^a f)$ to the value of a section
at $a$. The \emph{cost} of the probe is the density $s^{-2}$ of
its grid. For a finite list of probes we add the costs, counting
repetitions. We allow all the grids to be translated by a common
phase $u$. Multiplying a functional by a positive finite
measurable factor leaves its vanishing condition unchanged.

We shall use the following elementary estimate for the
movement of simple zeros.

\begin{lemma}\label{l:displacement}
Let $D$ be a disk and let $g_n,\widetilde g_n$ be holomorphic
on a neighborhood of $\overline D$, converging uniformly on
$\overline D$ to a holomorphic function $g$. Suppose that $g$
has exactly one zero in $\overline D$, which is simple and lies
in $D$. For all sufficiently large $n$, let $a_n,\widetilde a_n$
be the unique zeros of $g_n,\widetilde g_n$ in $D$, respectively.
Then there is a constant $C>0$ such that
\begin{equation}\label{e:displacement}
 |\widetilde a_n-a_n|\le C\sup_{z\in\partial D}
                 |\widetilde g_n(z)-g_n(z)|.
\end{equation}
\end{lemma}
\begin{proof}
The existence and uniqueness of the zeros follow from
Rouch\'e's theorem. Since $g$ has no zero on $\partial D$,
there is a constant $c>0$ such that $|g_n|\ge c$ there
for all sufficiently large $n$. The function
$(z-a_n)/g_n(z)$ extends holomorphically across $a_n$.
By the maximum principle its absolute value on $D$ is
bounded by $C=\operatorname{diam}(D)/c$. Evaluating at
$\widetilde a_n$ gives
\[
 |\widetilde a_n-a_n|
 \le C|g_n(\widetilde a_n)-\widetilde g_n(\widetilde a_n)|
 \le C\sup_{z\in\partial D}|g_n(z)-\widetilde g_n(z)|,
\]
where the last inequality follows again from the maximum
principle.
\end{proof}

\subsection{Observations of finite entropy on a model}\label{sec:names}

Assume that $\beta>0$ in \eqref{e:beta}. The values of $y$ on
a lattice alone need not control the variation of $y$ between
lattice points, since we have no uniform derivative bound on a
model. We shall refine $U_j$ by recording also the intersections
of $y$ with a finite collection of divisors. The entropy required
for these additional observations is bounded in terms of their
intensities.

Embed $Y$ in $\PP^m$ and let $H_0,\ldots,H_m$ be a unitary
coordinate frame. We use the same letters for the coordinate
hyperplanes. For $g_i=H_i(y)/H_0(y)$ we require that
\begin{equation}\label{e:logintegrable}
 \E|\log|g_i(0)||<\infty\quad(1\le i\le m).
\end{equation}
We also require the pullbacks of the coordinate hyperplanes to
be almost surely simple and pairwise disjoint.

Both requirements hold for almost every unitary frame. Indeed,
for a fixed unit representative of a projective point, the
absolute logarithm of each coordinate has finite integral over
the unitary group, independent of the point. By Fubini's theorem
we obtain integrability of $|\log\|H_i(y(0))\||$ for every $i$,
and hence \eqref{e:logintegrable}. Since $\beta>0$, ergodicity
excludes constant curves. For a fixed nonconstant curve, almost
every hyperplane misses the images of all its critical points,
which form a countable set. At a regular point, passing through
the point and containing the tangent line impose two independent
linear conditions on a hyperplane. The incidence variety of
tangencies therefore has complex dimension at most $m-1$ over
each coordinate disk, whereas the dual projective space has
dimension $m$. A countable covering by disks suffices. Finally,
condition on the first of any two coordinate hyperplanes. At
each of its countably many inverse images, the homogeneous
vector is a nonzero vector in that hyperplane. Almost surely the
second coordinate is nonzero on all these vectors. Another
application of Fubini's theorem gives the desired frame.

By Lemma~\ref{l:jensen} the pullback divisors have finite intensity.
Their expected counting measures are multiples of area, so they
almost surely miss each fixed line segment.

Fix a smooth embedding $\kappa:Y\hookrightarrow\R^{b'}$. For
$a\in\Lambda$, the observation $Q_j(a)$ on the square
$a+[0,1)^2$ consists of
\begin{enumerate}[label=\textup{(\alph*)}]
\item $U_j(a)$ and $\lfloor 2^j\kappa(y(a))\rfloor$,
\item the counts of each of the $m+1$ divisors in all half-open dyadic
subsquares of side $2^{-j}$.
\end{enumerate}
These partitions are nested. Each count has finite mean, hence
finite entropy by comparison with a geometric distribution of
the same mean. Thus $H(Q_0(0))<\infty$. Let $N$ be the total
number of zeros in the unit square and put $B=b|S|+b'$. Given
$Q_j(0)$, there are at most $2^{k(B+2N)}$ possibilities for
$Q_{j+k}(0)$. Indeed, each real coordinate requires at most $k$
additional bits. Temporarily labeling the zeros, we need at
most $2k$ bits per zero to specify its smaller square. Hence
\begin{equation}\label{e:finite}
 h(Q_j)\ge h(U_j),\qquad H(Q_j(0))\le H(Q_0(0))+j(B+2\E N).
\end{equation}

For a given finite list of probes, choose a positive integer $P$
such that $P/s$ is an integer for every mesh $s$ in the list.
Take $P=1$ for the empty list. We group the observations into
half-open squares of side $P$ and regard them as processes for
$P\Lambda$. We divide block entropies by area, so this regrouping
does not change the rates.

In each $P$-square we include in $Q_j$ the values
$\lfloor2^j\kappa(y(a))\rfloor$ at all probe sites $a$, with
phase zero. A grid of mesh $s$ contributes $(P/s)^2$ sites.
We increase $B$ by $b'$ times the number of sites per unit
area, counting repetitions. With this notation the refinement
estimate in \eqref{e:finite} holds for a $P$-square with $BP^2$
real coordinates and with $N$ replaced by the number of zeros
in the $P$-square.

The next lemma gives the compactness needed to pass from two
curves with the same observations to a holomorphic section.

\begin{lemma}\label{l:tight}
For each $j$ let $y,y'$ have the fixed marginal law of the model
and a $P\Lambda$-invariant joint law, with identical full $Q_j$-names.
Put $t=2^{-j}$. The laws of
\[
 \left(y,y',\frac{\kappa(y')-\kappa(y)}{t}\right)
\]
are tight in the local uniform topology. Every limit as $j\to\infty$
has the form $(y,y,\dd\kappa(v))$, where $v$ is a
holomorphic section of $y^*T_Y$ with
$\E\int_{[0,P)^2}\log^+\|v(z)\|\dA(z)<\infty$.
\end{lemma}
\begin{proof}
Write primes for the data of the second curve. Since the counts
agree in each dyadic square, we can match the zeros of each
frame divisor within that square, for instance in lexicographic
order. Matched points are at distance at most $\sqrt2 t$.
The recorded values of the two curves agree to within $O(t)$
on $\Lambda$ and on the probe grids.

\smallskip\noindent
\emph{Convergence of the two curves.}
The fixed marginals give tightness of the pairs $(y,y')$.
Pass to a weakly convergent subsequence and use the Skorokhod
representation theorem \cite[Theorem~6.7]{Bil}. Neither limiting curve is contained in any of
the coordinate hyperplanes. By the argument principle the
pullback divisors converge locally, and by the matching they
coincide for the two limiting curves. For the moment write
$g_i,g'_i$ for their coordinate ratios. Then
$u_i=\log|g_i/g'_i|$ is harmonic on the whole plane. For every
fixed $z$, stationarity of the marginals and
\eqref{e:logintegrable} give
\[
 \E|\nabla u_i(z)|
 \le C R^{-3}\E\int_{B(z,R)}|u_i|\dA=O(R^{-1}).
\]
Letting $R\to\infty$ and taking a countable dense set of centers,
we see that $u_i$ is almost surely constant. Thus $g_i/g'_i$ is
constant by holomorphicity. The two curves agree at $0$, which
almost surely lies off all the divisors, so every constant is
one. Every subsequential limit is therefore supported on the
diagonal, proving that the distance between $y'$ and $y$ tends
to zero in probability.

\smallskip\noindent
\emph{A bound for the second derivative.}
Return to the approximating curves. Fix a coordinate, omit the
subscript $i$ and put $G=g'/g$, reserving $\partial_z$ for
differentiation. Denote the matched zeros and poles by
$(a_\nu,a'_\nu)$, and let $\sigma_\nu$ be $1$ for zeros and
$-1$ for poles of $g$. Away from these points, we claim that
\begin{equation}\label{e:logsecond}
 \partial_z\left(\frac{\partial_z G}{G}\right)=
 \sum_\nu \sigma_\nu
 \left(\frac1{(z-a_\nu)^2}-\frac1{(z-a_\nu')^2}\right).
\end{equation}
Put $u=\log|G|$ and $\chi_R(z)=\chi(z/R)$, where $\chi$ is a
smooth cutoff equal to one on the unit disk and zero outside
the disk of radius two. In distributions,
\[
 \Delta(\chi_R u)=\chi_R\Delta u+
 2\operatorname{div}(u\nabla\chi_R)-u\Delta\chi_R .
\]
Convolve with $(2\pi)^{-1}\log|z|$ and apply $2\partial_z^2$.
On a fixed compact set and for large $R$, the left side gives
$\partial_z((\partial_zG)/G)$ away from the divisors. The first
term on the right gives the sum in \eqref{e:logsecond} with
the two fractions weighted by $\chi_R(a_\nu)$ and
$\chi_R(a'_\nu)$, respectively. After integration by parts
the last two terms together are bounded by
\[
 C R^{-4}\int_{R\le|w|\le 2R}|\log|G(w)||\,\dd A(w).
\]
Indeed, the differentiated kernel and its gradient on the
annulus are $O(R^{-2})$ and $O(R^{-3})$, respectively. By
\eqref{e:logintegrable} the expectation of the last display is
$O(R^{-2})$. For the atomic terms, replacing the two cutoff
values in a matched pair by the first one costs $O(tR^{-3})$
per point in a slightly larger annulus. By finite intensity,
the total expected error is $O(t/R)$. Both error bounds are
summable along dyadic radii, so the errors tend to zero almost
surely along these radii. The paired differences in the tail
are bounded on compact sets by $Ct(1+|a_\nu|)^{-3}$, summable
almost surely by finite intensity. This proves \eqref{e:logsecond}
with locally uniform convergence off the divisors.

If a path in $B(0,R)$, $R\ge2$, stays at distance at least
$d_*>0$ from the divisors of the first curve and
$\sqrt2t<d_*/2$, then the absolute value of the right hand
side of \eqref{e:logsecond} divided by $t$ is at most
\begin{equation}\label{e:bound}
 C_R\left((1+d_*^{-3})N_{2R+4}
      +\sum_{a_\nu}(1+|a_\nu|)^{-3}\right),
\end{equation}
where $N_s$ counts the points of the first divisors in $B(0,s)$.
Both counts in \eqref{e:bound} have finite expectation for fixed
$R$. Summing over all frame divisors gives a common bound for
all coordinates.

\smallskip\noindent
\emph{Tightness of the normalized differences.}
Starting with an arbitrary subsequence, pass to a Skorokhod
representation in which both curves converge locally uniformly
to the same limit. We pass to a further subsequence if necessary
to include the weighted count in \eqref{e:bound} for the first
curve. Its joint law with that curve is fixed, so the limiting
count is almost surely the weighted count of the limit curve.
By the argument principle, the local divisor counts
are also uniformly bounded along the represented subsequence
on every fixed compact set.
The segment $[0,1]$
almost surely misses the limiting divisors. On this segment
$G$ tends uniformly to $1$, so we may take the branch
$g_*=\log G$ tending uniformly to zero. Since the values of
the two curves agree to within $O(t)$ at the two endpoints,
$g_*(0),g_*(1)=O(t)$. By \eqref{e:bound}, $g_*''=O(t)$ on
the segment. Thus $g_*'(0)=O(t)$ by the identity
\[
 g_*'(0)=g_*(1)-g_*(0)-\int_0^1(1-x)g_*''(x)\,\dd x.
\]
Continuing the logarithm along paths from $0$ and integrating
\eqref{e:bound} twice now gives
\[
 G-1=O(t)
\]
locally uniformly off the limiting divisors. Indeed, each compact
subset of their complement can be covered by finitely many disks
joined to $0$ by paths staying a positive distance from the
divisors. The coordinate differences of the two curves are
therefore $O(t)$ on this complement, locally uniformly. About
each omitted point take a small disk mapped into a common
coordinate chart by the limiting curve and, eventually, by both
approximants. Applying the maximum principle to the coordinate
differences on this disk gives the same estimate everywhere.

In each such chart the normalized holomorphic coordinate
differences are locally bounded, and so are their first
derivatives by Cauchy's estimates. The $C^2$ bounds for
$\kappa$ in smaller charts give the corresponding local
bounds for the normalized embedded differences and their first
derivatives. These bounds hold almost surely for the whole
represented subsequence. Choosing deterministic bounds on the
successive disks with summable exceptional probabilities, we get
tightness by the Arzel\`a--Ascoli theorem. Since we started
with an arbitrary subsequence, this proves the claimed tightness.

In a smaller chart, the coordinate functions on $\kappa(Y)$
extend smoothly to an ambient neighborhood. Taylor's formula
thus recovers the limits of the normalized coordinate differences
from a limit of the embedded differences. The former are
holomorphic and transform by the differentials of the changes
of chart. Hence every limit has the form $(y,y,\dd\kappa(v))$
for a holomorphic section $v$ of $y^*T_Y$.
The joint law of $(y,v)$ is $P\Lambda$-invariant.

\smallskip\noindent
\emph{The logarithmic moment.}
Include the weighted count, as above, in the convergence giving
$v$. Off the limiting divisors put $q_i=\dd\log(H_i/H_0)(v)$.
This is the local limit of $\log G_i/t$ with the branch near $1$.
For $z$ in the period square, use the segment $[0,1]$ to bound
the first derivative at $0$, and then integrate along $[0,z]$.
Let $d_z$ be the distance of the union of these segments from the
limiting divisors, capped at one. For each fixed $z$ this distance
is almost surely positive. Passing to the limit in
\eqref{e:bound}, we obtain
\[
 |q_i(z)|\le C_R\left(A_0+A_1+
 (1+d_z^{-3})(1+N_{2R+5}+W)\right).
\]
Here $B(0,R)$ contains both segments, $W$ is the weighted count
in \eqref{e:bound}, and for $a=0,1$ we may take $A_a$ to be a
constant times $1+\sum_{i=0}^m\|H_i(y(a))\|^{-1}$ in unit
homogeneous representatives. Indeed, $\dd\kappa(v(a))$ is
bounded at the two endpoints by the quantization of their
values. Differentiating the coordinate ratios logarithmically
gives the asserted bound there. By the choice of frame,
$\E\log A_a<\infty$.

For $0<s<1$, the $s$-neighborhood of the two segments has area
at most $C_Rs$. By finite intensity, $\Prob(d_z<s)\le C_Rs$.
Consequently $\E|\log d_z|$ is uniformly bounded on the period
square. In the Fubini--Study metric the norm of $v(z)$ is
bounded by a constant times $\max_i|q_i(z)|$. Indeed, in a unit
representative $(Z_i)$, the vector with coordinates $Z_iq_i(z)$,
where $q_0=0$, projects to $v(z)$. The metric on $Y$ is
comparable to the induced metric. Since the two counts have
finite first moments, taking logarithms and integrating gives
\begin{equation}\label{e:moment}
 \E\int_{[0,P)^2}\log^+\|v(z)\|\dA(z)<\infty .
\end{equation}
\end{proof}

\subsection{Resampling at several precisions}\label{sec:entropy}

For each $J$, let $C_J$ be a $\Lambda$-process on a countable
alphabet obtained equivariantly from $f$, with finite one-site
entropy. We allow the process to depend on $J$ and put
\begin{equation}\label{e:conditionalbeta}
 \beta_C=\limsup_{J\to\infty}\frac{h(U_J\mid C_J)}{J}.
\end{equation}
If $C_J$ is constant, then $\beta_C=\beta$. In
Section~\ref{sec:relative} we shall use observations of the
factor curve at precision $2^{-J}$ for both versions of
Theorem~\ref{t:relative}.

\begin{prop}\label{p:variation}
Let $(Y,y)$ be a model over $X$ and let a finite list of probes
have total cost $c_*<\beta_C$. Then on a stationary extension
there exists a stationary holomorphic section $v$ of $y^*T_Y$
such that $\Prob(v\not\equiv0)>0$, $\E\log^+\|v(0)\|<\infty$,
and $v$ satisfies all the conditions
\begin{equation}\label{e:grids}
 \ell(T^a f)v(a)=0\qquad (a\in u+a_0+s\Lambda)
\end{equation}
with a common phase $u$.

More precisely, the joint law is obtained by translating a
$P\Lambda$-invariant law by an independent uniform point of a
period square. Before this translation, the grids have phase
zero and $f$ has its original law. Hence at each prescribed
grid site, any finite collection of measurable factors of $f$
has its usual one-point law. This holds before conditioning on
$v\not\equiv0$.

Before translation the law of $(y,y,\dd\kappa(v))$ is a limit
as in Lemma~\ref{l:tight} along a sequence with $j\to\infty$
and $J-j\to\infty$. The two samples agree on the entire process
$C_J$, and $J$ runs through a subsequence realizing the limsup
in \eqref{e:conditionalbeta}.
\end{prop}
\begin{proof}
For jointly stationary processes $V,W$ on $P$-squares with
finite one-cell entropies, we have
\begin{equation}\label{e:conditional}
 h(V,W)-h(W)\le P^{-2}H(V_{\rm cell}\mid W_{\rm all}),
\end{equation}
where the cell is one $P$-square and $W_{\rm all}$ is the entire
process. Indeed, in a large block use the chain rule and bound
the conditional entropy of each interior cell by conditioning
only on the $W$-observations in a fixed neighborhood of the cell.
For boundary cells use the unconditional entropy. First let the
block size tend to infinity and then let the neighborhoods
increase to the whole lattice. Conditional entropies converge
since $V_{\rm cell}$ has finite entropy.

\smallskip\noindent
\emph{Recording the linear functionals.}
The coefficients of a probe may depend on the whole curve.
We record them at a coarse precision and use the same record
at every intermediate scale. By orthogonal projection onto the
image of $\dd\kappa$ and a positive measurable rescaling, write
each functional as a real row $r$ of norm at most one acting on
$\dd\kappa(v)$. Choose a subsequence of $J$ realizing the limsup
in \eqref{e:conditionalbeta} and put $n=\lfloor\sqrt J\rfloor$.
For each probe and each site $a$ of its grid at phase zero put
\[
 r_a=r(T^a f),\qquad r_{n,a}=2^{-n}\lfloor 2^n r_a\rfloor ,
\]
where the integer part is taken coordinatewise. At this site
record the pair
\begin{equation}\label{e:frozen}
 \left(2^n r_{n,a},\,
       \left\lfloor 2^J r_{n,a}\kappa(y(a))\right\rfloor\right).
\end{equation}
Write $A_{n,J}$ for the resulting process on $P$-squares. Then
\begin{equation}\label{e:cost}
 h(A_{n,J})\le c_*(J+b'n)+O(1)=c_*J+o(J).
\end{equation}
Indeed, the first entry in \eqref{e:frozen} has $O(2^{b'n})$
possible values. The second has $O(2^J)$ since both $r_{n,a}$
and $\kappa$ are bounded. There are $c_*P^2$ pairs per
$P$-square, counting repetitions. Put
\[
 W_{n,J}=(A_{n,J},C_J).
\]
We keep $W_{n,J}$ fixed while refining $Q_j$ from $n$ to $J$
(Figure~\ref{fig:scales}).

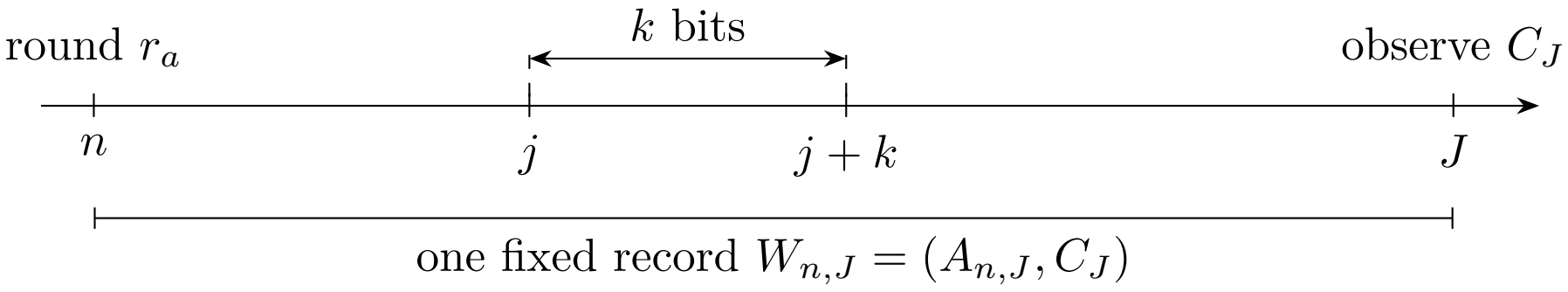
\begin{figure}[htbp]
\centering
\begingroup
\begin{tikzpicture}[x=1cm,y=.85cm,font=\small]
  \draw[-{Stealth[length=1.7mm]}] (-.4,0)--(10.95,0);
  \foreach \x/\lab in {0/n,3.3/j,5.7/{j+k},10.3/J}{
    \draw (\x,-.10)--(\x,.11);
    \node[below] at (\x,-.10) {$\lab$};
  }
  \draw[<->,>=Stealth] (3.3,.42)--node[above] {$k$ bits} (5.7,.42);
  \draw[dashed] (3.3,.08)--(3.3,.52) (5.7,.08)--(5.7,.52);
  \draw[|-|] (0,-1)--node[below] {one fixed record $W_{n,J}=(A_{n,J},C_J)$} (10.3,-1);
  \node[above,align=center] at (0,.19) {round $r_a$};
  \node[above,align=center] at (10.3,.19) {observe $C_J$};
\end{tikzpicture}
\caption{The two copies agree on $Q_j$ and $W_{n,J}$. When we
sum the entropy increments from $j$ to $j+k$, the cost of
$A_{n,J}$ in \eqref{e:cost} is counted only once.}
\label{fig:scales}
\endgroup
\end{figure}

\smallskip\noindent
\emph{Choice of an intermediate precision.}
Put $\delta=\beta_C-c_*>0$ and $F_j=h(Q_j,W_{n,J})$ for
$n\le j\le J$. Since $Q_J$ includes $U_J$, we have, by
\eqref{e:cost} and $h(Q_n)=O(n+1)$,
\[
 F_J-F_n\ge h(U_J\mid C_J)-h(A_{n,J})-h(Q_n)
          \ge (\delta-o(1))J .
\]
Let $M$ count the frame zeros in a $P$-square, and put
$D_*=BP^2+2M$. Its law is independent of $J$ and $\E D_*<\infty$.
By the refinement count in \eqref{e:finite} and
\eqref{e:conditional}, $F_{j+s}-F_j\le sP^{-2}\E D_*$
whenever $n\le j<j+s\le J$.

Set $K_P=P^{-2}(1+\E D_*\log_2 3)$ and fix a positive integer
$k$ such that $k\delta/2>K_P$. Put $m=\lfloor(J-2n)/k\rfloor$.
Since $J-(n+mk)<n+k$, we have $F_J-F_{n+mk}=o(J)$. Thus for every
sufficiently large $J$ in our subsequence there is a
$j=n+lk$, $0\le l<m$, such that
\[
 F_{j+k}-F_j\ge k\delta/2 .
\]
Indeed, otherwise $F_{n+mk}-F_n\le mk\delta/2\le J\delta/2$.
In particular, $j\ge n$ and $J-j\ge n+k$.

\smallskip\noindent
\emph{Resampling.}
At this $j$ take two conditionally independent copies of the
sample given $(Q_j,W_{n,J})_{\rm all}$. Their joint law is
$P\Lambda$-invariant by equivariance of the observations and
uniqueness of disintegration. At each probe site $a$ write
$\Delta_a=\kappa(y'(a))-\kappa(y(a))$. The two entries of
\eqref{e:frozen} agree, so the copies use the same row $r_{n,a}$
and $|r_{n,a}\Delta_a|\le 2^{-J}$. Since $Q_j$ records the
values at the probe sites, $|2^j\Delta_a|_\infty\le1$. Hence
\[
 |r_a\,2^j\Delta_a|\le 2^{j-J}+b'2^{-n}\longrightarrow0 .
\]
Take a subsequential limit as in Lemma~\ref{l:tight}. We may
include all the true rows $r_a$ of the first sample in the
convergence, since there are countably many and their joint
law with $y$ is fixed. Thus the limiting section $v$ satisfies
all the probe conditions at phase zero.

\smallskip\noindent
\emph{Nonvanishing.}
Suppose that $v\equiv0$ almost surely. Compare the two
$Q_{j+k}$-names in one $P$-square. Call the pair of names
good if the following two conditions hold.
\begin{enumerate}[label=\textup{(\alph*)}]
\item The recorded real coordinates, after quantization, differ
by at most one in each coordinate.
\item For each divisor the zeros can be matched so that the
indices of their dyadic squares differ by at most one in each
direction.
\end{enumerate}
The probability of this event tends to one. Indeed, take a
Skorokhod representation along the chosen subsequence. The two
curves converge locally uniformly to the same curve and their
normalized differences converge locally uniformly to zero.
For (a), take a compact set containing the period square and
its translates by $S$. Smoothness of $\iota\circ\pi$ gives an
error $o(2^{-j})$ there also for the unquantized observations
of $f$. For (b), the limiting frame zeros are
simple and lie off the boundary almost surely.
In a small disk about each of the finitely many
zeros, take a local equation $h$ of the corresponding divisor.
Since the normalized differences converge to zero also in local
coordinates, $h(y')-h(y)=o(t)$ uniformly on the boundary of
that disk, where $t=2^{-j}$. The estimate \eqref{e:displacement}
in Lemma~\ref{l:displacement} gives a displacement of $o(t)$. The side of a refined square is
$t2^{-k}$. This proves both assertions.

The $Q_j$-name determines $D_*$.
Conditionally on $(Q_j,W_{n,J})_{\rm all}$, the two fine names
are independent. We may therefore condition additionally on the
second fine name without changing the conditional entropy of the
first. On the good event there are at most $3^{D_*}$ possibilities
for the first fine name. Indeed, list the zeros of the second
name in the order of their squares, including repetitions, and
choose one of at most three indices in each direction for each
matched zero. On the complementary event there are at most
$2^{kD_*}$ possibilities by the refinement count. Recording
whether the pair is good takes at most one bit. Since $Q_{j+k}$
refines $Q_j$, \eqref{e:conditional} gives
\begin{align}
 &h(Q_{j+k},W_{n,J})-h(Q_j,W_{n,J})\notag\\
 &\hspace{18mm}\le P^{-2}\left(1+\E D_*\log_2 3+
             k\E[D_*\one_{\rm bad}]\right). \label{e:increment}
\end{align}
Since $k$ is fixed and $D_*$ has a fixed integrable law,
$\E[D_*\one_{\rm bad}]\to0$ by uniform integrability. Thus
\eqref{e:increment} gives, along the chosen subsequence,
\[
 k\delta/2\le\limsup_{J\to\infty}(F_{j+k}-F_j)\le K_P ,
\]
contrary to the choice of $k$. Thus $\Prob(v\not\equiv0)>0$.
No uniform bound on $h(C_J)$ was needed, since this term
cancels in the lower bound for $F_J-F_n$.

\smallskip\noindent
\emph{Stationarity.}
Translate $(y,v)$ by an independent uniform point $w$ of the period
square. The resulting law is stationary under $\C$, since the
original law is $P\Lambda$-invariant. The common phase in
\eqref{e:grids} is $u=-w$ modulo $P\Lambda$. An unshifted site
$b$ becomes $b-w$, and $T^{b-w}T^w f=T^b f$. For every fixed
$w$ the original law of $f$ gives $y(T^w f)=T^w y(f)$ almost
surely. By independence and Fubini's theorem this holds for the
random $w$ as well, simultaneously for any fixed finite list of
auxiliary maps. At the shifted sites their values are therefore
those of the original maps at the countably many fixed sites $b$.
This proves the assertion on the grid marginals before any
restriction to $\{v\not\equiv0\}$. Averaging \eqref{e:moment}
over the period square gives $\E\log^+\|v(0)\|<\infty$.
\end{proof}

\subsection{The cost of forcing a section to vanish}\label{sec:cost}

Proposition~\ref{p:variation} gives a lower bound for the cost of
excluding all nonzero variations. To obtain an upper bound, put
$d_+(E)=\deg E^{>0}$ for a bundle with the ordinary slope
filtration, with the convention $\deg 0=0$. By the filtration,
$d_+(E)$ is the maximum degree of a subspace of $E_\K$, including
the zero subspace. We realize the relevant subspaces and maps
over $\K$ on a common smooth model. In view of the grid marginals
in Proposition~\ref{p:variation}, every fixed proper algebraic
exceptional set is almost surely avoided at all grid sites.

\begin{lemma}\label{l:probes}
For every $\eta>0$ there is a finite list of linear observations
of total cost at most $2d_+(E)+\eta$ with the following property.
On any stationary extension with the grid marginals of
Proposition~\ref{p:variation}, every stationary holomorphic
section of the pullback of $E$ satisfying \eqref{e:growth}
and annihilated by all these observations vanishes identically
almost surely. If at the grid sites the section is obtained from
a tangent section by measurable pointwise linear maps depending
on $f$, the observations can be taken as probes of that tangent
section.
\end{lemma}
\begin{proof}
Fix a positive integer $P$. Let $0<\sigma_1<\cdots<\sigma_l$ be
the distinct positive slopes, put $\sigma_0=0$ and set
$N_i=\lfloor P^2\sigma_i\rfloor+1$ for $0\le i\le l$. In particular
$N_0=1$. Choose $N_l$ distinct offsets modulo $P\Lambda$ and a
measurable frame adapted to the slope filtration.

On the first coset test all the real coordinates of the section.
By Lemma~\ref{l:zeros} with $a=0$, the section takes values in
$E^{>0}$. For $1\le i\le l$, suppose that it takes values in
$E^{>\sigma_{i-1}}$ and vanishes on the first $N_{i-1}$ cosets.
On cosets $N_{i-1}+1,\ldots,N_i$ test all real coordinates of
$E^{>\sigma_{i-1}}$, extending the rows measurably to $E$.
The section then vanishes on a union of cosets of density
$N_i/P^2>\sigma_i$. By Lemma~\ref{l:zeros} it takes values in
$E^{>\sigma_i}$. This also applies if $N_i=N_{i-1}$. At the
last step the subspace is zero, including when $l=0$.

Let $m_i$ be the multiplicity of $\sigma_i$ for $i\ge1$ and let
$m_0$ be the total rank of the pieces of nonpositive slope.
We test the $m_i$ complex coordinates on precisely $N_i$ cosets.
The total cost is
\[
 \frac{2}{P^2}\sum_{i=0}^l m_iN_i
 \le 2\sum_{i=1}^l m_i\sigma_i+\frac{2\rk E}{P^2}
 =2d_+(E)+\frac{2\rk E}{P^2}.
\]
Choose $P$ so large that $2\rk E/P^2<\eta$. All the rows
are specified in advance. Their coefficients at the grid sites
are measurable functions of the translated sample, as required
in \eqref{e:frozen}. Composing with the given pointwise linear
maps proves the last assertion.
\end{proof}

\section{Positive directions under refinement}\label{sec:stable}

In this section we construct a subspace of positive minimum slope
which is tangent to the fibers of $\psi$ and projects injectively
to $T_X$. The sections obtained in Section~\ref{sec:resample}
depend on the sample, and so may the subspace they determine.
Even if we add this subspace as a Grassmann coordinate, we still
have to choose tangent directions on the resulting model. We
shall make these choices in such a way that the differential of
each successive projection induces an isomorphism between the
chosen subspaces at the generic point.

\subsection{Conditioning on a morphism}\label{sec:relative}

Let $\psi:X\to L$ be as in Theorem~\ref{t:relative}. Taking $L$
to be a point gives the absolute case. In both versions of the
theorem we take $C_J=U_J^\psi$ in Proposition~\ref{p:variation}.
For quantized observations we use the prescribed grid. When
conditioning on the entire factor curve, we may choose any
grid as in \textup{(ii)}, since smoothness of $\psi$ and finite
mean area of $f$ give $e_{\psi f}<\infty$. Indeed, each finite
block of $C_J$ is determined by $\psi\circ f$, so
\[
 h(U_J\mid C_J)\ge h(U_J\mid\psi\circ f).
\]
Since $h(U_J\mid C_J)\le h(U_J)$, we have
$\beta\ge\beta_C\ge\beta_*>0$ in either case.

Let $\pi_0:Z_0\to X$ be the composition of a resolution of the
almost sure image closure $Y$ with the inclusion $Y\subset X$.
By Section~\ref{sec:field}, $f$ lifts to $Z_0$. Throughout this
section we consider smooth projective models $M$ over $Z_0$.
Write $\pi_M:M\to X$ for the induced morphism and $y_M$ for the
auxiliary curve on $M$. Morphisms between models are understood
to be compatible with the auxiliary curves. In particular, they
are dominant.

On each $M$ the sections $v$ supplied by
Proposition~\ref{p:variation} satisfy
\begin{equation}\label{e:verticalfactor}
 \dd(\psi\circ\pi_M)(v)=0.
\end{equation}
Before the uniform translation the two samples agree on the
entire $C_J$-name. At every sampling site of $U_J^\psi$ their
projections to $L$ are therefore within $O(2^{-J})$ of one another. Since
$2^{j-J}\to0$, the chain rule shows that the projected section
vanishes almost surely at all these sites. In case \textup{(i)},
the estimate in the proof of Lemma~\ref{l:grid} gives the same
$O(2^{-J})$ bound on the whole plane, proving
\eqref{e:verticalfactor} in this case.

It remains to consider case \textup{(ii)}. Write $g=\psi\circ f$
and fix the prescribed embedding $L\subset\PP^N$, where $N\ge1$.
After the uniform translation, the projected section is stationary
and vanishes on a translate of the given union of $t$ cosets.
The map sending a tangent vector
at $[Z]$ with representative $\dot Z$ to $Z\wedge\dot Z$ defines
a bundle injection
\[
 T_{\PP^N}\longrightarrow
 \OO_{\PP^N}(2)\otimes\bigwedge\nolimits^2\C^{N+1}.
\]
Adding a multiple of $Z$ to $\dot Z$ leaves the wedge unchanged,
and rescaling the representatives multiplies it by the square
of the scalar. The pullback of the target to $M$ by
$\psi\circ\pi_M$ is a direct sum of line bundles of degree
$2e_g$, where $e_g=\E\int_{[0,1)^2}g^*\omega_{\rm FS}$.
Its maximum slope is therefore $2e_g$. The moment estimate in
Proposition~\ref{p:variation} gives \eqref{e:growth} for the
image section. As $t>2e_g$, Lemma~\ref{l:zeros} with $a=2e_g$
implies that this section vanishes identically. This proves
\eqref{e:verticalfactor}.

\subsection{A lower bound for the degree}

Consider the two kernels over $\K$
\[
 V_M=\ker\dd\pi_M\ \subset
 H_M=\ker\dd(\psi\circ\pi_M)\ \subset\ (T_M)_\K .
\]
By \eqref{e:verticalfactor} the variation takes values in $H_M$.
To distinguish the directions which project nontrivially to $T_X$,
put $n_X=\dim X$ and choose
\begin{equation}\label{e:budget}
 0<\lambda<\beta_C/(2n_X).
\end{equation}
Here $n_X>0$ since $\beta_C>0$. Give $H_M$ the filtration with
weight zero on $V_M$ and weight $-1$ on $H_M/V_M$. Thus
\begin{equation}\label{e:weight}
 d_\lambda(A)=\deg A-\lambda\rk(\dd\pi_M|_A)
 \qquad (A\subset H_M).
\end{equation}
Denote by $S_M=H_M^{>0,\lambda}$ the positive part in
Lemma~\ref{l:hn}. If $p:N\to M$ is a morphism of models, then
$\dd p$ maps $H_N$ into $H_M$ and $V_N$ into $V_M$. Hence it
preserves the filtration and takes $S_N$ into $S_M$. On a
common refinement these are regular bundle maps. Indeed, once
the subspaces are realized as subbundles, the composite of the
differential with the projection to the corresponding quotient
is zero generically and hence everywhere.

\begin{lemma}\label{l:nonzero}
For every model $M$ we have
\[
 d_+(H_M)\ge\beta_C/2,\qquad
 d_\lambda(S_M)\ge\beta_C/2-n_X\lambda>0.
\]
\end{lemma}
\begin{proof}
Realize $H_M$ as a subbundle of the pullback of $T_M$ on a
refinement. Suppose $2d_+(H_M)<\beta_C$. Choose
$0<\eta<\beta_C-2d_+(H_M)$ in Lemma~\ref{l:probes} and extend
the resulting rows to $T_M$ by orthogonal projection onto $H_M$.
The rows are measurable functions of $f$, as is the lifted
curve on the refinement. Their total cost is unchanged and
hence less than $\beta_C$.

Apply Proposition~\ref{p:variation} to these probes. By
\eqref{e:verticalfactor} the section $v$ lies in $H_M$ wherever
the differential defining the kernel has its generic rank.
The exceptional parameters are almost surely discrete, so its
projection to the quotient vanishes everywhere by holomorphy.
With the induced metric, $v$ still satisfies \eqref{e:growth}.
The grid marginals in Proposition~\ref{p:variation} ensure that
the extended rows restrict to the prescribed rows almost surely
at all sites. Lemma~\ref{l:probes} now forces $v\equiv0$ almost
surely, a contradiction.

By the slope filtration $S_M$ maximizes $d_\lambda$ among subspaces
of $H_M$. Comparing with the ordinary positive part and using
\eqref{e:weight} gives
\[
 d_\lambda(S_M)\ge d_\lambda(H_M^{>0})
 \ge d_+(H_M)-n_X\lambda .
\]
\end{proof}

\subsection{Recording the directions}

We call a model $M$ \emph{allowed} if every subspace of $V_M$
has nonpositive ordinary degree. Since $\pi_0$ is generically
immersive, $V_{Z_0}=0$ and $Z_0$ is allowed. On any allowed
model, $\dd\pi_M(S_M)\ne0$. Otherwise \eqref{e:weight} would
give $d_\lambda(S_M)=\deg S_M\le0$, contrary to
Lemma~\ref{l:nonzero}.

Given a subspace of $(T_M)_\K$, we say that a model
\emph{records} this subspace if it is obtained as follows.
Lift the auxiliary curve on $M$ to the Grassmann bundle
$\Gr(T_M)$ using the given subspace, take the Zariski closure
of the image of the lift and resolve it. The resulting model
maps generically immersively to $\Gr(T_M)$.

\begin{lemma}\label{l:allowed}
Any two allowed models admit a common allowed refinement. Smooth
projective birational modifications of allowed models are allowed.
If $M$ is allowed, the model recording $S_M$ is allowed as well.
\end{lemma}
\begin{proof}
For two allowed models $M_1,M_2$, take a resolution $N$ of the
joint image. The differential of $N\to M_1\times M_2$ is
generically injective and maps $V_N$ into
$V_{M_1}\oplus V_{M_2}$. The latter has no subspace of positive
degree by Lemma~\ref{l:hn}. The determinant comparison gives
the same assertion for $V_N$. The argument with one projection
applies to a birational modification.

Let $p:N\to M$ record $S_M$, and let $S\subset p^*T_M$ be the
tautological bundle. The relative tangent bundle of the Grassmann
projection is the bundle of homomorphisms from the tautological
bundle to its quotient. Thus the differential to the Grassmann
bundle gives a regular, generically injective map
\[
 K:=\ker\dd p\ \longrightarrow\ \Hom(S,p^*T_M/S)
\]
after realizing $K$ on a refinement. Give $K$ pure weight zero.
We claim that the map has image in $\Hom(S,H_M/S)$ and preserves
the filtration.

To see this, work on a dense open set where $V_M,H_M$ are
subbundles and the intersections of their pullbacks with $S$
have constant rank. For $F=V_M,H_M$ a vector tangent to a fiber
of $p$ leaves the ambient space $F$ fixed. Differentiating a local
section of $S\cap p^*F$ in that direction shows that the associated
matrix $C$ satisfies
\[
 C(S\cap p^*F)\subset (p^*F+S)/S .
\]
Taking $F=H_M$ proves the claim about the image, and taking
$F=V_M$ gives the filtration condition. The factorization is
regular on a common refinement as above.

If $H_M=S_M$ then $K=0$. Otherwise \eqref{e:tensor} gives
\[
  \mu^\lambda_{\max}(\Hom(S,H_M/S))
   =\mu^\lambda_{\max}(H_M/S)-\mu^\lambda_{\min}(S)<0 .
\]
Here we use the definition of $S_M$ as the positive part. For
any nonzero subspace of $K$ the filtered degree agrees with the
ordinary degree. The filtered injection just obtained and the
determinant comparison show that this degree is nonpositive.
Now let $A\subset V_N$. Since $A/(A\cap K)$ maps generically
injectively to $V_M$, its degree is also nonpositive. Adding the
degrees of $A\cap K$ and $A/(A\cap K)$ proves that $N$ is allowed.
\end{proof}

\subsection{Images of least rank}\label{sec:images}

The preceding estimate alone does not give injectivity on
the positive part. Consider ordinary bundle slopes on $\PP^1$.
Two quadrics without a common zero give an exact sequence
\[
 0\longrightarrow\OO(-1)\longrightarrow
 \OO(1)^{\oplus2}\longrightarrow\OO(3)\longrightarrow0 .
\]
The kernel has negative slope, whereas the positive part of the
middle term is the whole bundle. To obtain injectivity we first
pass to the images which persist under all allowed refinements.

Let $Z$ be a model dominated by an allowed model. For each
allowed $M$ mapping to $Z$, consider the image of $S_M$ in
$(T_Z)_\K$. Choose $M$ for which this image has least rank and
denote the image by $A_Z$. For any other choice $N$, take a
common allowed refinement of $M$ and $N$. Its two projections
to $Z$ agree, since they agree on the generic auxiliary curve.
By functoriality of the positive part, the image from this
refinement is contained in both images. Minimality of the rank
forces it to equal $A_Z$. Thus $A_Z$ is contained in every
such image and is independent of the minimizing model.

For any morphism $p:Z'\to Z$ between models of this kind we have
\begin{equation}\label{e:stable}
 \begin{gathered}
  \dd p(A_{Z'})=A_Z,\qquad \mu^\lambda_{\min}(A_Z)>0,\\
  d_\lambda(A_Z)\ge \beta_C/2-n_X\lambda .
 \end{gathered}
\end{equation}
Indeed, take a common allowed refinement $M$ attaining both
minima. The first equality follows by composing differentials.
The kernel of $S_M\to A_Z$ lies in $V_M$ and therefore has
nonpositive filtered degree, since its weight is zero.
The determinant comparison and Lemma~\ref{l:nonzero} give the
last inequality. In particular $A_Z\ne0$, so the minimum slope
assertion follows from the image comparison after
Lemma~\ref{l:hn}.

The model $Z'$ recording $A_Z$ is again dominated by an allowed
model. To see this, choose $M$ attaining the minimum for $Z$.
Record $S_M$ as in Lemma~\ref{l:allowed}, then project its
tautological plane to $T_Z$ on the open set of constant rank.
This gives a dominant rational map to $Z'$ by the definition of
the joint image. Resolve its graph and apply the birational
assertion of Lemma~\ref{l:allowed}. The same argument allows
arbitrary smooth projective birational modifications of $Z$.

\subsection{Exterior derivatives and injectivity}

Let $b:N\to M$ record $S_M$ for an allowed model $M$, and let
$S\subset b^*T_M$ be the tautological bundle. If $\theta$ is a
local section of the annihilator of $S$ in $b^*T_M^*$, write
$\widehat\theta=\theta\circ\dd b$ for the induced one-form on
$N$. For tangent vectors $a,c$ on $N$ projecting into $S$,
define $\mathcal L(a,c)$ modulo $S$ by
\begin{equation}\label{e:levi}
 \langle\theta,\mathcal L(a,c)\rangle
   =\dd\widehat\theta(a,c).
\end{equation}
This expression is linear over regular functions in $\theta$,
since the extra term in the product rule vanishes. In particular,
as $\dd b(S_N)\subset S$, we obtain a regular map
\[
 S_N\otimes S_N\longrightarrow b^*T_M/S
\]
on a common refinement. The exterior derivatives in \eqref{e:levi}
are computed on $N$ before pulling back their coefficients.

We claim that this map takes values in $H_M/S$ and preserves
the filtration. Work on a dense open set where the relevant
ranks are constant. The annihilator of $H_M$ is generated by
the differentials of pullbacks of local coordinates on $L$.
Each such differential annihilates $S$ after pullback to $N$,
and its induced one-form on $N$ is exact. By \eqref{e:levi},
$\mathcal L$ therefore takes values in $H_M/S$.

For two arguments in $S_N\cap V_N$ it remains to show that the
value lies in $(b^*V_M+S)/S$. Take a local section $\theta$ of
the annihilator of $b^*V_M+S$. Since $\theta$ annihilates
$b^*V_M$, its induced form on $N$ can be written as
\[
 \widehat\theta=\sum_i c_i\,\dd(x_i\circ\pi_N),\qquad
 \dd\widehat\theta=\sum_i\dd c_i\wedge\dd(x_i\circ\pi_N),
\]
where the $x_i$ are local coordinates on $X$ and the $c_i$ are
regular functions on the open set in $N$. The second form
vanishes on $V_N\times V_N$, as required. All other pairs have
total weight at most $-1$, a lower bound for the weights of
$H_M/S$. The factorization through $H_M/S$ is regular on a
common refinement. By
\eqref{e:tensor}, $S_N\otimes S_N$ has positive minimum filtered
slope, whereas $H_M/S$, if nonzero, has nonpositive
maximum filtered slope. It follows from Lemma~\ref{l:hn} that
\begin{equation}\label{e:levivan}
 \dd\widehat\theta(S_N,S_N)=0 .
\end{equation}

\begin{lemma}\label{l:stablelevi}
Let $p:Z'\to Z$ record $A_Z$. For each local section $\theta$
of the tautological annihilator of $A_Z$ on $Z'$ we have
\[
 \dd\widehat\theta(A_{Z'},A_{Z'})=0 .
\]
The map $\dd p:A_{Z'}\to A_Z$ is an isomorphism at the generic point.
\end{lemma}
\begin{proof}
Consider the successive projections
\[
 N\xrightarrow{b}M\xrightarrow{q}Z'\xrightarrow{p}Z,
\]
where $M$ is allowed and attains both minima in \eqref{e:stable},
and $b$ records $S_M$ (Figure~\ref{fig:images}).

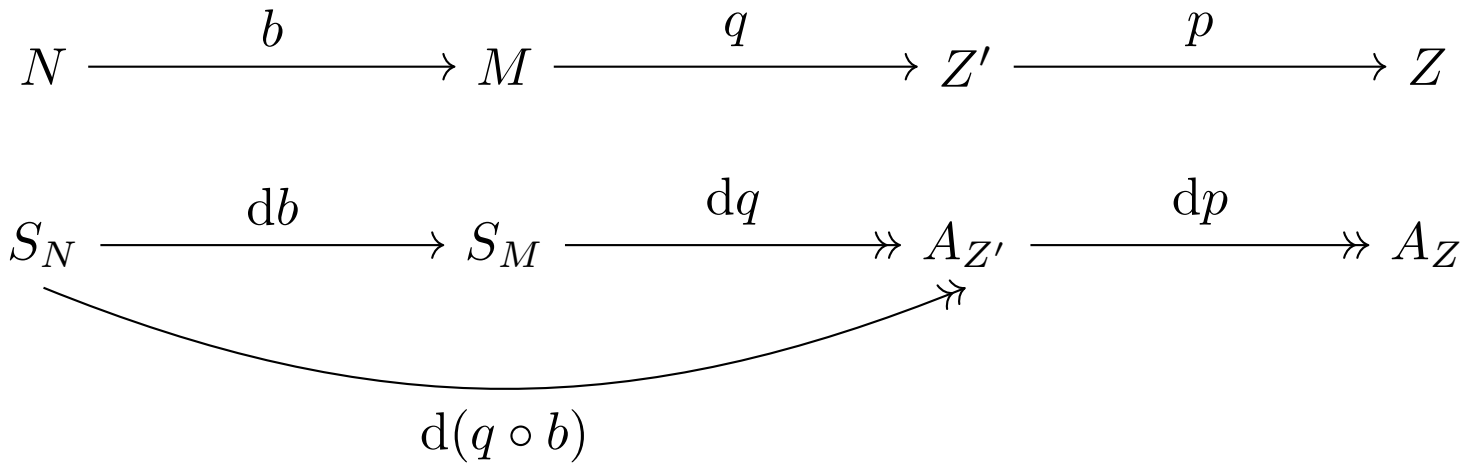
\begin{figure}[htbp]
\centering
\begingroup
\begin{tikzpicture}[x=3.05cm,y=1.18cm,font=\small]
  \node (n) at (0,1) {$N$};
  \node (m) at (1,1) {$M$};
  \node (zz) at (2,1) {$Z'$};
  \node (z) at (3,1) {$Z$};
  \node (sn) at (0,0) {$S_N$};
  \node (sm) at (1,0) {$S_M$};
  \node (azp) at (2,0) {$A_{Z'}$};
  \node (az) at (3,0) {$A_Z$};
  \draw[->] (n)--node[above] {$b$} (m);
  \draw[->] (m)--node[above] {$q$} (zz);
  \draw[->] (zz)--node[above] {$p$} (z);
  \draw[->] (sn)--node[above] {$\dd b$} (sm);
  \draw[->>] (sm)--node[above] {$\dd q$} (azp);
  \draw[->>] (azp)--node[above] {$\dd p$} (az);
  \draw[->>] (sn.south) to[bend right=22]
       node[below] {$\dd(q\circ b)$} (azp.south);
\end{tikzpicture}
\caption{The models and the induced maps over $\K$. Recording
$S_M$ gives $b$, and recording $A_Z$ gives $p$. The composite
$\dd(q\circ b)$ is surjective by minimality.}
\label{fig:images}
\endgroup
\end{figure}

Since $\dd q(S_M)=A_{Z'}$ and $\dd p(A_{Z'})=A_Z$, the form
$q^*\widehat\theta$ annihilates $S_M$ at the generic point.
Viewed as a section of $b^*T_M^*$ on $N$, it therefore
annihilates $S$. By \eqref{e:levivan} we have
\[
  (q\circ b)^*(\dd\widehat\theta)(S_N,S_N)=0 .
\]
Although $\dd b(S_N)$ may be smaller than $S_M$, minimality
gives $\dd(q\circ b)(S_N)=A_{Z'}$. This proves the first
assertion.

By \eqref{e:stable} it remains to show injectivity. Let
$k\in A_{Z'}\cap\ker\dd p$. The differential of the map to the
Grassmann bundle associates to $k$ a linear map
$C:A_Z\to T_Z/A_Z$. At the generic point $k\mapsto C$ is
injective. Choose local coordinates $x_j,y_i$ on $Z$ so that
the plane is the graph of a matrix $(u_{ij})$. For $w\in A_{Z'}$,
\[
 \widehat\theta_i=\dd y_i-\sum_j u_{ij}\,\dd x_j,\qquad
 \dd\widehat\theta_i(k,w)=-\sum_j k(u_{ij})\,\dd x_j(\dd p(w)).
\]
The right side is the $i$th component of $-C(\dd p(w))$.
It vanishes for every $w$, and $\dd p(A_{Z'})=A_Z$ by
\eqref{e:stable}. Thus $C=0$ and $k=0$.
\end{proof}

\section{An algebraic fibration}\label{sec:algebra}

By Lemma~\ref{l:stablelevi} each successive plane projects
isomorphically onto the preceding one. The plane at one level,
however, may be defined only over the function field of the next.
We shall use a uniform lower bound for the slopes to show that
the fields stabilize and that the planes are then tangent to the
fibers of a rational map.

\subsection{The successive Grassmann models}

Write $S_M(\lambda)$ and $A_Z(\lambda)$ to indicate the
dependence on $\lambda$. For $0<\lambda'\le\lambda$ we have
\[
 S_M(\lambda)\subset S_M(\lambda'),\qquad
 A_Z(\lambda)\subset A_Z(\lambda').
\]
Indeed, every nonzero quotient of $S_M(\lambda)$ has positive
filtered degree at $\lambda$, and all its weights are nonpositive.
Its filtered degree can only increase as $\lambda$ decreases.
The first inclusion follows from Lemma~\ref{l:hn}. For the second,
take a common allowed refinement attaining both minima, which is
possible since the class of allowed models is independent of $\lambda$.

Choose $\lambda$ satisfying \eqref{e:budget} for which
$\dim_\K A_{Z_0}(\lambda)$ is as large as possible. Then
$A_{Z_0}(\lambda')=A_{Z_0}(\lambda)$ for every $0<\lambda'\le\lambda$.
Starting with $Z_0$, let $p_i:Z_{i+1}\to Z_i$ record the
subspace $A_i=A_{Z_i}(\lambda)$. Write $K_i=\C(Z_i)\subset\K$
and denote by $\mathcal A_i\subset p_i^*T_{Z_i}$ the
tautological bundle on $Z_{i+1}$. By Lemma~\ref{l:stablelevi}
all the $A_i$ have the same rank $r$, where $1\le r\le n_X$.

In fact $A_{Z_i}(\lambda')=A_i$ for every $i$ and every such
$\lambda'$. Suppose this holds at level $i$. Then $p_i$ records
the same plane for both parameters. Lemma~\ref{l:stablelevi} shows
that the two nested spaces at level $i+1$ both project
isomorphically to $A_i$, so they coincide. This proves the assertion
by induction.

Each $A_i$ is vertical over $L$. It projects isomorphically
onto $A_0$ and therefore injectively into $T_X$ at the generic
point. Thus $A_i$ has pure weight $-1$. In particular
$\mu^\lambda_{\min}(A_i)=\pmin(A_i)-\lambda$ and
$d_{\lambda'}(A_i)=\deg A_i-r\lambda'$. By \eqref{e:stable},
$\deg A_i\ge\beta_C/2-(n_X-r)\lambda'$ for every
$0<\lambda'\le\lambda$. Letting $\lambda'\downarrow0$ here
and keeping $\lambda$ fixed in the minimum slope estimate gives
\begin{equation}\label{e:positive}
 \pmin(\mathcal A_i)>\lambda,\qquad
 \deg\mathcal A_i\ge\beta_C/2\qquad\text{for every }i
\end{equation}
for ordinary slopes and degrees. Both estimates also hold for
$A_W$ on any smooth projective birational modification $W\to Z_i$.
Indeed, for each $0<\lambda'\le\lambda$ the birational
differential identifies $A_W(\lambda')$ with $A_i$ at the generic
point by \eqref{e:stable}. Thus $A_W(\lambda')$ is independent of
$\lambda'$. We may now apply \eqref{e:stable} on $W$ itself,
without assuming that a birational differential preserves degrees.

\begin{prop}\label{p:alg}
For some $l\ge0$ there is a dominant rational map
$Z_l\dashrightarrow B$ to a projective variety $B$. Its relative
dimension is $r$ and its generic vertical tangent space is $A_l$.
\end{prop}

We first differentiate rational functions along the compatible
planes. We then use \eqref{e:positive} to bound the growth of
jets. Finally, we construct the base of the fibration from
finitely many functions constant in these directions.

\subsection{Differentiation along the planes}\label{sec:jetder}

Put $K_\infty=\bigcup_{i\ge0}K_i$. Choose $x_1,\ldots,x_r\in K_0$
whose differentials restrict to a basis of $A_0^*$. Such a choice is
possible since the differentials of rational functions span
the cotangent space at the generic point. By
Lemma~\ref{l:stablelevi} the same differentials give a basis
of each $A_i^*$.

\begin{lemma}\label{l:derivations}
There are commuting derivations $D_1,\ldots,D_r$ of $K_\infty$
over $\C$ such that $D_ax_b=\delta_{ab}$. On $K_i$ they give
the basis of $A_i$ dual to the $\dd x_b$, and
\begin{equation}\label{e:nextfield}
 K_{i+1}=K_i(D_a z:z\in K_i,\ 1\le a\le r).
\end{equation}
\end{lemma}
\begin{proof}
For $z\in K_i$ evaluate $\dd z$ on the $a$th vector of the dual
basis of $\mathcal A_i$ over $K_{i+1}$. The result $D_a z$ is
independent of the level at which we compute it, since the
projections identify the normalized bases. In the Grassmann
chart determined by the $\dd x_b$, the values $D_a z$ on
generators of $K_i$ give the coordinates of this basis and
hence determine the plane. Conversely, they are rational
functions of the plane. Since $Z_{i+1}$ is birational to the
Grassmann image recording the plane, this proves \eqref{e:nextfield}.

To check commutativity on $K_i$, take a form
$\theta=\sum_j h_j\,\dd z_j$ annihilating $\mathcal A_i$,
where $z_j\in K_i$ and $h_j\in K_{i+1}$. Differentiate
$\sum_jh_jD_bz_j=0$ by $D_a$ and subtract the identity with
$a$ and $b$ interchanged. We obtain
\[
 \theta([D_a,D_b])+
 \sum_j(D_ah_j\,D_bz_j-D_bh_j\,D_az_j)=0 .
\]
The sum is $\dd\widehat\theta$ on the two lifted vectors.
It vanishes by Lemma~\ref{l:stablelevi}. Thus the commutator
on $K_i$ lies in $A_i$ after extension of scalars to $K_{i+2}$.
It kills all $x_b$, so it is zero.
\end{proof}

\subsection{Growth of jets}\label{sec:jetgrowth}

Write $C_*=\bigcap_{a=1}^r\ker D_a$ for the field of constants.
The $x_b$ are algebraically independent over $C_*$. Indeed,
given a nonzero polynomial relation of least total degree, apply
the $D_a$ to obtain relations from all its partial derivatives.
In characteristic zero one of these polynomials is nonzero,
contradicting minimality.

Fix a very ample line bundle $H$ on $Z_0$ and a nonzero section
$s_0$ of $H$ among the coordinates of the embedding. For $m\ge1$
let
\[
 V_m=\operatorname{span}_{C_*}
 \{s/s_0^m:s\in H^0(Z_0,H^m)\}\subset K_\infty .
\]
We adapt the Taylor expansion argument of Campana and P\u{a}un
\cite[\S4.1, in particular (27)--(29)]{CP}. Here each
differentiation may take us to a new model.

\begin{lemma}\label{l:jetgrowth}
There is a constant $C$ independent of $m$ such that
$\dim_{C_*}V_m\le Cm^r$.
\end{lemma}
\begin{proof}
Choose sections $s_1,\ldots,s_N$ for which the ratios
$f_\nu=s_\nu/s_0^m$ form a $C_*$-basis of $V_m$. For a multi-index
$\gamma$ let $R_\gamma=(D^\gamma f_\nu)_{\nu=1}^N$ and put
\[
 W_j=\bigcap_{|\gamma|<j}\ker R_\gamma\subset K_\infty^N,
 \qquad W_0=K_\infty^N .
\]
The rows act linearly on columns over $K_\infty$.

\emph{The jets separate the columns.}
If $\bigcap_j W_j$ contained a nonzero column $c$, choose one
with the fewest nonzero entries and normalize one of them to $1$.
Differentiating $R_\gamma c=0$ gives
$R_\gamma D_a c=-(D_aR_\gamma)c=0$, since $D_aR_\gamma$ is
again a row. Thus $D_a c$ lies in the intersection and has
smaller support if nonzero. It follows that $c\in C_*^N$,
contradicting independence in the row of order zero.
Consequently $W_j=0$ for all large $j$ by finite dimensionality.

\smallskip
\noindent\emph{The degree of a jet.}
Choose $t$ with $W_t=0$. After extending scalars to $\K$, realize
the flag $W_0\supset\cdots\supset W_t$ in the trivial bundle
of rank $N$ on a refinement of $Z_t$. We claim that for $0\le j<t$
the derivatives of order $j$ give a regular map
\begin{equation}\label{e:jets}
 W_j/W_{j+1}\longrightarrow
 H^m\otimes\mathcal A_0^*\otimes\cdots\otimes\mathcal A_{j-1}^*
\end{equation}
which is generically injective. We suppress pullbacks and take
the target to be $H^m$ for $j=0$.

To see this, write each $s_\nu$ in a local frame of $H^m$.
At the step from $Z_i$ to $Z_{i+1}$ evaluate the differentials
of the preceding coefficients on a local frame of $\mathcal A_i$.
This gives regular arrays on successive models. In the rational
frame $s_0^m$ and the normalized tangent frames, the rows of
order $j$ are exactly the $R_\gamma$ with $|\gamma|=j$, up to
repetitions. Only the basis sections are differentiated.
We apply the resulting rows to the columns afterwards.

At the generic point write the local coefficients as $uf_\nu$
and the frame vectors at level $i$ as
$L_{i,h}=\sum_a c_{i,ha}D_a$ on $K_i$, with $c_{i,ha}\in K_{i+1}$.
The compatibility of the derivations on successive fields gives,
for $j\ge1$,
\[
 \begin{aligned}
 L_{j-1,h_j}\cdots L_{0,h_1}(uf_\nu)
   ={}&u\sum_{a_1,\ldots,a_j=1}^r
       \left(\prod_{i=0}^{j-1}c_{i,h_{i+1}a_{i+1}}\right)
       D_{a_j}\cdots D_{a_1}f_\nu\\
     &+\sum_{|\gamma|<j}b_\gamma D^\gamma f_\nu .
 \end{aligned}
\]
Indeed, whenever a derivative falls on $u$ or a frame coefficient,
fewer than $j$ derivatives act on $f_\nu$. The coefficients
$b_\gamma$ are independent of $\nu$. The second sum therefore
vanishes on $W_j$, and the first transforms by the tensor rule
in \eqref{e:jets}. The local maps on $W_j$ agree at the generic
point and hence everywhere by regularity. They vanish on $W_{j+1}$
and have precisely this kernel at the generic point.

\smallskip
\noindent\emph{Counting derivatives.}
Put $e=\deg H$ and $d_j=\dim W_j-\dim W_{j+1}$. By
\eqref{e:positive}, Lemma~\ref{l:hn} and \eqref{e:jets},
each nonzero quotient has maximum slope at most $me-j\lambda$.
The flag starts with a trivial bundle and ends at zero. Hence
\begin{equation}\label{e:budgetjets}
 0=\sum_{j\ge0}\deg(W_j/W_{j+1})
   \le\sum_{j\ge0}(me-j\lambda)d_j .
\end{equation}
Since $\sum_j d_j=N$, \eqref{e:budgetjets} gives
$\sum_j j d_j\le (me/\lambda)N$. For
$J=\lfloor 2me/\lambda\rfloor+1$ it follows that
\[
 \sum_{j\ge J}d_j\le \frac1J\sum_j j d_j\le\frac N2 .
\]
By commutativity there are at most $\binom{j+r-1}{r-1}$
distinct rows of order $j$. Hence
\begin{equation}\label{e:rank}
 N=\sum_{j\ge0}d_j\le 2\sum_{j<J}d_j
 \le 2\binom{J+r-1}{r}=O(m^r).
\end{equation}
\end{proof}

\subsection{Algebraization}\label{sec:finitelevel}

The remaining step is to show that finitely many constants
suffice to define the fibration.

\begin{lemma}\label{l:finitelevel}
If $\trdeg_{C_*} C_*K_0=r$, there are a finitely generated
extension $C_0$ of $\C$ in $C_*$ and an index $l$ such that
\[
 K_l=K_\infty=C_0K_0,\qquad \trdeg_{C_0}K_l=r .
\]
\end{lemma}
\begin{proof}
By the independence just proved, the $x_b$ form a transcendence
basis of $C_*K_0$ over $C_*$. Choose finitely many generators of $K_0$ over $\C$. Each
satisfies a polynomial equation over $C_*(x_1,\ldots,x_r)$.
Let $C_0$ be generated over $\C$ by the finitely many constants
in these equations. Then $C_0K_0$ is finite separable over
$C_0(x_1,\ldots,x_r)$ and is preserved by each $D_a$. Indeed,
for a generator $z$ with minimal polynomial $P$ over this last
field, differentiation gives
\[
 D_a z=-\frac{(D_a P)(z)}{P'(z)},
\]
where $D_a P$ denotes coefficientwise differentiation.
By \eqref{e:nextfield} every $K_i$ lies in $C_0K_0$.
Conversely, the generators of $C_0$ all belong to some common
$K_l$. This gives the asserted equalities.
\end{proof}

\begin{proof}[Proof of Proposition~\ref{p:alg}]
The affine coordinate ratios with denominator $s_0$ generate
$K_0$. If $r+1$ of them were algebraically independent over
$C_*$, their monomials of degree at most $m$ would give
$\binom{m+r+1}{r+1}$ independent elements of $V_m$ by
homogenization. This contradicts the bound \eqref{e:rank} in
Lemma~\ref{l:jetgrowth}.
Since $x_1,\ldots,x_r$ are algebraically independent over
$C_*$, we conclude that $\trdeg_{C_*} C_*K_0=r$.

Take a projective model $B$ of the field $C_0$ given by
Lemma~\ref{l:finitelevel}. The inclusion $C_0\subset K_l$
defines a dominant rational map $Z_l\dashrightarrow B$ of
relative dimension $r$. The normalized vectors spanning $A_l$
annihilate $C_0$. Since $A_l$ has rank $r$, it is the generic
vertical tangent space of this map.
\end{proof}

\section{Rationally connected fibers}\label{sec:fibers}
Proposition~\ref{p:alg} gives a fibration whose generic vertical
space has positive minimum slope. At a singular fiber, however,
the vertical foliation may have smaller degree than the
tautological bundle of vertical planes. We recover the degree
of the foliation by a sequence of blowups. This will allow us
to apply the rational connectedness criterion of Campana and
P\u{a}un.

\subsection{The vertical foliation}\label{sec:verticalfoliation}

Use the observations of Section~\ref{sec:relative}, so that
$\beta_C\ge\beta_*>0$, and fix $\lambda$ as in \eqref{e:positive}.
Resolve the map of Proposition~\ref{p:alg} and take its Stein
factorization. After resolving the base and the graph of
the induced map, we obtain morphisms of smooth projective varieties
\[
 X\xleftarrow{\ q\ }Z\xrightarrow{\ p\ }B ,
\]
where $Z$ is birational over $Z_l$, $q(Z)=Y$ and $p$ is
surjective with connected fibers. Indeed, $\C(B)$ is algebraically
closed in $\C(Z)$. Passing to the finite extension of the base
field in the Stein factorization leaves the generic vertical
space unchanged by separability. The auxiliary curve on $Z_l$
lifts to a stationary curve $y$ on $Z$, measurable in $f$, of
finite mean area and almost surely Zariski dense, with $q\circ y=f$
(Section~\ref{sec:field}).

Let $W\to Z$ be any smooth projective birational modification,
including the identity. By Section~\ref{sec:images} it is
dominated by an allowed model. The differential of $W\to Z_l$
identifies $A_W$ with $A_l$ at the generic point by
\eqref{e:stable}. Thus $A_W$ is precisely the generic vertical
space over $B$. It maps injectively to $T_X$ and trivially to
$T_L$. By \eqref{e:positive} and the determinant comparison,
\begin{equation}\label{e:verticalbounds}
 \pmin(A_W)>\lambda,\qquad
 \frac{\beta_*}{2}\le\frac{\beta_C}{2}\le\deg A_W
       \le r\,\pmax(q^*T_X).
\end{equation}
Here and below we suppress pullbacks to $W$. In particular these
bounds hold on every further modification.

By weak toroidalization \cite[Theorem~1.1]{ADK}, we may now
replace $Z$ and $B$ by smooth projective birational models on
which $p$ is toroidal with simple normal crossings boundaries.
We keep the notation $p,q,y$. The base field is unchanged, so
the fibers are still connected and \eqref{e:verticalbounds}
continues to hold. If $B$ is a point we take empty boundaries.

Let $\Sigma$ be the boundary on $B$ and set $D=(p^*\Sigma)_{\rm red}$.
The vertical foliation is the sheaf
$\mathscr F=\ker(\dd p:T_Z\to p^*T_B)$. To compare it with
the generic vertical planes, consider the relative logarithmic
tangent bundle
\[
 R=\ker\bigl(\logt{Z}{D}\longrightarrow p^*\logt{B}{\Sigma}\bigr).
\]
We record two local facts that will be used in the comparison.

\smallskip
\noindent\emph{The logarithmic differential is surjective.}
First take the full toroidal boundaries. In the completed local
rings the map is monomial in the uniformizing parameters of
\cite[p.~258]{ADK}. For a parameter with nonzero residue, its
logarithmic differential is a unit multiple of the differential
of the parameter minus its residue. In these bases the map is
given by the exponent matrix. The matrix has full row rank by
generic smoothness, and surjectivity descends by faithful
flatness of completion. Replacing the full source boundary by
$D$ enlarges the source of the differential. The map remains
defined since the pullbacks of the boundary equations on $B$
are supported on $D$. Thus $R$ is a vector bundle of rank $r$.

\smallskip
\noindent\emph{The map $R\to T_Z$ identifies $R$ with $\mathscr F$
as a sheaf.}
For a relative vector field $v$, at the generic point of a
component $x=0$ of $D$ a boundary equation pulls back to $ux^a$
with $u$ a unit and $a>0$. Since $v(ux^a)=0$, we have
$au\,v(x)=-xv(u)$. Thus $v$ is tangent to each component,
and its logarithmic projection vanishes generically and hence
everywhere. This proves the sheaf identification.

On individual fibers of the bundles, $R\to T_Z$ can drop rank
only where at least two components of $D$ meet. At a point
on just one component $x=0$, the kernel of the fiber map
$\logt{Z}{D}\to T_Z$ is spanned by $x\partial_x$. Its image
under the logarithmic differential has a nonzero component
$a$ for a boundary equation pulling back to $ux^a$.

\begin{prop}\label{p:transfer}
Let $p:Z\to B$ be a surjective toroidal morphism of positive
relative dimension between smooth projective varieties, with
connected fibers and boundaries as above. Let $(Z,y)$ be a
model over the fixed ergodic system $\Omega$ in the sense of
Section~\ref{sec:field}. For each smooth projective
birational modification $W\to Z$, let $A_W$ be the generic
vertical space over $B$, with degrees computed along the lift
of $y$. Suppose there are constants $\lambda>0$ and $b$ such
that for every such $W$,
\[
 \pmin(A_W)\ge\lambda,\qquad \deg A_W\ge b .
\]
Then $\pmin(R)\ge\lambda$ and $\deg R\ge b$. Moreover, the
general fiber of $p$ is rationally connected.
\end{prop}
\begin{proof}
We construct modifications $b_i:W_i\to Z$ on which the
degrees of the generic vertical spaces converge to $\deg R$.

\smallskip
\noindent\emph{Blowing up the boundary.}
Start with $(W_0,D_0)=(Z,D)$. At the beginning of each round
list the pairs of distinct boundary components. In order, blow
up the intersection of the current strict transforms of each
pair, skipping empty intersections. Use the reduced total
transform as boundary at each step. Denote the result after
$i$ rounds by $(W_i,D_i)$, with $D_i=(b_i^*D)_{\rm red}$.
If the components are disjoint, use the identity thereafter.

The centers are smooth and the boundary remains simple normal
crossings. In the chart $(x,t)\mapsto(x,xt)$ the forms
$\dd x/x,\dd(xt)/(xt)$ generate the same bundle as
$\dd x/x,\dd t/t$. The other chart is symmetric. Hence the
logarithmic tangent bundle pulls back isomorphically and the
relative logarithmic bundle on $W_i$ is $R_i=b_i^*R$.

\smallskip
\noindent\emph{The loss of degree.}
Realize $A^{(i)}=A_{W_i}$ as a subbundle on a refinement.
The map $R_i\to T_{W_i}$ factors through $A^{(i)}$ since the
projection to the quotient vanishes generically. Let $\Delta_i$
be the zero divisor of the determinant of $R_i\to A^{(i)}$
along the lifted curve, viewed as a counting measure. By
Lemma~\ref{l:jensen}(ii),
\begin{equation}\label{e:detloss}
 I(\Delta_i)=\deg A^{(i)}-\deg R .
\end{equation}
Write $y_i$ for the lift to $W_i$ and
$m_i(z)=\operatorname{ord}_z(y_i^*D_i)$. We claim that
\[
 \operatorname{ord}_z\Delta_i\le m_i(z).
\]
Indeed, where $D_i$ is given by $x_1\cdots x_h=0$, the matrix of
$R_i\to T_{W_i}$ has the form
$\operatorname{diag}(x_1,\ldots,x_h,1,\ldots,1)C$.
Some maximal minor of $C$ is a unit, since $R_i$ is a subbundle
of the logarithmic tangent bundle. The corresponding minor of
the product has order at most $m_i(z)$ along the curve. It is
divisible by the determinant of $R_i\to A^{(i)}$ on the
refinement, proving the claim.

Fix a parameter where the lifted curve meets two components
with orders $a,c>0$. Blowing up their intersection replaces
these orders by $\min(a,c)$ and $|a-c|$, with zero indicating
a component missed by the lift. All other orders are unchanged.
The total order of the reduced boundary thus drops by $\min(a,c)$.
Each round decreases this order whenever at least two components
meet the curve at the given parameter. Indeed, either an earlier
center meets the point or the chosen pair is still present at
its turn.

Once the lift meets at most one component, further blowups
leave a neighborhood of the point unchanged and the determinant
is nonzero by the local rank calculation. Otherwise each of the
first $i$ rounds lowers the total order by at least one. Thus
\[
 \operatorname{ord}_z\Delta_i
 \le \max\{m_0(z)-i,0\}.
\]
Almost surely none of the countably many lifts is contained in
its boundary, so the estimate holds for all $z$ on the same
sample. Since $I([y^*D])<\infty$ by Lemma~\ref{l:jensen}(ii),
dominated convergence on the unit square gives $I(\Delta_i)\to0$.

\smallskip
\noindent\emph{Slopes and rational connectedness.}
Equation~\eqref{e:detloss} yields $\deg R=\lim_i\deg A^{(i)}\ge b$.
For a proper subspace $P\subset R_\K$, let $P_i$ be its
saturated image in $A^{(i)}$. Since $\deg P_i\ge\deg P$,
\[
 \deg(R/P)\ge\deg(A^{(i)}/P_i)-I(\Delta_i)
 \ge\lambda\rk(R/P)-I(\Delta_i).
\]
Letting $i\to\infty$ proves $\pmin(R)\ge\lambda$.

Let $\alpha=\alpha_y$ be the movable class on $Z$. For any
nonzero torsion-free algebraic quotient $\mathscr G$ of
$\mathscr F\simeq R$, apply \eqref{e:comparison} to
$\mathscr G^*\subset R^*$. Duality gives
\[
 -\alpha\cdot c_1(\mathscr G)
 \le\deg\big((\mathscr G^*)_\K\big)
 \le-\lambda\rk\mathscr G .
\]
Thus $\mathscr F$ has positive minimum slope with respect to
$\alpha$. It is closed under brackets and saturated in $T_Z$,
since $T_Z/\mathscr F$ embeds in $p^*T_B$. By Campana and
P\u{a}un \cite[Theorem~1.1]{CP}, the closure of a general leaf
is rationally connected. Over the smooth locus of the fibration
the leaves are the connected fibers. This proves the proposition.
\end{proof}

\subsection{Rational connectedness and the image of the fibers}
\label{sec:rcconclusion}

\begin{proof}[Proof of Theorem~\ref{t:relative}]
For the fibration constructed in Section~\ref{sec:verticalfoliation},
\eqref{e:verticalbounds} gives all the asserted degree and slope
bounds. Proposition~\ref{p:transfer} with $b=\beta_C/2$ shows that
its general fiber is rationally connected. It remains to see
how these fibers cover $Y$ by contracted rational curves.

A general fiber $F$ is smooth and connected. Since $\psi q|_F$
has zero differential on a dense open set, it is constant.
The differential of $q|_F$ is injective at a general point, so
$\dim q(F)=r$.

Fix a projective embedding of $X$. For each positive integer $d$,
let $\Gamma_d\subset Y\times Y$ consist of the pairs
$(\varphi(s),\varphi(t))$ with $s,t\in\PP^1$ and
$\varphi:\PP^1\to Y$ a morphism of degree $d$ contracted by $\psi$.
The space of maps of degree $d$ is of finite type, and
contraction is characterized by degree zero after pulling back
an ample bundle from $L$. Thus $\Gamma_d$ is constructible by
Chevalley's theorem applied to the two-point evaluation map.
Write $\Gamma_d(x)=\{x':(x,x')\in\Gamma_d\}$.
We claim that for some $d$,
\begin{equation}\label{e:sweep}
 \dim\overline{\Gamma_d(x)}^{\,\mathrm{Zar}}\ge r
 \qquad\text{for general }x\in Y .
\end{equation}

Choose a dense open set $U\subset B$ over which $p$ is smooth
and all fibers $F_b$ are rationally connected, with $\psi q$
constant on $F_b$ and $\dim q(F_b)=r$. Put $Z_U=p^{-1}(U)$ and
$W=Z_U\times_U Z_U$. The map $W\to U$ is smooth with irreducible
fibers $F_b\times F_b$, so $W$ is irreducible. For each $b\in U$,
two general points of $F_b$ have distinct images under $q$ and
can be joined by a rational curve in $F_b$. Thus the sets
$C_d=(q\times q)^{-1}(\Gamma_d)\cap W$ cover a nonempty open
subset of each $F_b\times F_b$ as $d$ varies.

Some $C_d$ is dense in $W$. Otherwise, since $W\to U$ is open,
each $\overline{C_d}^{\,\mathrm{Zar}}$ would meet a general fiber
in a proper closed subset. On a very general fiber this would
hold for every $d$, contradicting Baire's theorem.

Thus $C_d$ contains a dense open subset of $W$. Its projection
to the first factor is open since $p$ is smooth over $U$. For
each $z$ in this projection, $\Gamma_d(q(z))$ contains the
image of a dense open subset of $F_{p(z)}$, so its closure
contains $q(F_{p(z)})$. Now \eqref{e:sweep} follows by dominance
and Chevalley's theorem. Since $r>0$, this proves the covering
assertion.
\end{proof}

\begin{proof}[Proof of Theorem~\ref{t:law}]
Take $L$ to be a point in Theorem~\ref{t:relative}. Then
$h(U_j\mid\psi\circ f)=h(U_j)$ and the hypothesis is $\beta>0$.
The covering family lies in $Y\subset X$.
\end{proof}

\subsection{An entropy bound from the image closure}\label{sec:threshold}

We next deduce from Theorem~\ref{t:relative} an upper bound
which depends only on the image closure and the mean area of
the original curve. Fix an embedding $X\subset\PP^n$ and put
$e_f=\E\int_{[0,1)^2}f^*\omega_{\rm FS}$. For a smooth
projective variety $W$ with a big and nef line bundle $H$, set
\[
 \tau(W,H)=\inf\{t\ge0:K_W+tH\text{ is pseudo-effective}\},
\]
where we use additive notation for divisors. A pseudo-effective
class is a limit of numerical classes of effective real divisors.
Equivalently, $\tau(W,H)$ is the infimum of $k/m$ over integers
$m\ge1$ and $k\ge0$ with $H^0(W,mK_W+kH)\ne0$. Indeed, any such
ratio is at least $\tau(W,H)$. Conversely, for rational
$t>\tau(W,H)$ the class $K_W+tH$ is big because the big cone is
the interior of the pseudo-effective cone
\cite[Theorem~2.2.26]{Laz}. Thus some integral multiple admits
a nonzero section.

\begin{cor}\label{c:threshold}
In the setting of Theorem~\ref{t:relative} assume $\beta_*>0$.
Choose a resolution $\pi_0:Z_0\to Y$ at the start of the
construction and put $H_0=\pi_0^*\OO_Y(1)$. For a very general
fiber $F$ of the resulting fibration, with
$H_F=(q|_F)^*\OO_X(1)$, we have
\[
       \beta_*\le 2\tau(F,H_F)e_f
                    \le 2\tau(Z_0,H_0)e_f .
\]
In particular, for any stationary ergodic law of finite mean
area whose almost sure image closure is a smooth hypersurface
of degree $d$ in a linear $\PP^{l+1}$ in the given embedding,
we have
\[
                 \beta\le 2\max\{l+2-d,0\}\,e_f.
\]
\end{cor}
\begin{proof}
Set $H=q^*\OO_X(1)$ on $Z$. The bundles $H_0$ and $H_F$ are
big and nef since the corresponding morphisms are generically
finite onto their images. We first show that each adjoint
section on a very general fiber bounds the degree of the
vertical foliation.

Choose a smooth fiber $F$ over a point where the direct
images of $mK_{Z/B}+kH$ are locally free and commute with
base change for every $m\ge1$ and $k\ge0$. This excludes
only countably many proper closed subsets of the base.
Fix a pair $(m,k)$ with $H^0(F,mK_F+kH_F)\ne0$. The same
nonvanishing then holds on a general fiber $F'$.

On the toroidal model of Section~\ref{sec:verticalfoliation},
the foliation $\mathscr F\simeq R$ is algebraically integrable
and $K_{\mathscr F}=\det R^*$ is Cartier. Near a general
fiber $F'$ the morphism $p$ is smooth, so
$\mathscr F|_{F'}=T_{F'}$ and its general log leaf is $(F',0)$
in the sense of Druel \cite[Definition~2.11]{Druel}.
Take a general $D'\in|kH|$ for $k>0$, and $D'=0$ for $k=0$.
Since $H$ is base point free, Bertini's theorem and generic
smoothness give a smooth or empty restriction to a general
fiber $F'$. Thus $(F',D'|_{F'}/m)$ is log canonical.
Furthermore,
\[
 m(K_{F'}+D'|_{F'}/m)\sim mK_{F'}+kH|_{F'}
\]
has a nonzero section. Applying \cite[Proposition~4.1]{Druel}
with the effective $\mathbb Q$-divisor $D'/m$ gives
\[
 K_{\mathscr F}+\tfrac1m D'\quad\text{pseudo-effective}.
\]
If $B$ is a point, this follows directly from the section on $Z$.

Pair this class with $\alpha_y$. Since $\alpha_y\cdot H=e_f$,
Proposition~\ref{p:transfer} gives
\[
 \frac{\beta_*}{2}\le\frac{\beta_C}{2}\le\deg R
 =-\alpha_y\cdot K_{\mathscr F}\le\frac{k}{m}e_f .
\]
Taking the infimum over $(m,k)$ proves the first inequality.

To compare the thresholds write $q_0:Z\to Z_0$ for the dominant
morphism in the construction and $l=\dim Y$. At a general point
of $F=F_b$ the differential of $q_0$ is surjective and its
restriction to $T_F$ is injective. There is a natural map
\[
 \det T_F\otimes\bigwedge\nolimits^{l-r} T_bB
 \longrightarrow \bigwedge\nolimits^l T_Z|_F
 \longrightarrow (q_0|_F)^*\det T_{Z_0}.
\]
For the first arrow, wedge a vertical basis with local lifts
of the base vectors. The wedge is independent of the lifts,
since the difference of two lifts is vertical. The second arrow
is induced by $\dd q_0$. At the chosen point we can complete
the images of the vertical basis to a basis of $T_{Z_0}$ by
images of lifts of suitable base vectors. Fixing their wedge
in $\bigwedge^{l-r}T_bB$ and dualizing, we obtain a nonzero
regular map $(q_0|_F)^*K_{Z_0}\to K_F$.

For each pair $(m,k)$ with $H^0(Z_0,mK_{Z_0}+kH_0)\ne0$,
choose a nonzero section. Its pullback by $q_0$ is nonzero by
dominance. On the smooth locus of $p$, the fibers meeting the
nonvanishing locus are parametrized by a dense open set, since
$p$ is open there. Thus for very general $F$ every one of these
countably many sections restricts nontrivially. As
$H_F=(q_0|_F)^*H_0$, the map above gives a nonzero section of
$mK_F+kH_F$. Taking the infimum over
$k/m$ proves the second inequality.

For a smooth hypersurface take $Z_0=Y$ and the constant factor.
The assertion is immediate if $\beta=0$. Otherwise it follows
from the preceding bound and adjunction $K_Y=(d-l-2)H_0$.
\end{proof}

\subsection{Dimension and rigidity}

The projective tangent planes to the images of the fibers give
a bound in terms of $r$ alone for the coefficient of $e_f$.

\begin{cor}\label{c:rank}
Under the hypotheses of Theorem~\ref{t:relative} with
$\beta_*>0$, we have
\[
                 \beta_*\le 2(r+1)e_f .
\]
If $\beta_*>2r e_f$, the restriction $q|_F$ maps a general fiber
birationally onto a linear $\PP^r$ in $X$. If equality holds in
the displayed bound, $Y$ itself is a linear $\PP^r$ and $\psi$ is
constant on $Y$.
\end{cor}
\begin{proof}
At $[Z]\in\PP^n$ choose representatives $\dot Z_1,\ldots,\dot Z_r$
of $r$ tangent vectors. Taking their exterior product with $Z$
defines a bundle injection
\[
 \bigwedge\nolimits^r T_{\PP^n}\longrightarrow
 \OO_{\PP^n}(r+1)\otimes\bigwedge\nolimits^{r+1}\C^{n+1}.
\]
Indeed, adding radial vectors to the representatives leaves the
wedge unchanged, and rescaling them together with $Z$ multiplies
it by the $(r+1)$st power of the scalar. Since $\dd q$ is
generically injective on $A$, the resulting line in
$\bigwedge^{r+1}\C^{n+1}$ defines a rational map $\gamma$ to
the Pl\"ucker space. At a general point $z\in Z$ this line
represents the projective $r$-plane tangent to $q(F)$ at $q(z)$,
where $F$ is the fiber through $z$. On a common refinement
resolve $\gamma$ and realize $A$ as a subbundle of the pullback
of $T_Z$. The exterior product factors through the tautological
line since it does so generically. This gives a nonzero regular map
\[
 \det A\longrightarrow q^*\OO(r+1)\otimes\gamma^*\OO(-1).
\]
Consequently, with $e_\gamma$ the mean area of the lifted
Pl\"ucker map,
\[
 \beta_*/2\le\deg A\le (r+1)e_f-e_\gamma .
\]
In particular, $\beta_*\le 2(r+1)e_f$. If equality holds then
$e_\gamma=0$. The mean area on each lattice square is zero by
stationarity, so the lifted Pl\"ucker map is constant along
almost every sample. The constant is translation invariant,
hence deterministic by ergodicity. The corresponding plane
contains the image of a typical curve by continuity and hence
contains $Y$, which has dimension at least $r$.
Thus $Y$ is that plane. Since $q(F)$ is closed of dimension
$r$, we also have $q(F)=Y$ and $\psi$ is constant on $Y$.

Suppose now that $\beta_*>2r e_f$. By
Corollary~\ref{c:threshold}, $\tau(F,H_F)>r$ for a very general
fiber. The line bundle $H_F$ is base point free, big and nef.
We claim that if $c_1(H_F)^r[F]\ge2$, then
\begin{equation}\label{e:adjoint}
 H^0(F,K_F\otimes H_F^r)\ne0 ,
\end{equation}
where the superscript in \eqref{e:adjoint} denotes tensor
power. For $r=1$, Riemann--Roch gives
$h^0(F,K_F\otimes H_F)=g(F)-1+\deg H_F\ge1$. If $r\ge2$,
choose a smooth member $D$ of $|H_F|$ by Bertini's theorem.
The vanishing theorem of Kawamata and Viehweg for big and nef
divisors \cite[Theorem~4.3.1]{Laz} gives $H^1(F,H_F^{-1})=0$
by Serre duality. Thus $D$ is connected. The restriction $H_D$
is again base point free and nef. It is big since its top
self-intersection equals $c_1(H_F)^r[F]$
\cite[Theorem~2.2.16]{Laz}. By adjunction the restriction map
induces a surjection
\[
 H^0(F,K_F\otimes H_F^r)\longrightarrow
 H^0(D,K_D\otimes H_D^{r-1}),
\]
since $H^1(F,K_F\otimes H_F^{r-1})=0$ by the same vanishing
theorem. Induction proves the claim.

Thus $c_1(H_F)^r[F]\ge2$ would imply $\tau(F,H_F)\le r$.
It follows that $c_1(H_F)^r[F]=1$ for a very general fiber
and hence for a general fiber, since the intersection number is
constant in a smooth projective family. By the projection formula
it is the product of the generic degree of $q|_F$ and the
projective degree of $q(F)$. Both
degrees are one, so $q|_F$ is birational and $q(F)$ is a
linear $\PP^r$.
\end{proof}

We now return to a closed invariant family $M\subset\B_c(X)$
and the factor $p(f)=\psi\circ f$. For $x\in X$ and a positive
integer $d$, let $R_d(x)$ be the Zariski closure of the union
of all rational curves through $x$ contracted by $\psi$ and
parametrized by maps $\PP^1\to X$ of degree $d$ with respect
to $\OO_X(1)$. For each positive integer $k$ put
\[
 Z_{d,k}=\overline{\{x:\dim R_d(x)\ge k\}}^{\,\mathrm{Zar}},
 \qquad M_{d,k}=\{f\in M:f(\C)\subset Z_{d,k}\}.
\]
Write $\mathcal M(M)$ for the stationary laws on $M$, and set
$e(M)=\sup_{\nu\in\mathcal M(M)}\E_\nu\int_{[0,1)^2}f^*\omega_{\rm FS}$.

\begin{cor}\label{c:hierarchy}
If $D(M\mid p)>2k e(M)$, then
\[
 D(M\mid p)=\max\left\{D(M_{1,k}\mid p),\ \sup_{d\ge1}D(M_{d,k+1}\mid p)\right\}=\sup_{d\ge1}D(M_{d,k}\mid p).
\]
For a reduced projective subvariety $V\subset X$ of dimension
$l\ge1$ and $M\subset\B_c(V)$ we always have
$D(M\mid p)\le 2(l+1)e(M)$. Unless $V$ contains a linear
$\PP^l$ contracted by $\psi$, we have the stronger bound
$D(M\mid p)\le 2l e(M)$.
\end{cor}
\begin{proof}
Since $M_{d,k+1}\subset M_{d,k}\subset M$, the maximum in the
first formula is at most $\sup_{d\ge1}D(M_{d,k}\mid p)$, which
is at most $D(M\mid p)$. Suppose the maximum is strictly less
than $D(M\mid p)$. Apply Proposition~\ref{p:tower} to $M_{1,k}$
and all the $M_{d,k+1}$ with $a_0=2k e(M)$. We obtain an
ergodic law $\mu$ giving zero mass to each of these sets and
satisfying $\beta_*>2k e(M)$ for the exact factor. Let $Y$ and
$r$ be as in Theorem~\ref{t:relative}. By Corollary~\ref{c:rank},
\[
 2k e(M)<\beta_*\le 2(r+1)e_f\le 2(r+1)e(M),
\]
so $r\ge k$.

If $r=k$, then $\beta_*>2r e_f$. By Corollary~\ref{c:rank}
the image of a general fiber is a linear $\PP^k$ contracted by
$\psi$. The lines through any point of this plane cover it.
Hence the plane lies in $Z_{1,k}$, and by dominance
$Y\subset Z_{1,k}$. This gives $\mu(M_{1,k})=1$.

If $r\ge k+1$, choose $d$ as in \eqref{e:sweep} for the given
embedding of $X$. Since
$\Gamma_d(x)\subset R_d(x)$ for $x\in Y$, we have
$\dim R_d(x)\ge k+1$ for general $x\in Y$. Thus
$Y\subset Z_{d,k+1}$ and $\mu(M_{d,k+1})=1$. In either case
$\mu$ gives full mass to an excluded set, a contradiction.

For the remaining bounds, suppose that the asserted inequality
fails. Apply Proposition~\ref{p:tower} with the empty list and
threshold $2(l+1)e(M)$ or $2l e(M)$, respectively. Since
$r\le\dim Y\le l$, Corollary~\ref{c:rank} excludes the first
case. In the second case it gives $r=l$ and implies that
$q(F)$ is a linear $\PP^l$ in $V$ contracted by $\psi$.
\end{proof}

To compare these estimates with Tsukamoto's bound
\cite[Theorem~1.5]{Tenergy}, we show that $e(M)$ equals the
supremum over $f\in M$ of the mean energy
\[
 \limsup_{R\to\infty}\frac{2}{\pi R^2}
              \int_1^R\frac{\dd t}{t}\int_{|z|\le t}f^*\omega_{\rm FS}.
\]
Indeed, for each $R>1$ the expression before taking the limsup
is the integral of the continuous area density at zero against
\[
 \frac{2}{R^2}\int_1^R t
 \left(\frac1{\pi t^2}\int_{|z|\le t}\delta_{T^zf}\dA(z)\right)\dd t .
\]
The mass of this measure is $1-R^{-2}$. For any fixed
translation the symmetric difference of a disk of radius $t$
and its translate has area $O(t)$, so the change in the measure
in total variation is $O(R^{-1})$. Taking a weak-$*$ limit
along radii realizing the limsup gives a stationary probability
measure and bounds the mean energy of $f$ by $e(M)$.
Conversely, for a stationary law $\nu$ the integral of the same
expression over $M$ equals
$(1-R^{-2})\E_\nu\int_{[0,1)^2}f^*\omega_{\rm FS}$. The area
densities are uniformly bounded on $M$. Applying the reverse
Fatou inequality along integer radii and taking the supremum
over $\nu$ gives the other inequality.

\subsection{Image closures of dimension at most two}\label{sec:rankone}

We conclude the geometric argument by giving a shorter proof
of Theorem~\ref{t:law} in low dimension. If the positive part
of the ordinary slope filtration is a line, the negative slope
bound on the new vertical directions suffices to keep the
positive part of rank one on the next model.

\begin{prop}\label{p:one}
Let $f$ satisfy the hypotheses of Theorem~\ref{t:law}, including
$\beta>0$ in \eqref{e:beta}. Let $Z_0\to Y$ resolve its almost sure
image closure. If the ordinary positive slope part of $T_{Z_0}$ has
rank one, then $Y$ is uniruled.
Consequently the conclusion of Theorem~\ref{t:law} for image closures
of dimension at most two uses only the ordinary slopes.
\end{prop}
\begin{proof}
The first inequality of Lemma~\ref{l:nonzero} for the constant
factor gives $d_+(T_M)\ge\beta/2$ on every smooth model $M$ over
$Z_0$. This part of its proof uses only ordinary slopes. Indeed,
if $2d_+(T_M)<\beta$, the observations in Lemma~\ref{l:probes}
can be chosen to cost less than $\beta$, contradicting
Proposition~\ref{p:variation} with $C_J$ constant.

Suppose that the positive part of $T_M$ is a line $A$ of degree
$a$. Record $A$ on a resolved Grassmann model $\pi:M'\to M$.
At the generic point, the kernel $K$ of $\dd\pi$ maps
injectively into the relative tangent space of the Grassmann
bundle, which is $\Hom(A,T_M/A)$. We realize all these subspaces
as subbundles on a common refinement. Since $T_M/A$ has
nonpositive maximum slope when nonzero, \eqref{e:tensor} gives
$\pmax(K)\le-a$ if $K\ne0$.

Let $A'$ be the positive part of $T_{M'}$. Its image under
$\dd\pi$ lies in $A$ by the slope filtration. This image is
nonzero, since $\deg A'\ge\beta/2$ and $A'$ cannot be contained
in $K$. If $s=\rk A'>1$, then $A'\cap K$ has rank $s-1$ and
degree at most $-(s-1)a$, whereas the quotient has degree at most
$a$. Hence
\[
 0<\beta/2\le\deg A'\le a-(s-1)a\le0 .
\]
It follows by induction, starting with $M=Z_0$, that the positive
part on each successive model is a line and that each projection
identifies the two lines at the generic point.

Apply the argument of Proposition~\ref{p:alg} with $r=1$.
There is only one derivation, and the degree of each line is at
least $\beta/2$, so we may use any $0<\lambda<\beta/2$ in
Lemma~\ref{l:jetgrowth}. We obtain a fibration of relative
dimension one. Pass to a toroidal model $p:Z\to B$ with
connected fibers as in Section~\ref{sec:verticalfoliation}.

On every smooth projective birational model $W\to Z$, the
positive part of $T_W$ has degree at least $\beta/2$.
By functoriality its image in the tangent space of the model
where the fields stabilize lies in the positive line there.
The birational differential is generically an isomorphism,
so this positive part is exactly the generic vertical line.
Its minimum slope equals its degree, so we may take
$\lambda=b=\beta/2$ in Proposition~\ref{p:transfer}. Hence
a general fiber is a smooth rational curve. Its image in $Y$
is nonconstant since the differential is generically injective
on the line. These images cover a dense open subset of $Y$
by dominance and Chevalley's theorem.

Finally, if $\dim Z_0\le2$, the positive part is nonzero by
the first paragraph. If it has full rank, then
$\deg T_{Z_0}>0$. Hence $K_{Z_0}$ has negative intersection
with a movable class and is not pseudo-effective. By
\cite[Theorem~2.6]{BDPP}, $Z_0$ is uniruled and so is $Y$.
The only remaining case is the rank-one case proved above.
\end{proof}

\section{Sampling and factors}\label{sec:applications}

We return to the notation of Section~\ref{sec:start}. We first
consider samples at a prescribed density and then the information
retained under a morphism.

\subsection{Sampling with a mean area bound}

Tsukamoto \cite[Lemma~2.1, p.~37]{Tenergy} proved that two
holomorphic maps from $\C$ to $\PP^n$ of finite mean energy
coincide if they agree on a lattice whose density exceeds the
sum of their mean energies. The following result concerns a
stationary ergodic law and a finite union of lattice translates.
The second assertion estimates the loss of information when we
round the samples before reconstructing the curve.

\begin{cor}\label{c:sampling}
Let $f$ have a stationary ergodic law of finite mean area.
Fix a union $\Gamma$ of $t$ distinct cosets of $\Lambda$ with
$t>2e_f$. Then the values of $f$ on $\Gamma$ determine $f$
almost surely. If $G_j$ records the samples on $\Gamma$ at
precision $2^{-j}$, using one offset per coset, then for each
fixed finite set of offsets defining $U_j$, we have
\[
                        h(U_j\mid G_j)=o(j).
\]
\end{cor}
\begin{proof}
If $\psi$ is the identity, there is no rational curve contracted
by $\psi$. The second assertion therefore follows from
Theorem~\ref{t:relative}.

For the first assertion take two conditionally independent
copies $f,f'$ given their common values on $\Gamma$. Their joint
law is $\Lambda$-invariant. Translating both curves by the same
independent uniform point of $[0,1)^2$ gives a stationary joint
law with the original marginals. The two curves now agree on a
random translate of $\Gamma$.

Suppose that the curves differ with positive probability. In
homogeneous coordinates some minor $Z_iZ'_k-Z_kZ'_i$ is then
not identically zero with positive probability. Condition on
this invariant event. Each marginal is still the original law,
since it is stationary and absolutely continuous with respect to
that ergodic law. The minor is a bounded section of
$f^*\OO(1)\otimes(f')^*\OO(1)$. Since its zero set is
discrete, stationarity and Fubini's theorem imply that the minor
is nonzero at the origin almost surely. Its zero divisor has intensity
$2e_f$ by Lemma~\ref{l:jensen}\textup{(ii)}. On the other hand,
it contains a translate of $\Gamma$, which has $tN^2+O(N)$
points in $\square_N$ uniformly in the translate. This contradicts
$t>2e_f$. Simultaneous translation preserves equality of the
two curves, so the original conditional copies agree almost
surely. Their conditional law is therefore almost surely a
point mass.
\end{proof}

\subsection[Rate-distortion dimension under a morphism]{Rate-distortion dimension under a morphism}

Let $M\subset\B_c(X)$ be a nonempty closed invariant family.
For a morphism $\psi:X\to L$ as in Theorem~\ref{t:relative}
put $p(f)=\psi\circ f$. For a stationary law $\nu$ on $M$
write $\nu^\psi=p_*\nu$ and let $d^\psi$ denote the unit-square
metric on $p(M)$.

\begin{cor}\label{c:preserve}
Put $t=\lambda_\nu(W_\psi)=\nu(\mathcal R_\psi)$ as in
\eqref{e:one-point-mass}. If $t=0$, then for the two grids of
Lemma~\ref{l:grid} we have
\[
 h_\nu(U_j)=h_\nu(U_j^\psi)+o(j).
\]
In particular,
\[
 \lr(d,\nu)=\lr(d^\psi,\nu^\psi),\qquad
 \ur(d,\nu)=\ur(d^\psi,\nu^\psi).
\]
This holds for every stationary law $\nu$ if no fiber of $\psi$
contains a rational curve. If $t>0$, let $\nu_{\mathcal R_\psi}$
denote the normalized restriction of $\nu$ to $\mathcal R_\psi$.
Then for $r=\lr$ or $r=\ur$ we have
\[
 0\le r(d,\nu)-r(d^\psi,\nu^\psi)
 \le t\,\ur(d,\nu_{\mathcal R_\psi}).
\]
\end{cor}
\begin{proof}
Put $q_j(\nu)=h_\nu(U_j\mid U_j^\psi)$. If $\xi$ is plane-ergodic
and $\limsup_j q_j(\xi)/j>0$, Theorem~\ref{t:relative} applied
to the quantized factor gives a rational curve contracted by
$\psi$ through a general point of the image closure. As in the
proof of Theorem~\ref{t:loc}, this gives $\xi(M_H)=1$ for some
$H\in\mathscr H_\psi$.

By \eqref{e:affinity} applied to the joint and factor processes,
$q_j$ is affine under ergodic decomposition. If $t=0$, almost
every ergodic component $\xi$ gives $\mathcal R_\psi$ zero mass,
so $q_j(\xi)/j\to0$. Since $0\le q_j(\xi)\le h_\xi(U_j)=O(j)$
uniformly in $\xi$, dominated convergence gives $q_j(\nu)=o(j)$.
For $0<t<1$, apply this to the normalized restriction to the
complement of $\mathcal R_\psi$. By affinity, including the
immediate case $t=1$, we obtain
\[
 q_j(\nu)=tq_j(\nu_{\mathcal R_\psi})+o(j)
 \le t\,h_{\nu_{\mathcal R_\psi}}(U_j)+o(j).
\]

By Lemma~\ref{l:grid}, two curves with the same entire $U_j$-name
are uniformly within $O(2^{-j})$ on $\C$. The same holds for
their images under the Lipschitz map $\psi$. Thus, given the
entire $U_j$-name, there are only $O(1)$ possible symbols
$U_j^\psi(0)$, uniformly in $j$. By \eqref{e:conditional},
$h_\nu(U_j^\psi\mid U_j)=O(1)$.
Expanding the joint rate in the two orders yields
\[
 h_\nu(U_j^\psi)-O(1)\le h_\nu(U_j)
 \le h_\nu(U_j^\psi)+q_j(\nu).
\]
This proves the entropy assertion for $t=0$. For $t>0$ and any
$\delta>0$, Lemma~\ref{l:grid} gives
$q_j(\nu)/j\le t\,\ur(d,\nu_{\mathcal R_\psi})+\delta$ for all
sufficiently large $j$. Dividing the displayed inequalities by
$j$ and taking lower or upper limits proves the dimension
assertions by the same lemma, on letting $\delta\downarrow0$.
\end{proof}

The next corollary allows the morphism to vary while keeping
the same ergodic law. For each $\psi$ put
\[
 a(\psi)=\sup_{H\in\mathscr H_\psi}\mdim(M_H,\C).
\]

\begin{cor}\label{c:simult}
For any $0\le a,s<\mdim(M,\C)$ there is a plane-ergodic law
$\nu$ on $M$ with $\lr(d,\nu)>s$ such that both rate-distortion
dimensions are preserved under every morphism $\psi$ with
$a(\psi)\le a$. In particular, for each $\psi$,
\[
 \mdim(M,\C)\le
 \max\left\{a(\psi),\,
 \sup_{\eta\in\mathcal M_{\rm e}(p(M))}\lr(d^\psi,\eta)\right\}.
\]
\end{cor}
\begin{proof}
Apply Theorem~\ref{t:selection} to the constant factor with
$a_0=s$ and the countable family of all $M_H$ with
$\mdim(M_H,\C)\le a$. The resulting law $\nu$ has
$\lr(d,\nu)>s$ and gives zero mass to every member of this
family. Hence $\nu(\mathcal R_\psi)=0$ whenever $a(\psi)\le a$,
so Corollary~\ref{c:preserve} applies simultaneously to all
such morphisms.

If $a(\psi)<\mdim(M,\C)$, take $a=a(\psi)$ and let $s$ increase
to $\mdim(M,\C)$. Since $\nu^\psi$ is ergodic and
$\lr(d^\psi,\nu^\psi)=\lr(d,\nu)>s$, the last inequality follows.
\end{proof}

\appendix
\section{An alternative proof using relative Bergman metrics}\label{sec:bergman}

We give a second proof of rational connectedness in
Theorem~\ref{t:relative} and of the first inequality in
Corollary~\ref{c:threshold}. It starts from the estimates
\eqref{e:verticalbounds} before toroidalization. The argument
also gives a degree bound for an arbitrary fibration with a
smooth semipositive twist.

\subsection{The vertical tangent spaces and their degrees}

Let $p_0:W_0\to B$ be a surjective morphism of smooth projective
varieties with connected fibers and put $s=\dim W_0-\dim B>0$.
Let $y_0:\C\to W_0$ be a generic auxiliary map of finite mean area.
Choose a dense open $U\subset B$ over which $p_0$ is smooth.
Inductively, let $W_{i+1}$ be a resolution of the closure of the
graph of
\[
 p_i^{-1}(U)\longrightarrow\Gr_s(T_{W_i}),\qquad
 x\longmapsto\ker\dd p_i(x),
\]
chosen to be an isomorphism over $p_i^{-1}(U)$. Write
$\pi_{ji}:W_j\to W_i$ for the projections, with $\pi_{ii}$ the
identity, and $p_j=p_i\pi_{ji}$. All $p_j$ have connected fibers
since the birational projections have connected fibers by Stein
factorization. Let
$\mathcal E_i\subset\pi_{i+1,i}^*T_{W_i}$ be the tautological
bundle. The lifts $y_i:\C\to W_i$ are generic and have finite
mean area by Section~\ref{sec:field}. Put
\[
 E_i=y_{i+1}^*\mathcal E_i,\qquad d_i=\deg_{y_{i+1}}\mathcal E_i.
\]

\begin{prop}\label{p:bergman}
Let $H$ be a line bundle on $W_0$ with a smooth semipositive
Hermitian metric. Suppose that for some integer $m\ge1$ and
rational $\eps>0$ with $m\eps$ integral, a general fiber $T$
of $p_0$ satisfies
\[
 H^0(T,K_T^{\otimes m}\otimes H^{m\eps}|_T)\ne0 .
\]
Then $\inf_i d_i\le\eps\deg_{y_0}H$. In particular, if a very
general fiber of $p_0$ is not uniruled, then $\inf_i d_i\le0$.
\end{prop}

We explain the role of the successive models. On a smooth fiber
the relative Bergman metric bounds the evaluation of a
pluricanonical section. Near a singular fiber the coordinate
neighborhoods used for this bound may shrink. We shall find
one model on which the neighborhoods have uniform size along
a given disk in the parameter plane. The change of model costs
exactly the sum of the intervening determinant divisors.

\begin{lemma}\label{l:determinanttail}
The degrees $d_i$ decrease. If $d_\infty=\inf_i d_i>-\infty$,
the zero divisors $D_i$ of the determinants of $E_{i+1}\to E_i$
satisfy
\begin{equation}\label{e:bergmantail}
 D_{\ge i}:=\sum_{j\ge i}D_j,\qquad
 I([D_{\ge i}])=d_i-d_\infty .
\end{equation}
In this case, almost surely on each compact disk in $\C$, the maps
$E_{j+1}\to E_j$ are isomorphisms for all sufficiently large $j$.
\end{lemma}
\begin{proof}
The differential of $\pi_{i+1,i}$ takes $\mathcal E_{i+1}$
into the pullback of $\mathcal E_i$ on $W_{i+2}$, since it
does so over $U$. It is an isomorphism on these bundles over
$U$. Applying Lemma~\ref{l:jensen}(ii) to the logarithm of
the norm of its determinant, normalized to have norm at most
one, gives $I([D_i])=d_i-d_{i+1}$. Sum over $j\ge i$ to obtain
\eqref{e:bergmantail} by monotone convergence. The tail has
finite expected mass on every disk of integer radius centered
at the origin. Since each nonzero multiplicity is at least one,
only finitely many of the divisors meet each such disk almost surely.
\end{proof}

\subsection{The metric and the singular fibers}

Assume the nonvanishing hypothesis of Proposition~\ref{p:bergman}
and $d_\infty>-\infty$.
Fix $i$ and denote the pullback of $H$ to $W_i$ by the same
letter. A general fiber of $p_i$ is isomorphic to the corresponding
fiber of $p_0$. Thus the line bundle
\[
 M=K_{W_i/B}^{\otimes m}\otimes H^{m\eps}
\]
has a nonzero section on a general fiber. Choose a dense open
$V\subset U$ on which $(p_i)_*M$ is locally free and its formation
commutes with base change. In particular $(p_i)_*M\ne0$, and
the evaluation map is nonzero on a dense open subset of
$p_i^{-1}(V)$.

The morphism $p_i$ is projective with connected fibers and the
twist $H^{m\eps}$ has a smooth semipositive metric. Since
$(p_i)_*M\ne0$, the relative Bergman kernel theorem of P\u{a}un
and Takayama \cite[Theorem~1.1(1)]{PT} gives a singular
Hermitian metric of semipositive curvature on $M$. In a local
holomorphic frame of $M^*$ the logarithm of the dual norm is
plurisubharmonic. For $b\in V$
write $T_b=p_i^{-1}(b)$. The dual norm of a vector at $x\in T_b$
is the supremum of its absolute pairings with $\sigma(x)$ over
\[
 \sigma\in H^0(T_b,M|_{T_b}),\qquad
 \int_{T_b}|\sigma|_{H^{m\eps}}^{2/m}\le1 .
\]
Here the integrand is the intrinsic volume form given by the
$2/m$ power of the norm of the twisted pluricanonical coefficient.
The base change condition ensures that all these sections extend
locally over the base.

Over $U$ we have a natural identification
\[
 \Phi:(\det\mathcal E_i)^{\otimes m}\otimes
        \pi_{i+1,i}^*H^{-m\eps}
       \longrightarrow\pi_{i+1,i}^*M^* .
\]
Choose a smooth Hermitian metric on $\mathcal E_i$ and use the
induced product metric on the source of $\Phi$. Along $y_{i+1}$
let $u$ be the logarithm of the ratio of the dual Bergman norm
under $\Phi$ to this product norm. Put $b=p_i\circ y_i$.
By genericity, $b^{-1}(B\setminus V)$ is almost surely discrete.
Over $V$ the dual norm vanishes on a nonzero vector precisely
where the evaluation map vanishes. This is a proper algebraic
subset of $p_i^{-1}(V)$, so $u$ is finite off a discrete set.
On $b^{-1}(V)$ we have
\[
 \ddc u\ \ge\ m c_1(\det E_i)-m\eps\, y_i^*c_1(H).
\]
To extend $u$ as a locally integrable function, let $s_0$ be
the canonical section of the polar divisor of the rational map
of line bundles $\Phi$. Normalize its smooth metric so that
$w=\log\|s_0(y_{i+1})\|\le0$. Since $s_0\Phi$ is regular and
the dual norm is locally bounded above in smooth frames, we have
$u+w\le C$ for a deterministic constant $C$. Locally $u+w$ is
the sum of a subharmonic function and a smooth function and is
not identically $-\infty$. Subtracting $w$ therefore defines
$u$ as a stationary locally integrable function on $\C$.

The next lemma supplies the uniform coordinates needed to
estimate the singular part of $\ddc u$. Write $\mathbb D_\rho^s$
for the polydisk of radius $\rho$ in $\C^s$.

\begin{lemma}\label{l:uniformcoordinates}
Almost surely, for each $z_0\in b^{-1}(B\setminus V)$ there
are a disk about $z_0$, an index $k\ge i$ and a radius $\rho>0$
with the following properties. On the disk all maps
$E_{j+1}\to E_j$ with $j\ge k$ are isomorphisms. For $z\ne z_0$
in the disk there is a holomorphic map
$G_z:\mathbb D_\rho^s\to W_k$ with $G_z(0)=y_k(z)$ such that
$\pi_{ki}G_z$ embeds the polydisk into $T_{b(z)}$. The images
of these embeddings lie in a relatively compact part of one
trivializing open set for $H$ on $W_i$. The columns of
$\dd G_z(0)$ extend across $z_0$ to a holomorphic frame of $E_k$.
\end{lemma}
\begin{proof}
Fix $z_0\in b^{-1}(B\setminus V)$ and a closed disk about $z_0$
containing no other such point. Take the disk small enough that
its image under $y_i$ is relatively compact in a trivializing
open set for $H$. By Lemma~\ref{l:determinanttail}, choose $k\ge i$
so that $E_{j+1}\to E_j$ is an isomorphism throughout the disk
for every $j\ge k$. In a chart of $W_k$ at $y_k(z_0)$ choose
$s$ coordinates $x=(x_1,\ldots,x_s)$ whose differentials identify
$E_k(z_0)$ with $\C^s$. After shrinking the disk, this holds at
every point of the disk. For $z\ne z_0$, parametrize the fiber of
$p_k$ near $y_k(z)$ by a holomorphic graph $G_z(t)$ satisfying
\[
 G_z(0)=y_k(z),\qquad x(G_z(t))=x(y_k(z))+t .
\]

We first show that every Taylor coefficient of $G_z$ at $t=0$
extends holomorphically in $z$ across $z_0$. Pull $x$ back to
each $W_j$, $j\ge k$. Along the disk the projection $E_j\to E_k$
is an isomorphism. Thus $\dd x_1,\ldots,\dd x_s$ restrict to a
coframe of $\mathcal E_j$ in a neighborhood of the lifted disk
in $W_{j+1}$. This neighborhood may depend on $j$. Evaluating the
differential of a local holomorphic function on $W_j$ against
the dual frame gives $s$ holomorphic functions on $W_{j+1}$.
Start with the coordinate functions on $W_k$ and repeat this
operation. Over $U$ all the projections are isomorphisms and
the resulting functions are precisely the successive fiber
derivatives in the $x$ coordinates. Evaluating them along the
lifted curves gives the required extensions at every order.

We next obtain a radius independent of $z$. On the boundary
circle the holomorphic inverse function theorem applied to
$(p_k,x)$ and compactness give a common positive radius and a
uniform bound for the graphs. Cauchy's inequalities on this
circle and the maximum principle in $z$ give the bound
$C_1R^{-|\alpha|}$ for each Taylor coefficient of multi-degree
$\alpha$ throughout the disk, with $C_1,R>0$ independent of
$\alpha$. Hence the series converge uniformly in $z$ on each
closed polydisk of radius less than $R$. Since the constant
term is $y_k(z)$, we may shrink the common polydisk so that the
graphs stay in the chart and project into a relatively compact
part of the trivializing open set for $H$. For $z\ne z_0$, analytic
continuation gives $p_kG_z(t)=b(z)$. Since $\pi_{ki}$ is an
isomorphism over $U$, $\pi_{ki}G_z$ embeds this polydisk into
$T_{b(z)}$.
The first derivatives extend by the same argument and their
$x$ coordinates form the identity matrix. They take values in
$E_k$ on the punctured disk and hence everywhere, so they give
the stated frame.
\end{proof}

\begin{lemma}\label{l:bergmancurv}
On the whole parameter plane we have
\begin{equation}\label{e:bergmancurv}
 \ddc u\ \ge\ m c_1(\det E_i)-m\eps\,y_i^*c_1(H)-m[D_{\ge i}] .
\end{equation}
\end{lemma}
\begin{proof}
It remains to treat $z_0\in b^{-1}(B\setminus V)$.
Use the embeddings $\pi_{ki}G_z$ of Lemma~\ref{l:uniformcoordinates}
on a disk containing no other exceptional parameter.
Pull a normalized section $\sigma$ back by $\pi_{ki}G_z$.
In the chosen frame of $H^{m\eps}$, write its pullback as
$a_z(t)(\dd t_1\wedge\cdots\wedge\dd t_s)^{\otimes m}$. The
change of variables formula and the bounds on the smooth metric
give a uniform bound for the integral of $|a_z|^{2/m}$ on the
polydisk. The submean inequality then bounds $|a_z(0)|$
independently of $z$ and $\sigma$.

In a local frame of $E_i$ the projections of the frame
$\dd G_z(0)$ of $E_k$ have determinant
$\det(\dd\pi_{ki}:E_k\to E_i)$. Consequently $a_z(0)$ is the
pairing of $\sigma(y_i(z))$ with the image under $\Phi$ of
the local frame of $(\det\mathcal E_i)^{\otimes m}\otimes
\pi_{i+1,i}^*H^{-m\eps}$, multiplied by the $m$th power of this
determinant. Taking the supremum over $\sigma$ and using the
bounds on the smooth frame norms and their reciprocals gives
\[
 u(z)+m\log|\det(\dd\pi_{ki}:E_k\to E_i)(z)|\le C_2
\]
in local holomorphic frames. The determinant is the product of
the successive determinants for $i\le j<k$, so its divisor on
the disk is $D_{\ge i}$. Add to the left side the logarithm of
the smooth norm of the local frame of the source of $\Phi$.
The resulting function is subharmonic on the punctured disk
and bounded above near $z_0$. The removable singularity theorem
and the Poincar\'e--Lelong formula give \eqref{e:bergmancurv}.
\end{proof}

\begin{proof}[Proof of Proposition~\ref{p:bergman}]
Since $\deg_{y_0}H\ge0$, we may assume $d_\infty>0$.
Fix $i$. To average \eqref{e:bergmancurv} we must allow for
the possibility that $u(0)$ has no finite first moment.
Convolve $u+w-C$ and $w$ with a nonnegative smooth compactly
supported kernel of integral one. Both convolutions are smooth,
stationary and nonpositive. By \eqref{e:bergmancurv} and the
Poincar\'e--Lelong formula for $w$, their $\ddc$ are bounded
below by stationary densities. These lower bounds are integrable
at zero by finite mean area and \eqref{e:bergmantail}. Applying
Lemma~\ref{l:jensen}(ii) with $g$ the negative part of each
lower bound, we see that both Laplacians have zero intensity.
Subtracting and taking the intensity in the convolved inequality
\eqref{e:bergmancurv}, we obtain
\[
 d_i\le\eps\deg_{y_i}H+I([D_{\ge i}])
     =\eps\deg_{y_i}H+d_i-d_\infty .
\]
Here convolution preserves the intensity of each term on the
right of \eqref{e:bergmancurv} by stationarity. Since
$\deg_{y_i}H=\deg_{y_0}H$, this proves the first assertion.

Finally, suppose that a very general fiber of $p_0$ is not
uniruled. Take $H$ very ample on $W_0$ and choose such a smooth
fiber $T$ in the base change open sets for all the countably
many bundles $mK_{W_0/B}+kH$, $m\ge1$, $k\ge0$. By
\cite[Theorem~2.6]{BDPP}, $K_T$ is pseudo-effective. Thus
$K_T+\eps H|_T$ is big for every rational $\eps>0$
\cite[Theorem~2.2.26]{Laz}. Some integral multiple has a nonzero
section on $T$, hence also on a general fiber by the choice of
$T$. Apply the first assertion and let $\eps\downarrow0$.
\end{proof}

\subsection{Applications to the fibration of Section~\ref{sec:fibers}}

Take any model $p:Z\to B$ with the properties established in
Section~\ref{sec:verticalfoliation} through \eqref{e:verticalbounds}.
Both the initial resolution and the toroidal model have these
properties. The following argument applies to either one.

\smallskip
\noindent\emph{Rational connectedness.}
Consider the relative maximal rationally connected quotient
\[
 Z\dashrightarrow W_0\xrightarrow{p_0} B
\]
of $p$ as in Graber, Harris, Mazur and Starr
\cite[Definition~3.9 and the discussion on pp.~680--681]{GHMS}.
Take the rationally connected quotient of the generic fiber
over $\C(B)$, choose a projective model of the quotient over
$B$ and resolve it to obtain $W_0$. After resolving the first
map, its general fiber is rationally connected and a very
general fiber of $p_0$ is not uniruled. These properties are
unchanged under birational modifications of smooth projective
fibers. Moreover, $p_0$ has connected
fibers since $\C(B)$ is algebraically closed in $\C(Z)$ and
hence in the intermediate field $\C(W_0)$.

Suppose that $s=\dim W_0-\dim B>0$. Construct the successive
models $W_i$ of Proposition~\ref{p:bergman}, with auxiliary curves
obtained by rational composition from $Z$. For each $i$, resolve
$Z\dashrightarrow W_{i+1}$ on a smooth birational model $Z'$ of
$Z$ and denote the composite $Z'\to W_i$ by $g_i$. Its differential
is generically surjective by dominance and generic smoothness.
Every lift of a vertical vector is vertical, since both maps to
$B$ agree. Hence $\dd g_i$ maps $A_{Z'}$ onto the generic vertical
space of $p_i$. Once $A_{Z'}$ is realized on a common refinement,
this gives a regular map to the pullback of $\mathcal E_i$, since
the composite with the quotient vanishes generically. The
determinant comparison and \eqref{e:verticalbounds} give
\[
 d_i=\deg\mathcal E_i\ \ge\
 \deg\big(A_{Z'}/\ker(\dd g_i|_{A_{Z'}})\big)>s\lambda .
\]
Thus $\inf_i d_i\ge s\lambda>0$, contradicting
Proposition~\ref{p:bergman}. Thus $s=0$ and $\C(W_0)$ is
algebraic over $\C(B)$. The relative algebraic closedness
above gives $\C(W_0)=\C(B)$, so $p_0$ is birational.
A general fiber of $p$ is therefore birational to a general
fiber of the first map in the quotient,
and is rationally connected.

\smallskip
\noindent\emph{The adjoint threshold.}
Take $W_0=Z$, $p_0=p$ and $H=q^*\OO_X(1)$ with its pullback
Fubini--Study metric. Choose a very general smooth fiber $F$
so that all the direct images of $mK_{Z/B}+kH$ with $m\ge1$
and $k\ge0$ are locally free and commute with base change there.
For rational $\eps>\tau(F,H_F)$ a suitable integral multiple
of $K_F+\eps H_F$ has a nonzero section, so the same holds on
a general fiber. Each $W_i$ is birational over $Z$ and
$\mathcal E_i$ realizes its generic vertical space. Thus
\eqref{e:verticalbounds} and Proposition~\ref{p:bergman} give
\[
 \beta_*/2\le\beta_C/2\le\inf_i d_i\le\eps e_f .
\]
Letting $\eps$ decrease to $\tau(F,H_F)$ proves the first
inequality in Corollary~\ref{c:threshold}. The comparison with
$\tau(Z_0,H_0)$ in Section~\ref{sec:threshold} uses only the
dominance of $q_0$ and its generic immersivity along the fibers.

\section*{Acknowledgment}
This work was funded by the National Key R\&D Program of China
(No.~2022YFA1007800), the National Natural Science Foundation of China
(Grant No.~12601341), Liaoning Provincial Natural Science Foundation
 Doctoral Research Start-up Project (Project No.~2026-BS-0032), the
Postdoctoral Fellowship Program and China Postdoctoral Science Foundation under Grant Number BX20250067, and the China Postdoctoral Science Foundation under Grant Number 2025M773074.

\section*{Competing interests}
The authors have no competing interests to declare.

\section*{Data availability}
No datasets were generated or analyzed in this study.

\section*{Declaration of AI use}
We formulated the localization problem and proposed adapting
our open tower decomposition \cite{LWW} to select ergodic
measures. We used OpenAI's GPT-6.3 as a collaborative
tool to develop the proofs.
GPT-6.3 contributed mathematical ideas and arguments concerning
ergodic selection, stationary degrees and slopes, conditional
resampling, rational connectedness and geometric
rigidity. It also helped check the proofs and references, refine
the exposition and prepare the figures.
We take full responsibility for the content of this paper.

\end{document}